\documentclass[11pt,letterpaper]{article}
\usepackage[T1]{fontenc}
\usepackage{amsmath,amsthm,amssymb}
\usepackage{newtxtext,newtxmath}
\usepackage[letterpaper,textwidth=6.18in,textheight=8.77in,
  top=1.08in,headheight=15pt,headsep=16pt,footskip=27pt]{geometry}
\usepackage{microtype,booktabs,enumitem,fancyhdr,titlesec,xcolor,etoolbox}
\definecolor{ink}{RGB}{19,57,84}
\definecolor{link}{RGB}{16,76,113}
\usepackage[unicode,colorlinks=true,allcolors=link,bookmarksnumbered=true,
 pdftitle={Strongly positive curvature on the Cayley plane},
 pdfauthor={Kefeng Liu, Siyi Wang, Hao Xu},
 pdfsubject={Spin(9), Cheeger deformation and curvature operators modified by four-forms}]{hyperref}
\setlist{itemsep=2pt,topsep=4pt}
\allowdisplaybreaks[1]
\titleformat{\section}{\large\bfseries\color{ink}}{\thesection.}{.5em}{}
\titleformat{\subsection}{\normalsize\bfseries\color{ink}}{\thesubsection.}{.5em}{}
\titlespacing*{\section}{0pt}{2.0ex plus .6ex minus .3ex}{.9ex plus .3ex}
\titlespacing*{\subsection}{0pt}{1.9ex plus .4ex minus .3ex}{.65ex plus .2ex}
\newtheorem{theorem}{Theorem}[section]
\newtheorem{proposition}[theorem]{Proposition}
\newtheorem{lemma}[theorem]{Lemma}
\newtheorem{corollary}[theorem]{Corollary}
\theoremstyle{definition}

\numberwithin{equation}{section}
\author{Kefeng Liu, Siyi Wang, and Hao Xu}
\makeatletter
\patchcmd{\l@section}{1.0em}{.30em}{}{}
\patchcmd{\l@section}{1.5em}{1.9em}{}{}
\makeatother
\begin{document}
\thispagestyle{empty}
\makeatletter
\begin{center}
 {\fontsize{22}{27}\selectfont\bfseries\color{ink}
 Strongly positive curvature on the Cayley plane\par}
 \vspace{8pt}
 {\large A Cheeger deformation and a conformal change\par}
 \vspace{8pt}
 {\large\color{ink}\@author\par}
\end{center}
\makeatother
\begin{abstract}
\noindent
We construct real analytic metrics of strongly positive curvature on
the Cayley plane \(\mathbb{C}\mathrm{aP}^{2}=F_4/\operatorname{Spin}(9)\). This answers a question of Bettiol
and Mendes.
\end{abstract}

{\small\tableofcontents}

\section{Introduction}\label{sec:introduction}

\noindent\textbf{Problem of Bettiol and Mendes}
\cite[\S6.2, Problem~3]{BM}.
\emph{Does the Cayley plane \(\mathbb{C}\mathrm{aP}^{2}\) admit a
nonhomogeneous Riemannian metric of strongly positive curvature?}

The Cayley plane \(M=\mathbb{C}\mathrm{aP}^{2}\) admits a metric of positive sectional curvature.
Its standard symmetric metric has sectional curvatures in \([1/4,1]\)
after normalization. Yet \(\mathbb{C}\mathrm{aP}^{2}\) admits no
homogeneous metric of strongly positive curvature \cite[Theorem~B]{Flag}.

Positive sectional curvature means that \(\mathcal{R}_g(\xi,\xi)>0\)
for every nonzero simple bivector \(\xi=x\wedge y\).
Strong positivity requires a smooth four-form \(\omega\) for which
\(\mathcal{R}_g+\omega\) is positive definite on \(\Lambda^2 TM\).
For the symmetric metric no such form exists even at a single point
\cite[Proposition~3.4]{BM}.

We answer the question affirmatively. Theorem~\ref{thm:main} gives
an explicit family of real analytic metrics of strongly positive curvature
converging in \(C^\infty\) to the symmetric metric.

\newpage
\noindent\textbf{Outline of the proof.}
We combine a Cheeger deformation with a conformal change.
At each stage we estimate the curvature operator on all bivectors
by adding four-forms, which leave sectional curvatures unchanged.
The deformation and the four-forms give a positive lower bound of order \(t^3\) away
from a fixed point. Choosing the conformal exponent on the same
scale lets us remove the kernel at that point while preserving
strong positivity elsewhere.

\begin{enumerate}[label=\textbf{\arabic*.},leftmargin=1.65em,
                  itemsep=5pt,topsep=5pt]
\item \textbf{Identify the kernel of the symmetric curvature operator.}
In Sections~\ref{sec:model}--\ref{sec:curv} we realize the Cayley
plane as a space of octonionic projections. The Gauss equation and
the spin representation of \(\operatorname{Spin}(9)\) give the factorization
\(\mathcal{R}_0=B^*B\), where \(B\) maps bivectors to
\(\mathfrak{so}(9)\). On the \(120\)-dimensional space of bivectors
this operator has rank \(36\). Its \(84\)-dimensional kernel contains
no nonzero simple bivector. A finite averaging argument shows why
adding a four-form cannot make the operator positive definite.

\item \textbf{Deform by the isotropy group.}
Fix \(o\) and let \(g_t\) be the Cheeger deformation of the symmetric
metric by the isotropy group \(\operatorname{Spin}(9)\) of \(o\).
In Sections~\ref{sec:orbit}--\ref{sec:cheeger} we use O'Neill's
submersion formula to compute the curvature after reparametrizing
bivectors. Modulo a four-form, the group factor contributes the square
\[
 \frac{t^3}{4}|D_p\xi|^2,\qquad
 D_p(x\wedge y)=[A_p^*x,A_p^*y],
\]
where \(A_p\) is the infinitesimal action at \(p\).
We extend \(D_p\) linearly to all bivectors so that we can use this
term on the kernel of \(B\).

\item \textbf{Obtain a strict bound away from the fixed point.}
Write \(q(p)=1-p_{11}\) in the projection model. In
Section~\ref{sec:forms} we split the tangent space into two
eight-dimensional summands \(V\) and \(W\). Let \(\beta\)
be the \(\Lambda^2 W\)-component of \(\xi\) and define \(F\) by
\eqref{eq:UF}. In \eqref{eq:charge} we project \(D_p\xi\)
to \(\mathfrak{h}_0\) and evaluate at \(e\). These two operations
remove the \(V\wedge W\) and \(\Lambda^2 V\) terms, leaving \(qF\beta\). Hence \(|D_p\xi|^2\ge q^2|F\beta|^2\).
This bound offsets the negative term in the four-form \(\Psi\),
while a second four-form \(\Phi\) controls the mixed directions.
Completing the square in \eqref{eq:square} and reversing the
reparametrization yield the lower bound \(t^3q^2/512\) for the
modified operator relative to \(g_t\) when \(0<t\le1\).
This is positive at every \(p\ne o\), including the opposite projective
line \(q=1\).

\item \textbf{Remove the degeneracy at \(o\).}
At \(o\) the bracket vanishes and
\(\mathcal{R}_{g_t}(o)=(1+3t)\mathcal{R}_0(o)\).
The trace \(f=\operatorname{tr}(AA^*)\) of the orbit tensor satisfies
\(df(o)=0\) and \(\operatorname{Hess}_{g_t}f(o)=18g_t(o)\).
We therefore take \(\widehat{g}_{t,\delta}=e^{-2\delta t^3 f}g_t\).
The conformal change adds \(36\delta t^3\) to every curvature
eigenvalue at \(o\). In Section~\ref{sec:finish} we show that this
correction is positive for \(q\le 1/10\). For \(q\ge 1/10\), the possible loss
is at most \(37\delta t^3\), whereas the preceding estimate gives
at least \(t^3/51200\). Hence the same choice
\(0<\delta\le10^{-7}\) works for every \(0<t\le1\).

\item \textbf{Construct one global four-form and prove nonhomogeneity.}
Section~\ref{sec:global} uses the gradient and Hessian of \(q\)
to express the weighted four-forms \(q^2\Phi\) and \(q^2(1-q)\Psi\)
without a choice of radial frame. This yields the real analytic
modifying form \eqref{eq:omega-initial} and a global lower bound
of \(10\delta t^3\) for the modified curvature operator. In Section~\ref{sec:scope}
we find a sectional curvature on the opposite line smaller than
every sectional curvature at \(o\). Thus the metrics are
nonhomogeneous, although they converge smoothly to the symmetric
metric as \(t\to0\).
\end{enumerate}

\noindent\textbf{Applications.}
Sections~\ref{sec:removal}--\ref{sec:bundle} extend the conformal
argument to an \(\mathbb{R}\mathrm{P}^8\)-bundle over the plane.
Section~\ref{sec:covers} shows that every closed manifold with a
positively curved metric whose Riemannian universal cover is
homogeneous admits a metric of strongly positive curvature.
The proof of Theorem~\ref{thm:main} is independent of the
classification results in Sections~\ref{sec:covers}--\ref{sec:pinch}
and the coordinate checks in Appendix~\ref{sec:coordinates}.

\

\noindent{\bf Disclosure of AI assistance.}
GPT was used as an assistive tool for literature search
and proof development.
The authors take full responsibility for all content of this paper.

\section{The metric and the main theorem}\label{sec:result}

Let \(M=\mathbb{C}\mathrm{aP}^{2}\) be the Cayley plane, also denoted by \(\mathbb{O}\mathrm P^2\).
We use the curvature convention
\[
 R_g(X,Y)Z=\nabla_X\nabla_Y Z-\nabla_Y\nabla_X Z-\nabla_{[X,Y]}Z,
 \qquad
 \mathcal{R}_g(x\wedge y,z\wedge w)=g(R_g(x,y)w,z).
\]
Thus the sectional curvature of the unit round sphere is \(1\).
The metric on bivectors is
\(\mathcal{I}_g(x\wedge y,z\wedge w)=g(x,z)g(y,w)-g(x,w)g(y,z)\).
We write \(T[\xi]=T(\xi,\xi)\) for a symmetric bilinear form.
A four-form \(\omega\) acts by \(\omega(\xi,\eta)=\omega(\xi\wedge\eta)\).
We say that \(g\) has \emph{strongly positive curvature} if
\(\mathcal{R}_g+\omega\) is positive definite on \(\Lambda^2 TM\) for a
smooth four-form \(\omega\). There is no differential condition on
\(\omega\). On a simple bivector \(\xi=x\wedge y\) one has
\(\xi\wedge\xi=0\), so this condition implies \(\sec_g>0\).

Fix \(o\in M\). Take the symmetric metric \(g_0\) with sectional
curvatures in \([1/4,1]\), and let \(H=\operatorname{Spin}(9)\) be the isotropy
group of \(o\) in \(F_4\). Identify \(\mathfrak{h}=\operatorname{Lie}(H)\)
with \(\mathfrak{so}(9)\) in its vector representation and put
\(Q(Z,Z')=-\tfrac12\operatorname{tr}(ZZ')\). For \(p\in M\) let
\[
 A_p Z=\left.\frac{d}{ds}\right|_{s=0}\exp(sZ)p,\qquad
 Q(A_p^*x,Z)=g_0(x,A_p Z).
\]
For \(t\ge0\) we set
\begin{equation}\label{eq:metric}
 C_t=I+tAA^*,\qquad
 g_t(x,y)=g_0(C_t^{-1}x,y),\qquad f=\operatorname{tr}(AA^*).
\end{equation}
The trace in \(f\) is on \(T_pM\). The map \(C_t\) sends the original
vectors to the reparametrized vectors in the Cheeger deformation.
The formulas remain valid when the orbit dimension changes.

\begin{theorem}\label{thm:main}
For \(0<t\le1\) and \(0<\delta\le10^{-7}\), the metric
\begin{equation}\label{eq:hat}
                    \widehat{g}_{t,\delta}=\exp(-2\delta t^3 f)\,g_t
\end{equation}
on \(\mathbb{C}\mathrm{aP}^{2}\) is real analytic, \(\operatorname{Spin}(9)\)-invariant and
nonhomogeneous. There is a real analytic \(\operatorname{Spin}(9)\)-invariant
four-form \(\omega_{t,\delta}\) such that
\begin{equation}\label{eq:main-bound}
 \mathcal{R}_{\widehat{g}_{t,\delta}}+\omega_{t,\delta}
          \ \ge\ 10\delta t^3\,\mathcal{I}_{\widehat{g}_{t,\delta}}
          \qquad\text{on }\Lambda^2 TM .
\end{equation}
For fixed \(\delta\) these metrics converge to \(g_0\) in \(C^\infty\)
as \(t\) tends to zero.
\end{theorem}

For example, take \(t=1\) and \(\delta=10^{-7}\). This gives a single metric
\(e^{-2\cdot10^{-7}f}g_0((I+AA^*)^{-1}\cdot,\cdot)\)
with lower bound \(10^{-6}\) in \eqref{eq:main-bound}.
The constants are chosen for simple estimates.
Corollary~\ref{cor:all-t} and \eqref{eq:large-t} also treat \(t>1\),
with a different size of the conformal factor.

\subsection{Why the two changes of metric work together}
The symmetric operator has rank \(36\) on a space of dimension \(120\).
Its kernel contains no simple bivector other than zero. Nevertheless,
the symmetry of the operator prevents every four-form from being
strictly positive on that kernel. We prove this directly in
Section~\ref{sec:curv}.

The deformation by \(H\) adds a square of a bracket with coefficient
\(t^3/4\). The bracket has a component which can be read off without
cancellation from the other parts of a bivector. Two four-forms then
turn the bracket estimate into a bound on all \(120\) directions. The
bound vanishes at the fixed point \(o\), where the deformed metric
itself still fails strong positivity. The function \(f\) has a strictly
positive Hessian there. Its conformal contribution is of order \(t^3\),
so one choice of \(\delta\) works simultaneously for all \(0<t\le1\).
The smooth four-form obtained by local extension already proves strong
positivity. The analytic form in \eqref{eq:omega-initial} uses
the gradient and Hessian of \(q(p)=1-p_{11}\) in the projection
model. Its construction in Section~\ref{sec:global} avoids division by
either \(q\) or \(1-q\).

\section{Historical background and the existence question}\label{sec:history}

\subsection{From octaves to a compact symmetric space}
Two developments led to the Cayley plane. One concerned multiplication in
dimension eight, the other the meaning of a point of projective space.
In December 1843 John T. Graves described his eight-dimensional
\emph{octaves} in a letter to William Rowan Hamilton. Arthur Cayley
published an independent construction in 1845. Baez
\cite[\S1]{Baez} recounts the correspondence and the chronology. The
essential identity for our purposes is \(|ab|=|a||b|\). Its polarization
will give the nine symmetric Clifford matrices used in the proof.

There is an immediate difficulty in passing from the octonions to
projective geometry. The familiar rule of multiplying a vector by
successive nonzero scalars presupposes an associative action. For
octonions one cannot freely replace \((xa)b\) by \(x(ab)\). In 1933
Moufang \cite{Moufang} used alternative division algebras to construct
projective planes, including the non-Desarguesian plane over the
octonions. A different construction emerged from the classification of
formally real Jordan algebras by Jordan, von Neumann and Wigner
\cite{JvNW} in 1934. The exceptional example in that classification
is the \(27\)-dimensional space of \(3\times3\) Hermitian octonionic
matrices with product \(X\circ Y=(XY+YX)/2\).

In complex projective space a line determines its Hermitian
orthogonal projection. This description has an octonionic counterpart
in which the defining equations \(X^2=X\) and \(\operatorname{tr} X=1\) make sense
without rebracketing a triple product. Jordan \cite{Jordan} used the
projection description in 1949. In 1950 Borel \cite{Borel} studied the
plane as a homogeneous space, and Chevalley and Schafer \cite{CS}
related the derivations of the exceptional Jordan algebra to the Lie
algebra of type \(F_4\). Freudenthal developed the relation between
exceptional groups and projective geometry in a series of works
surveyed in \cite{Freud}. See also \cite[\S\S3.4 and 4.2]{Baez}.
The compact group of automorphisms acts transitively on the
projections of trace one. At a distinguished projection the
stabilizer is \(\operatorname{Spin}(9)\), acting on the tangent space through its
real spin module of dimension \(16\).

Several descriptions of the curvature of this symmetric space will
be useful for comparison. Brown and Gray \cite{BG} used triality in
their study of \(\operatorname{Spin}(9)\) holonomy. Brada and P\'ecaut-Tison
\cite{BP} studied the geometry of the plane and its canonical form.
Held, Stavrov and VanKoten \cite[\S5]{HSV} computed the curvature
in reduced homogeneous coordinates. Castrill\'on L\'opez, Gadea and
Mykytyuk \cite[\S4]{CGM} compared expressions involving the nine
symmetric involutions, the bracket and triality. We derive the
operator from the second fundamental form of the projection model.
This fixes both the scale and the sign before any deformation is made.
The canonical invariant \emph{eight}-form of the plane has a different
degree from the four-forms that modify a curvature operator.

\subsection{Four-forms and sectional curvature}
A sectional curvature is the value of a quadratic form on a unit
simple bivector. For a symmetric form \(T\) satisfying the first
Bianchi identity the restriction to simple bivectors determines
\(T\) uniquely. On dropping the identity one gains exactly the
freedom to add a four-form, as proved in Lemma~\ref{lem:four}.
Thorpe \cite{Thorpe,Thorpe4} exploited this freedom in the study of
curvature. In dimension four the four-forms form a line. With a
choice of orientation, adding a multiple of the volume form amounts
to adding a multiple of the Hodge star on bivectors. Thorpe's theorem
says that every positively sectionally curved algebraic curvature
tensor in dimension four can be made positive definite this way.
In dimensions two and three every bivector is simple.

Zoltek \cite{Zoltek} exhibited the obstruction to this method in
higher dimensions. One formulation, explained in
\cite[Example~2.11]{BKM}, uses quadratic polynomials in the Pl\"ucker
coordinates of a two-plane. The condition of being nonnegative there
is weaker in dimensions at least five than being a sum of squares
of linear forms modulo the quadratic relations for simple bivectors.
Indeed a positive semidefinite matrix gives such a sum by diagonalization,
and the difference between two representatives is a four-form.
The obstruction persists for some \emph{strictly} positive sectional
curvatures. To see this, the cone of tensors admitting a nonnegative
representative is closed. If \(R_i\to R\) and \(R_i+\omega_i\ge0\),
then \(\operatorname{tr}(R_i+\omega_i)=\operatorname{tr} R_i\) in an orthonormal basis of simple
bivectors. The largest eigenvalue of a nonnegative matrix is bounded
by its trace, so a subsequence of \(R_i+\omega_i\) converges. The
limit differs from \(R\) by a four-form. Hence adding a small positive
multiple of the identity to a nonnegative sectional example outside
this cone makes all sectional curvatures positive while staying
outside the cone. This is a statement about a tensor at a point.
It cannot rule out a different metric on a specified manifold.

The distinction is also important on the other side of the condition.
B\"ohm and Wilking \cite{BW} proved that a closed manifold with
positive curvature operator admits a metric of constant positive
sectional curvature. Complex and quaternionic projective spaces of
projective dimension at least two illustrate the greater flexibility
of strong positivity. Their standard metrics, up to scale, are
quotients of round spheres by Hopf fibrations. The submersion
calculation below adds a nonnegative square modulo a four-form,
so the positive operator upstairs gives strong positivity downstairs.
The same argument and Proposition~\ref{prop:obstruction} exclude a
Riemannian submersion from a round sphere onto the symmetric
Cayley plane.

\subsection{Submersions, deformation and the exceptional case}
O'Neill's fundamental equations \cite{ON} of 1966 give the relation
between the curvatures of a Riemannian submersion. In 1973 Cheeger
\cite{Cheeger} used a quotient of a product with a compact group to
construct nonnegatively curved metrics. M\"uter's 1987 dissertation
\cite{Muter} analyzed the resulting deformation in detail.
The useful observation is to compute the curvature of a moving plane
whose horizontal lift is simple. Ziller's account \cite[Propositions~1.1
and 1.3]{Ziller} records both the change of variables and the cubic
bracket term. In our notation the moving vectors are \(C_t x,C_t y\).
The cubic term, often applied to planes of zero curvature, will be used
on nonsimple bivectors in the kernel of the symmetric operator.

The use of modified curvature operators in homogeneous pinching
calculations appears in the work of P\"uttmann \cite{Putt}. Grove,
Verdiani and Ziller \cite{GVZ} employed strong positivity in their
construction on an exotic unit tangent bundle of \(S^4\).
Bettiol and Mendes developed the general theory in a preprint
circulated in 2014 and published in 2018 \cite{BM}. In particular
they proved that Riemannian submersions and Cheeger deformations
preserve strong positivity. Preservation alone does not give the
conclusion of Theorem~\ref{thm:main}. In the same paper they showed
that the initial metric here fails strong positivity. Their work on
strongly nonnegative curvature \cite{BMnonneg} treats the corresponding
semidefinite condition.

The precise question in \cite[\S6.2, Problem~3]{BM} asks whether the
Cayley plane carries a nonhomogeneous metric of strongly positive
curvature. Their obstruction for the symmetric metric
\cite[Proposition~3.4]{BM} uses averaging. An invariant modifying
form would be parallel on this compact symmetric space, and the
fourth real cohomology vanishes. Below we give a pointwise proof
using sign changes in the spin module. The averaging group changes
when the metric changes. Averaging for a deformed metric is
available over a compact group that still acts by isometries.

A related question arose from Wallach's homogeneous examples
\cite{Wallach}. The flag manifold \(F_4/\operatorname{Spin}(8)\) is the total space
of an \(S^8\)-bundle over the Cayley plane. Bettiol and Mendes
\cite[Theorem~A]{Flag} showed that a homogeneous metric on this
flag manifold is strongly positive precisely when it has positive
sectional curvature and none of the three natural projections
onto the plane is a Riemannian submersion. Their Theorem~B, published
in 2015, leaves \(\mathbb{C}\mathrm{aP}^{2}\) as the sole exception to the existence of
a \emph{homogeneous} strongly positive metric among simply connected
homogeneous spaces of positive sectional curvature. Their discussion
immediately after that theorem distinguishes the general question
of existence on a smooth manifold from the homogeneous one.

The intermediate metric \(g_t\) also appears in the study of geodesics.
In the 2026 preprint \cite[Theorem~6.3(i), (6.2)]{Munden}, Munden
writes the isotropy deformation in a normalization with radial
interval \([0,\pi/2]\). Replacing that radial variable by \(r/2\),
setting the parameter there equal to \(t\) and multiplying the
metric by \(4\) gives exactly \eqref{eq:polar-metric}. Here we obtain
a quantitative estimate modulo four-forms for this family away from
the pole, determine its failure at \(o\), and remove that failure
by the explicit conformal factor in \eqref{eq:hat}. All calculations
for this family are included below.

\section{The plane as a space of projections}\label{sec:model}

\subsection{The multiplication identities used below}
We give the construction explicitly to keep track of the order of
octonionic products. One may take \(\mathbb{H}\) to be the associative
real algebra of complex matrices
\(\left(\begin{smallmatrix}a&b\\-\bar b&\bar a\end{smallmatrix}\right)\).
Quaternionic conjugation is conjugate transpose in this model.
Direct multiplication gives \(u\bar u=|u|^2 I\), where
\(|u|^2=|a|^2+|b|^2\), and \(\operatorname{Re}u=\tfrac12\operatorname{tr} u\).
Thus the norm is multiplicative and the real part of a product of
quaternions is unchanged by cyclic permutation.

On \(\mathbb{O}=\mathbb{H}\oplus\mathbb{H}\) define
\[
 (a,b)(c,d)=(ac-\bar d b,\,da+b\bar c),\qquad
 \overline{(a,b)}=(\bar a,-b),\qquad |(a,b)|^2=|a|^2+|b|^2 .
\]
The unit is \(1=(1,0)\). The conjugate of the displayed product is
\((\bar c\bar a-\bar b d,-da-b\bar c)=(\bar c,-d)(\bar a,-b)\).
In particular \(x\bar x=\bar x x=|x|^2\) and
\(x+\bar x=2\operatorname{Re}x\). With the real inner product
\(\langle x,y\rangle=\operatorname{Re}(x\bar y)\), expanding the norm gives
\begin{align*}
 |ac-\bar d b|^2
   &=|a|^2|c|^2+|d|^2|b|^2-2\operatorname{Re}(ac\bar b d),\\
 |da+b\bar c|^2
   &=|d|^2|a|^2+|b|^2|c|^2+2\operatorname{Re}(dac\bar b).
\end{align*}
The terms with real parts cancel by cyclicity in \(\mathbb{H}\). Their sum
therefore proves \(|xy|^2=|x|^2|y|^2\) in \(\mathbb{O}\).

Write \(L_a x=ax\) and \(R_a^{\rm mult}x=xa\) for the real linear
maps of left and right multiplication. Polarizing the norm identity
in \(x\) gives \(L_a^*L_a=|a|^2 I\). Applying this to \(1+sa\)
with \(s\in\mathbb{R}\) and comparing the coefficients of \(s\) gives
\(L_a+L_a^*=2\operatorname{Re}(a)I\). Thus \(L_a^*=L_{\bar a}\).
The same argument on the right yields
\begin{equation}\label{eq:oct}
 \langle ab,c\rangle=\langle b,\bar a c\rangle=\langle a,c\bar b\rangle,\qquad
 a(\bar a b)=|a|^2 b,\qquad (b\bar a)a=|a|^2 b .
\end{equation}
For the last two identities one uses the equalities for \(a\) and
for \(\bar a\). In particular they do not require associativity.

\subsection{An ambient Euclidean space}
Let \(\mathcal{J}\) be the real vector space of Hermitian \(3\times3\)
octonionic matrices. The symbol \(^{\dagger}\) means conjugate
transpose, and \(XY\) denotes the ordinary row-by-column sum of
products of two entries. We use
\[
 X\circ Y=\tfrac12(XY+YX),\qquad
 \langle X,Y\rangle_{\mathcal{J}}=2\operatorname{tr}(X\circ Y).
\]
On a Hermitian matrix the squared norm is twice the sum of the
squares of the diagonal entries plus four times the sum of the squared
norms of the entries below the diagonal. This proves positive
definiteness and specifies the scale.

Put \(U=\mathbb{R}\oplus\mathbb{O}\), \(S=\mathbb{O}\oplus\mathbb{O}\), both with their real
Euclidean metrics. For \(a,b\in\mathbb{R}\), \(v=(\lambda,d)\in U\)
and \(z\in S\) write an element of \(\mathcal{J}\) as
\begin{equation}\label{eq:J}
 X(a,b,v,z)=
 \begin{pmatrix}a&z^\dagger\\z&b I_2+T(v)\end{pmatrix},
 \qquad T(\lambda,d)=\begin{pmatrix}\lambda&d\\\bar d&-\lambda\end{pmatrix}.
\end{equation}
The squared norm of \(X\) is \(2a^2+4b^2+4|v|^2+4|z|^2\).
We distinguish \(T(v)\) from the real linear operator on \(S\)
given by multiplying a column by this matrix,
\[
 P(v)(z_1,z_2)=(\lambda z_1+d z_2,\,\bar d z_1-\lambda z_2).
\]
We have \(T(v)^2=|v|^2 I_2\) by matrix multiplication.
Separately, \eqref{eq:oct} implies that \(P(v)\) is symmetric and
\(P(v)^2=|v|^2 I_S\). For instance the first component of the
square is \(\lambda^2 z_1+d(\bar d z_1)\). Polarization yields
\begin{equation}\label{eq:Cliff}
                   P(v)P(w)+P(w)P(v)=2\langle v,w\rangle I_S .
\end{equation}

Define \(\mu(z)\in U\) by the traceless part of \(zz^\dagger\).
Explicitly,
\begin{equation}\label{eq:mu}
 zz^\dagger=\tfrac12|z|^2 I_2+T(\mu(z)),\qquad
 \mu(z)=\bigl((|z_1|^2-|z_2|^2)/2,\ z_1\bar z_2\bigr).
\end{equation}
Then \(2\langle \mu(z),v\rangle=\langle P(v)z,z\rangle\), since
\(\langle d z_2,z_1\rangle=\langle d,z_1\bar z_2\rangle\) and the two off-diagonal
terms in \(\langle P(v)z,z\rangle\) are equal. Squaring \eqref{eq:J}
now gives the useful identity
\begin{equation}\label{eq:sq}
 X(a,b,v,z)^2=
 X\bigl(a^2+|z|^2,\ b^2+|v|^2+\tfrac12|z|^2,\
             2bv+\mu(z),\ (a+b)z+P(v)z\bigr).
\end{equation}

\subsection{Charts, the pole and the opposite line}
Take as the definition of the Cayley plane the projection model
\[
 M=\{p\in\mathcal{J}:p^2=p,\ \operatorname{tr} p=1\},\qquad
 o=\operatorname{diag}(1,0,0),\qquad g_0=\langle \cdot,\cdot\rangle_{\mathcal{J}}\big|_{TM}.
\]
It is closed and bounded in \(\mathcal{J}\), since
\(\langle p,p\rangle_{\mathcal{J}}=2\operatorname{tr}(p^2)=2\). Write \(p=X(a,b,v,z)\) and
introduce the global function
\begin{equation}\label{eq:q}
                         q(p)=1-a=1-p_{11}.
\end{equation}
The projection and trace equations imply
\[
 2b=1-a,\qquad |z|^2=a(1-a),\qquad a v=\mu(z).
\]
In particular \(0\le a\le1\). If \(a>0\), the lower block is
\(zz^\dagger/a\) by \eqref{eq:mu}. With \(x=z/a\) the matrix becomes
\begin{equation}\label{eq:chart}
 p(x)=\frac{1}{1+|x|^2}
        \begin{pmatrix}1&x^\dagger\\ x&xx^\dagger\end{pmatrix},
              \qquad x\in S.
\end{equation}
Every \(x\in S\) gives a projection. Indeed, for
\(x=(x_1,x_2)\) the \(i\)th entry of \((xx^\dagger)x\) is
\(\sum_j(x_i\bar x_j)x_j=|x|^2x_i\), by \eqref{eq:oct}. For the square
of the \(2\times2\) matrix \(xx^\dagger\), the first diagonal entry is
\(|x_1|^4+|x_1\bar x_2|^2=|x|^2|x_1|^2\), and the off-diagonal
entry is \((|x_1|^2+|x_2|^2)x_1\bar x_2\). The second diagonal entry
is obtained by interchanging the indices. These identities verify
\(p(x)^2=p(x)\) with all products bracketed as written.

Conjugation \(p\mapsto DpD^{\mathsf T}\) by any real orthogonal
\(3\times3\) matrix preserves squaring and the trace. Indeed, on
multiplying two conjugates the sum over the middle index replaces
\(D^{\mathsf T}D\) by the identity, since real scalars associate with
all entries. These maps also preserve the ambient inner product by
polarization. Permuting the diagonal positions gives three charts
of type \eqref{eq:chart}. They cover \(M\) because its diagonal
entries are nonnegative and sum to one. The inverse \(x=z/a\)
extends analytically on the ambient open set \(a>0\). Thus the
charts are embeddings with analytic transitions, and \(M\) is a
compact real analytic manifold of dimension \(16\).

At \(a=0\) we have \(z=0\), \(b=1/2\) and \(|v|=1/2\). This gives
the opposite projective line
\[
                   \mathcal L=\{X(0,1/2,v,0): |v|=1/2\}\simeq S^8 .
\]
The lower block of every such point is \(uu^\dagger\) for some
unit \(u\in S\). In fact if the top-left entry of that block is
\(d>0\) and the top-right entry is \(b_1\), then
\(|b_1|^2=d(1-d)\) and we may take
\(u=(\sqrt d,\bar b_1/\sqrt d)\). For \(d=0\) use \(u=(0,1)\).

Consequently all points of \(M\) are obtained from
\begin{equation}\label{eq:polar}
 p(r,u)=\begin{pmatrix}c^2&cs\,u^\dagger\\cs\,u&s^2uu^\dagger\end{pmatrix},
 \qquad c=\cos(r/2),\quad s=\sin(r/2),\quad
 0\le r\le\pi,\quad |u|=1 .
\end{equation}
On \(0<r<\pi\) this is an analytic parametrization with analytic
inverse \(r=2\arcsin\sqrt q\), \(u=z/(cs)\). In particular \(q=s^2\).
The points at \(r=0\) all equal \(o\), while \(r=\pi\) describes
\(\mathcal L\). The image of the connected cylinder in
\eqref{eq:polar} is connected. At the pole the map
\begin{equation}\label{eq:iota}
 \iota_o:S\longrightarrow T_oM,\qquad
 x\longmapsto\tfrac12\begin{pmatrix}0&x^\dagger\\x&0\end{pmatrix}
\end{equation}
is an isometry. It is the differential at zero of \(x\mapsto p(x/2)\)
in \eqref{eq:chart}. The factor \(1/2\) is needed because a single
off-diagonal block contributes four times its squared norm.

\section{The spin action and its two eight-dimensional summands}\label{sec:spin}

\subsection{A concrete double cover}
Choose an orthonormal basis \(b_0,\ldots,b_8\) of \(U\) with
\(b_0=(1,0)\). Put
\(P_i=P(b_i)\) and \(E_{ij}=b_i b_j^{\mathsf T}-b_j b_i^{\mathsf T}\)
for \(0\le i<j\le8\). These \(36\) matrices form a \(Q\)-orthonormal
basis of \(\mathfrak{h}=\mathfrak{so}(U)\). The operators \(P_i\) are symmetric
involutions, and distinct ones anticommute by \eqref{eq:Cliff}.
For an increasing index set \(I\) let \(P_I\) be the ordered product
with these indices, taking \(P_\varnothing=I_S\).

\begin{lemma}\label{lem:traces}
For \(1\le |I|\le8\) one has \(\operatorname{tr} P_I=0\). The \(256\) products
with \(|I|\) even form a basis of \(\operatorname{End}(S)\). An operator commuting
with all the \(P_i\) is a real multiple of the identity.
\end{lemma}
\begin{proof}
Conjugation by \(P_j\) multiplies \(P_I\) by
\((-1)^{|I|-1}\) if \(j\in I\), and by \((-1)^{|I|}\) otherwise.
For nonzero even length take \(j\in I\), and for odd length less
than nine take \(j\notin I\). The sign is negative, which proves
the trace assertion. The product \(P_I^{\mathsf T}P_J\) is up to
sign the product belonging to the symmetric difference of \(I,J\).
Two distinct even sets have nonempty even symmetric difference, of
size at most eight. Hence their products are orthogonal for the real
matrix inner product \(\operatorname{tr}(K^{\mathsf T}L)\). Each product is
orthogonal as a matrix and has squared norm \(16\).
Exactly half the \(2^9\) subsets have even size, by toggling index
zero. Their number is \(16^2\), so they form a basis. Commuting
with that basis implies commuting with every elementary matrix,
which forces a scalar operator.
\end{proof}

Consider pairs \((D,K)\in\operatorname{SO}(U)\times\operatorname{O}(S)\) with
\begin{equation}\label{eq:intertwine}
                  K P(v) K^{-1}=P(Dv)\quad(v\in U).
\end{equation}
They form a compact group \(H\), since the condition is closed and
respects products and inverses. The projection onto \(\operatorname{SO}(U)\)
has kernel \(\{(I,I),(I,-I)\}\) by Lemma~\ref{lem:traces}. To see
surjectivity, set
\begin{equation}\label{eq:rho}
              \rho(E_{ij})=\tfrac12 P_iP_j,\qquad Z\cdot x=\rho(Z)x .
\end{equation}
The operators \(\rho(E_{ij})\) are skew. The Clifford relations give
\[
 [\tfrac12P_iP_j,P_k]=\delta_{jk}P_i-\delta_{ik}P_j=P(E_{ij}b_k).
\]
For \(k\) distinct from \(i,j\), moving it past both factors gives
zero commutator. For \(k=j\) or \(i\) use \(P_k^2=I\) in the two
terms of the commutator. By linearity
\([\rho(Z),P(v)]=P(Zv)\). Hence
\((e^{sZ},e^{s\rho(Z)})\) satisfies \eqref{eq:intertwine}, since
the two sides have the same derivative equation
\(Y'=[\rho(Z),Y]\) and initial value \(P(v)\).
Every special orthogonal matrix is a product of plane rotations,
as seen by successively rotating its first column to the first basis
vector and continuing on the orthogonal complement.
Also \(e^{2\pi\rho(E_{01})}=-I\). This proves surjectivity and
connectedness, since both lifts of each rotation product can be
joined to the identity by such paths.

For completeness, near \(I\in\operatorname{SO}(U)\) the two lifts are
\(\pm\exp(\rho(\log D))\). The convergent matrix logarithm near \(I\)
is skew for orthogonal \(D\) because
\((\log D)^{\mathsf T}=\log(D^{-1})=-\log D\).
This gives analytic local charts for the double cover.
The map \(\rho\) preserves brackets. Indeed the Jacobi identity
for matrix commutators implies that
\([\rho(Z),\rho(Z')]-\rho([Z,Z'])\) commutes with every \(P(v)\).
It is skew and scalar, hence zero.

This is the usual group \(\operatorname{Spin}(9)\) in its vector and spin
representations. One can also see the identification directly in
the Clifford algebra with \(v^2=|v|^2\). Anticommutation reduces
any even monomial to a linear combination of the ordered even ones,
whose images are independent by Lemma~\ref{lem:traces}. Thus the
even algebra acts faithfully. For unit \(a\), conjugation by \(P(a)\)
sends \(P(v)\) to \(P(2\langle a,v\rangle a-v)\). Products of two unit
vectors therefore give pairs as in \eqref{eq:intertwine}. Conversely,
\(e^{sP_iP_j/2}=P_i P(\cos(s/2)b_i+\sin(s/2)b_j)\), so such
products generate every lift. This is the definition by even
products of unit vectors.

\subsection{The action on projections and its infinitesimal dual}
Act on \(\mathcal{J}\) by
\begin{equation}\label{eq:spinact}
            (D,K)X(a,b,v,z)=X(a,b,Dv,Kz).
\end{equation}
The identity for \(\mu\) following \eqref{eq:mu} gives
\[
 2\langle \mu(Kz),Dv\rangle=\langle P(Dv)Kz,Kz\rangle
                =\langle P(v)z,z\rangle=2\langle D\mu(z),Dv\rangle.
\]
Thus \(\mu(Kz)=D\mu(z)\). Equation~\eqref{eq:sq} now proves that
\eqref{eq:spinact} preserves squaring, and therefore also the product
\(\circ\) by polarization. It preserves trace and the norm, fixes \(o\),
and acts on \eqref{eq:polar} by \(u\mapsto Ku\).
Its derivative at \(o\) in the frame \(\iota_o\) is \(K\).

Define the alternating map \(B:\Lambda^2 S\to\mathfrak{h}\) by
\begin{equation}\label{eq:B}
                   Q(B(x\wedge y),Z)=\langle Z\cdot x,y\rangle.
\end{equation}
Alternation follows from skew-symmetry of \(\rho(Z)\). We sometimes
write \(B(x,y)\) for \(B(x\wedge y)\).
Set
\[
 \begin{aligned}
 V&=\ker(P_0-I)=\mathbb{O}\oplus 0,&
 W&=\ker(P_0+I)=0\oplus\mathbb{O},\\
 \mathfrak{h}_0&=\operatorname{span}\{E_{ij}:1\le i<j\le8\},&
 \mathfrak{l}&=\operatorname{span}\{E_{0j}:1\le j\le8\}.
 \end{aligned}
\]
Here \(\mathfrak{h}=\mathfrak{h}_0\oplus\mathfrak{l}\) is an orthogonal decomposition.
The elements of \(\mathfrak{h}_0\) preserve \(V,W\), and the elements of
\(\mathfrak{l}\) interchange them, by \eqref{eq:rho}. Consequently
\begin{equation}\label{eq:types}
 B(\Lambda^2 V),\ B(\Lambda^2 W)\ \subset\ \mathfrak{h}_0,\qquad
 B(V\wedge W)\ \subset\ \mathfrak{l} .
\end{equation}
In the vector representation the first summand is the lower skew
\(8\times8\) block and the second consists of off-diagonal blocks.
Matrix multiplication gives
\([\mathfrak{h}_0,\mathfrak{h}_0]\subset\mathfrak{h}_0\), \([\mathfrak{h}_0,\mathfrak{l}]\subset\mathfrak{l}\)
and \([\mathfrak{l},\mathfrak{l}]\subset\mathfrak{h}_0\).

\begin{lemma}\label{lem:triality}
Both \(B:\Lambda^2 V\to\mathfrak{h}_0\) and \(B:\Lambda^2 W\to\mathfrak{h}_0\)
are surjective isometries. The mixed norm is
\begin{equation}\label{eq:mixednorm}
                |B(v,w)|^2=\tfrac14|v|^2|w|^2,\qquad v\in V,\ w\in W .
\end{equation}
On \(V\) the action of \(B(v,v')\) is
\(v'v^{\mathsf T}-v(v')^{\mathsf T}\), with the analogous formula on \(W\).
\end{lemma}
\begin{proof}
For any Euclidean space \(E\) identify \(\Lambda^2 E\) with
\(\mathfrak{so}(E)\) by
\begin{equation}\label{eq:kappa}
 \kappa(x\wedge y)=yx^{\mathsf T}-xy^{\mathsf T},\qquad
 \langle \kappa(x\wedge y),L\rangle_{\mathfrak{so}(E)}
             =-\tfrac12\operatorname{tr}(\kappa(x\wedge y)L)=\langle Lx,y\rangle.
\end{equation}
Taking \(L=\kappa(z\wedge w)\) verifies the isometry and fixes its
sign. Each \(\tfrac12P_iP_j\), \(1\le i<j\le8\), has square
\(-I/4\) on \(V\). Its squared skew norm on \(V\) is \(8/8=1\).
For distinct pairs the product is proportional to a monomial
\(P_I\) of length two or four in the indices \(1,\ldots,8\).
Choose \(a\in I\) and \(b\in\{1,\ldots,8\}\setminus I\).
Conjugation by \(P_aP_b\) preserves each summand and reverses the
sign of that monomial. The trace on each summand is zero.
We obtain \(28\) orthonormal matrices in each of \(\mathfrak{so}(V),\mathfrak{so}(W)\),
both of dimension \(28\). Thus the action maps from \(\mathfrak{h}_0\)
are isometric isomorphisms. Equations~\eqref{eq:B} and
\eqref{eq:kappa} show that on each pure block \(B\) is the inverse
of the corresponding action composed with \(\kappa\).

For a unit \(v\in V\), the eight vectors \(P_0P_jv\) form an
orthonormal basis of \(W\). Indeed their pairings are
\(\langle v,P_iP_jv\rangle\), zero for \(i\ne j\) by skew-symmetry
and one for \(i=j\). By \eqref{eq:types} and \eqref{eq:B},
\[
 |B(v,w)|^2=\sum_{j=1}^8\langle \tfrac12 P_0P_jv,w\rangle^2
            =\tfrac14|w|^2.
\]
Scaling proves \eqref{eq:mixednorm}.
\end{proof}

\subsection{Transitivity and the symmetric metric}
Fix \(e=(1,0)\in S\), so \(e\in V\), and put \(V_0=V\cap e^\perp\).
By Lemma~\ref{lem:triality}, \(\mathfrak{h}_0\cdot e=V_0\) and
\(\mathfrak{l}\cdot e=W\). Thus the differential of the orbit map at the
identity maps onto \(e^\perp=T_eS^{15}\). Restricting to a complementary
\(15\)-plane in the Lie algebra and applying the inverse function
theorem gives an open neighborhood of \(e\) in the orbit. Translates
give openness at every orbit point. Compactness of \(H\) gives
closedness. The sphere is connected, so the orbit is the whole
sphere.

Let \(D_r\) be the real rotation through angle \(r/2\) in the first
two coordinates of \(\mathbb{R}^3\), with first column \((c,s,0)^{\mathsf T}\),
and put \(L_r X=D_r X D_r^{\mathsf T}\). Then \(L_r o=p(r,e)\).
Together with \eqref{eq:spinact} these isometries are transitive on
\(M\) by \eqref{eq:polar}. The element \((I,-I)\in H\) fixes \(o\)
and has differential \(-I_S\) there. Conjugating by a transitive
family supplies such an isometry at every point. This exhibits
\(g_0\) as a symmetric metric.

We detail the identification of the stabilizer to specify the
group model without invoking the classification of symmetric spaces.
Use the compact real model \(F_4=\operatorname{Aut}(\mathcal{J},\circ)\)
of the exceptional group \cite[\S4.2]{Baez}. Each automorphism fixes
the unit and preserves the trace. In fact the real trace of the
linear map \(Y\mapsto X\circ Y\) is \(9\operatorname{tr} X\). A diagonal \(X\)
contributes \(\sum_i X_{ii}\) on the diagonal subspace and
\(8\sum_{i<j}(X_{ii}+X_{jj})/2\) on the off-diagonal blocks.
An off-diagonal \(X\) sends each of those coordinate subspaces
into the sum of the other ones and contributes zero. An automorphism
conjugates the multiplication operators, which proves trace
invariance and hence invariance of \(\langle \cdot,\cdot\rangle_{\mathcal{J}}\).

An automorphism fixing \(o\) commutes with the multiplication
operator \(Y\mapsto o\circ Y\). On the \(a\)-, \((b,v)\)- and
\(z\)-spaces in \eqref{eq:J} this operator acts by \(1,0,1/2\),
respectively, as follows by retaining the first row and first column. The \(b\)-axis is
fixed since the unit and \(o\) are fixed. Orthogonality leaves
maps \(D\in\operatorname O(U)\), \(K\in\operatorname O(S)\) on the
remaining two spaces. Comparing the \(z\)-entries of the squares
in \eqref{eq:sq} gives \eqref{eq:intertwine}. Finally
\(P_0\cdots P_8\) commutes with each \(P_i\) and is invertible,
hence it is a nonzero scalar. For any orthonormal basis the product
of its nine Clifford matrices equals its alternating average over
all permutations, because different factors anticommute.
Multilinearity of this alternating average gives
\[
 K(P_0\cdots P_8)K^{-1}
      =P(Db_0)\cdots P(Db_8)=\det(D)\,P_0\cdots P_8 .
\]
Thus \(\det D=1\), and the stabilizer is exactly \(H\).
The orbit map has a local section at \(o\). Indeed the curves
\(h L_r h^{-1}\) for \(h\in H\) give every unit velocity there.
Take sixteen such curves with basis velocities and multiply them
with independent parameters. The inverse function theorem applied
to their orbit map gives a local section, and translation gives
sections elsewhere. The analytic inverse function theorem gives
analytic sections, since both the curves and the orbit map in
their parameters are analytic. For a section \(s\) on an open
set \(\mathcal U\subset M\), the maps
\[
  (p,h)\longmapsto s(p)h,\qquad
  g\longmapsto \bigl(go,s(go)^{-1}g\bigr)
\]
identify \(\mathcal U\times H\) with the subset of \(F_4\) over
\(\mathcal U\). The second component in the inverse belongs to
\(H\) because it fixes \(o\). Both maps are analytic in the
displayed matrix coordinates, using the charts for \(H\) above.
This gives the Lie group charts, since multiplication and inversion
in them are restrictions of analytic matrix operations followed
by the same inverse formula. It also identifies \(M=F_4/H\)
analytically. Only the explicit isometries will be needed for
the curvature argument.

\section{The symmetric curvature operator and its obstruction}\label{sec:curv}

\subsection{What may be changed by a four-form}
For a linear map \(L\) we write \(\Lambda^2 L(x\wedge y)=Lx\wedge Ly\).
A symmetric bilinear form on bivectors is called a representative of
\(\mathcal{R}\) if its quadratic form agrees with that of \(\mathcal{R}\) on all simple
bivectors. We always work with covariant bilinear forms, so that a
change of variables uses pullback in both entries.

\begin{lemma}\label{lem:four}
If a symmetric form \(N\) on \(\Lambda^2 E\) satisfies
\(N[x\wedge y]=0\) for all \(x,y\in E\), it comes from a unique
alternating four-form on \(E\). Consequently the representatives
of \(\mathcal{R}\) are exactly \(\mathcal{R}+\Lambda^4 E^*\).
\end{lemma}
\begin{proof}
Evaluate \(N[x\wedge(y+z)]\) and subtract the two diagonal
terms. This gives \(2N(x\wedge y,x\wedge z)=0\).
The multilinear expression \(N(x\wedge y,z\wedge w)\) is skew in
each pair and symmetric upon exchange of pairs. A repetition within
one pair makes a wedge zero. A repetition between pairs can be moved
to positions one and three by swaps within pairs, where the value
just obtained applies. Thus the expression vanishes whenever any
two arguments agree. Substituting their sum into those two positions
shows skew-symmetry under that transposition. This proves full
alternation. Uniqueness follows by evaluation on the spanning
simple bivectors, and the converse follows by repetition.
In particular, under \(\Lambda^2 L\) this difference becomes the
ordinary pullback \(L^*\omega\), since each of the four slots receives
\(L\). If \(N\) also satisfies the first Bianchi identity, the cyclic
sum of its four-form over the first three positions is \(3N\), hence
\(N=0\).
\end{proof}

\subsection{The curvature symmetries and the cyclic projection}
We spell out the algebra that will be used each time we change
representatives. For the Levi-Civita connection the curvature
satisfies
\[
 A(x,y,z,w):=g(R(x,y)w,z)
      =-A(y,x,z,w)=-A(x,y,w,z).
\]
The first sign follows from the definition. For the second, expand
\((XY-YX-[X,Y])g(W,Z)=0\) using metric compatibility. The
terms with one derivative on each field cancel in pairs, leaving
\(g(R(X,Y)W,Z)+g(W,R(X,Y)Z)=0\).
For the first Bianchi identity, cyclic summation of the definition
of \(R(X,Y)Z\) gives
\[
 \sum_{\rm cyc}R(X,Y)Z
   =\sum_{\rm cyc}\bigl(\nabla_X[Y,Z]-\nabla_{[Y,Z]}X\bigr)
   =\sum_{\rm cyc}[X,[Y,Z]]=0
\]
by torsion freeness and Jacobi. With the last skew-symmetry this
is \(A(x,y,z,w)+A(y,z,x,w)+A(z,x,y,w)=0\).

The interchange of pairs follows from these identities. Write
\(A_{1234}=A(x_1,x_2,x_3,x_4)\). The cyclic sums on \(123\)
and \(124\), with the two skew-symmetries, give
\[
 2A_{1234}=A_{2341}+A_{3142}+A_{2413}+A_{4123}.
\]
The sum of the first and third terms equals \(A_{3412}\) by the
cyclic identity on \(234\), and the sum of the second and fourth
equals \(A_{3412}\) by the one on \(341\). Thus the curvature is
indeed a symmetric bilinear form on bivectors.

For any symmetric form \(T\) on bivectors define
\begin{equation}\label{eq:cyclic}
 \mathfrak b(T)(x,y,z,w)=\tfrac13
 \bigl(T(x\wedge y,z\wedge w)+T(y\wedge z,x\wedge w)
                              +T(z\wedge x,y\wedge w)\bigr).
\end{equation}
This is the full alternating average on four arguments. In fact
the \(24\) terms group into three partitions into pairs. Each
partition has eight terms obtained from swaps within the two pairs
and exchange of the pairs. The signed terms are equal within each
group. Hence \(\mathfrak b(T)\) is a four-form, equals \(T\) for
a four-form, and is zero for a form satisfying Bianchi. In particular
if \(T\) represents a curvature tensor \(\mathcal{R}\), Lemma~\ref{lem:four}
implies \(T-\mathcal{R}=\mathfrak b(T)\).

\subsection{The second fundamental form and the Gauss equation}
We compute at \(o\) in the isometry \(\iota_o\) of \eqref{eq:iota}.
Taylor expansion of the parametrization in \eqref{eq:chart} yields
\[
 p(x/2)=o+\iota_o x+
       \tfrac14\begin{pmatrix}-|x|^2&0\\0&xx^\dagger\end{pmatrix}
       +O(|x|^3).
\]
The quadratic term is normal to \(\iota_o S\). Its second derivative
is therefore the second fundamental form,
\[
 \mathrm{II}(x,y)=
 \begin{pmatrix}-\langle x,y\rangle/2&0\\
 0&(xy^\dagger+yx^\dagger)/4\end{pmatrix}.
\]
Polarizing \eqref{eq:mu} and \(2\langle \mu(x),b_i\rangle=\langle P_i x,x\rangle\)
gives
\(xy^\dagger+yx^\dagger=\langle x,y\rangle I_2+
 \sum_{i=0}^8\langle P_i x,y\rangle T(b_i)\).
The real scalar, identity block and traceless block are orthogonal
in \(\mathcal{J}\). Their contributions to the pairing of second fundamental
forms are consequently
\begin{align}
 \langle \mathrm{II}(x,z),\mathrm{II}(y,w)\rangle_{\mathcal{J}}
 &=\bigl(\tfrac{2}{4}+\tfrac{4}{16}\bigr)\langle x,z\rangle\langle y,w\rangle
     +\tfrac{4}{16}\sum_{i=0}^8\langle P_i x,z\rangle\langle P_i y,w\rangle.
 \label{eq:II}
\end{align}

To check the Gauss equation in our convention, decompose the ordinary
ambient derivative of a tangent field as
\(D_XY=\nabla_XY+\mathrm{II}(X,Y)\). The tangent projection is
metric compatible and torsion free and hence is the Levi-Civita
connection. For a normal field \(\nu\), differentiating
\(\langle \nu,Z\rangle=0\) gives
\(\langle D_X\nu,Z\rangle=-\langle \nu,\mathrm{II}(X,Z)\rangle\).
Apply these decompositions to
\(D_XD_YW-D_YD_XW-D_{[X,Y]}W=0\) and take its pairing with \(Z\).
The tangential derivatives give \(g_0(R_0(X,Y)W,Z)\). Moving the
two normal contributions to the other side gives
\[
 \mathcal{R}_0(x\wedge y,z\wedge w)
  =\langle \mathrm{II}(x,z),\mathrm{II}(y,w)\rangle_{\mathcal{J}}
      -\langle \mathrm{II}(x,w),\mathrm{II}(y,z)\rangle_{\mathcal{J}},
\]
where \(R_0=R_{g_0}\) and \(\mathcal{R}_0=\mathcal{R}_{g_0}\).
Inserting \eqref{eq:II} proves, as an operator using the Euclidean
metric on \(\Lambda^2 S\),
\begin{equation}\label{eq:gauss}
                   \mathcal{R}_0=\tfrac34 I+\tfrac14\sum_{i=0}^8\Lambda^2P_i .
\end{equation}
The cyclic sum over \(x,y,z\) of the preceding Gauss expression
vanishes term by term in pairs, by symmetry of \(\mathrm{II}\).
This also verifies the first Bianchi identity with the slots we use.

\subsection{Diagonalization and the normalization of \(B\)}
\begin{proposition}\label{prop:spectrum}
In the symmetric metric,
\[
       \mathcal{R}_0(\xi,\eta)=Q(B\xi,B\eta),\qquad
       \operatorname{spec}(\mathcal{R}_0)=\{2\ \text{with multiplicity }36,\
                                   0\ \text{with multiplicity }84\}.
\]
In particular \(\mathcal{R}_0[\xi]=|B\xi|^2\), with no additional factor.
The sectional curvatures range from \(1/4\) to \(1\).
\end{proposition}
\begin{proof}
The product \(P_I\) is skew when \(|I|=2\) or \(3\), since reversing
its order uses \(|I|(|I|-1)/2\) transpositions. The products of those
two lengths are mutually orthogonal by the trace argument in
Lemma~\ref{lem:traces}, now using symmetric differences of size at
most six. There are \(\binom92+\binom93=36+84=120\), exactly
\(\dim\mathfrak{so}(S)\). Via \(\kappa\) in \eqref{eq:kappa}, the action
of \(\Lambda^2P_j\) is conjugation by \(P_j\). On a product of
length \(k\) the sum of the nine conjugations has eigenvalue
\[
            k(-1)^{k-1}+(9-k)(-1)^k=(-1)^k(9-2k).
\]
For \(k=2,3\) these are \(5,-3\), respectively. Formula~\eqref{eq:gauss}
therefore assigns eigenvalues \(2,0\) to the two spaces.

Equations~\eqref{eq:B} and \eqref{eq:kappa} identify
\(\kappa B^*E_{ij}=\tfrac12P_iP_j\). These \(36\) matrices are
orthogonal and each has squared skew norm
\(-\tfrac12\operatorname{tr}(-I_S/4)=2\). The operator \(B^*B\) is the sum
of the rank-one operators of these vectors, since the \(E_{ij}\)
are \(Q\)-orthonormal. It is twice the projection onto the length-two
space. This proves the equality on all bivectors.

To compute a sectional curvature at \(o\), transitivity on the unit
sphere lets us take the first unit vector to be \(e\). Write the
second as \(v+w\), with \(v\in V_0\), \(w\in W\) and
\(|v|^2+|w|^2=1\). Orthogonality of the images in \eqref{eq:types}
and Lemma~\ref{lem:triality} give
\[
        |B(e,v+w)|^2=|v|^2+\tfrac14|w|^2.
\]
This realizes every value in the asserted interval. Transitivity
on \(M\) carries the calculation to every point.
\end{proof}

\subsection{Why the symmetric metric fails strong positivity}
\begin{proposition}[Bettiol--Mendes {\cite[Proposition~3.4]{BM}}]
\label{prop:obstruction}
No four-form makes \(\mathcal{R}_0\) positive definite at even one point of
the Cayley plane.
\end{proposition}
\begin{proof}
It suffices to work at \(o\). We give a finite averaging argument.
Let \(\Gamma\) be the inverse image in \(H\) of the signed
permutation matrices of determinant one on \(U\). This is finite,
as each such matrix has two lifts. On \(\mathfrak{so}(S)\) the action is
conjugation by \(K\), since \(\kappa(Kx\wedge Ky)=K\kappa(x\wedge y)K^{-1}\).
A diagonal sign change with signs \(\epsilon_i\), \(\prod_i\epsilon_i=1\),
acts on \(P_I\) by the character \(\prod_{i\in I}\epsilon_i\).

These characters are distinct on the subsets of size two or three.
For two different sets pick one index in their symmetric difference
and one outside it, which is possible since that difference has
size at most six. Change exactly those two signs. The characters
then have opposite values. Hence an operator commuting with all
these changes must be diagonal in our \(120\) basis vectors. A
permutation of the nine indices can always be accompanied by a sign
to give determinant one. Such permutations are transitive on subsets
of either fixed size. It follows that every \(\Gamma\)-invariant
symmetric operator is a linear combination of the two projections,
equivalently of \(I\) and \(\mathcal{R}_0\).

An invariant four-form would therefore have the form \(aI+b\mathcal{R}_0\)
as an operator. Evaluating its quadratic form on unit simple bivectors
of sectional curvatures \(1\) and \(1/4\) gives \(a+b=0\) and
\(a+b/4=0\), so it vanishes. If \(\mathcal{R}_0+\omega\) were positive
definite, the average of its pullbacks by \(\Gamma\) would still be
positive definite, since its value on any nonzero bivector is an
average of strictly positive numbers. Its average is \(\mathcal{R}_0\),
which has kernel dimension \(84\). This is the contradiction.
The same averaging on that invariant kernel alone shows that
no four-form can be positive definite even on the kernel.
Indeed its average there is the restriction of the zero form.
\end{proof}

\section{The orbit map, radial geometry and the cut locus}\label{sec:orbit}

\subsection{Transport to a fixed sixteen-dimensional space}
The construction \eqref{eq:metric} is intrinsic. All the action
fields are analytic by \eqref{eq:spinact}. If \(Z_a\) is a
\(Q\)-orthonormal basis of \(\mathfrak{h}\) and \(Z_a^\#(p)=A_pZ_a\), then
\begin{equation}\label{eq:orbit-sum}
 AA^*x=\sum_a g_0(x,Z_a^\#)Z_a^\#,\qquad
 f=\sum_a g_0(Z_a^\#,Z_a^\#).
\end{equation}
These expressions are analytic even where some action fields vanish.
For \(h\in H\), differentiating
\(h\exp(sZ)p=\exp(s\operatorname{Ad}_hZ)hp\) gives \(dh\,A_p Z=A_{hp}\operatorname{Ad}_h Z\).
In the vector representation \(\operatorname{Ad}_h\) acts by orthogonal
conjugation, which preserves \(Q\) by cyclicity of trace. Thus
\(AA^*\) is \(H\)-equivariant and \(f\) is invariant. The identity
\(g_0(C_t x,x)=|x|^2+t|A^*x|^2\) gives invertibility for \(t\ge0\).
The analytic inverse matrix formula proves analyticity of \(g_t\).

By the transitivity in Section~\ref{sec:spin} it is enough for a pointwise
calculation to take \(p=p(r,e)\). Identify \(T_pM\) isometrically for
\(g_0\) with \(S\) by
\[
                       \iota_r x=L_r(\iota_o x).
\]
The maps \(L_r\) are linear ambient isometries. Thus the symmetric
curvature in this frame is \(B^*B\) at every \(r\). At a general
point \(p(r,u)\) choose \(h=(D,K)\in H\) with \(Ke=u\) and
use \(dh\circ\iota_r\). In this frame the adjoint formula below
has the extra factor \(\operatorname{Ad}_h\) on its right hand side by
equivariance. The bracket is equivariant and \(Q\) is invariant,
so all norm identities are unchanged. At \(r=\pi\) more than
one ray can end at the chosen point. We use one such frame for
pointwise estimates and prove independence of the global modifying
form in Section~\ref{sec:global}.

\begin{lemma}\label{lem:adjoint}
For \(Z\in\mathfrak{h}\), write \(Z\cdot e=v_Z+w_Z\) with \(v_Z\in V_0\)
and \(w_Z\in W\). The orbit map and its adjoint in the frame
\(\iota_r\) satisfy
\begin{align}
 \iota_r^{-1} A_p Z&=\sin r\,v_Z+2s\,w_Z, \label{eq:A}\\
 A_p^*\iota_r(v+w)&=\sin r\,B(e,v)+sJw,\qquad Jw=2B(e,w),
         \quad v\in V,\quad w\in W .\label{eq:Astar}
\end{align}
The map \(J:W\to\mathfrak{l}\) is an isometry onto \(\mathfrak{l}\). These
identities include \(r=0,\pi\).
\end{lemma}
\begin{proof}
Write the velocity \(Z\cdot e=(a,b)\) in octonion coordinates.
It is perpendicular to \(e\), so \(\operatorname{Re}a=0\). In
\eqref{eq:polar} let \(u\) move with this velocity. The derivative
of \(uu^\dagger\) at \(e\) is
\(\left(\begin{smallmatrix}0&\bar b\\b&0\end{smallmatrix}\right)\),
since the first diagonal derivative is \(a+\bar a=0\). It follows that
\[
 A_p Z=
 \begin{pmatrix}
 0&cs\,\bar a&cs\,\bar b\\
 cs\,a&0&s^2\bar b\\
 cs\,b&s^2 b&0
 \end{pmatrix}.
\]
Conjugate by \(D_r^{\mathsf T}\) on the left and \(D_r\) on the right.
The upper \(2\times2\) block is \(cs\,a\) times the real matrix
\(\left(\begin{smallmatrix}0&-1\\1&0\end{smallmatrix}\right)\),
which commutes with rotations. The last row in its first two
places becomes
\[
     (cs\,b,s^2 b)
          \begin{pmatrix}c&-s\\s&c\end{pmatrix}
                =(s b,0).
\]
Consequently \(L_r^{-1}A_pZ=\iota_o(2cs\,a,2s b)\).
This proves \eqref{eq:A} since \(2cs=\sin r\). Taking the pairing
with \(v+w\) gives
\[
  \sin r\,\langle Z\cdot e,v\rangle+2s\,\langle Z\cdot e,w\rangle
       =Q\bigl(Z,\sin r\,B(e,v)+2sB(e,w)\bigr),
\]
which is \eqref{eq:Astar}. By \eqref{eq:mixednorm},
\(|2B(e,w)|=|w|\). Its image lies in \(\mathfrak{l}\) and the two spaces
have dimension eight. None of these calculations divides by a
trigonometric function.
\end{proof}

The three orthogonal spaces \(\mathbb{R} e,V_0,W\) have dimensions \(1,7,8\).
In \eqref{eq:Astar} the two nonzero image spaces are orthogonal.
Also \(v\mapsto B(e,v)\) is an isometry on \(V_0\). Polarizing the
squared norm of the adjoint gives the following eigenvalues.
\begin{center}
\begin{tabular}{@{}lccc@{}}
\toprule
Space in the frame \(\iota_r\)&\(\mathbb{R} e\)&\(V_0\)&\(W\)\\
\midrule
\(AA^*\)&\(0\)&\(\sin^2 r\)&\(s^2\)\\
\(C_t\)&\(1\)&\(1+t\sin^2 r\)&\(1+ts^2\)\\
\bottomrule
\end{tabular}
\end{center}
In particular \(I\le C_t\le2I\) for \(0\le t\le1\). The trace is
\begin{equation}\label{eq:f}
 f=7\sin^2 r+8\sin^2(r/2)=36q-28q^2 .
\end{equation}
This gives a second direct verification of the smoothness of the
function to be used in the conformal change.

\subsection{Polar coordinates and their range}
The radial derivative of \(p(r,e)\) is \(\iota_r e\). Indeed the
derivative of \(D_r oD_r^{\mathsf T}\), conjugated back by
\(D_r^{\mathsf T}\), has entries \(1/2\) in positions \(12,21\)
and all other entries zero. An angular velocity \(v+w\in e^\perp\)
gives \(\iota_r(\sin r\,v+2s w)\) by the preceding proof.
To describe the splitting at another unit \(u\), transport \(V_0,W\)
by any \(K\) taking \(e\) to \(u\). This is well defined. The equality
\(2\mu(e)=b_0\) and equivariance of \(\mu\) show that a stabilizer
of \(e\) fixes \(b_0\) in \(U\), hence commutes with \(P_0\) on
\(S\). It therefore preserves both \(V_0,W\). Equivalently the two
spaces at \(u\) are the \(+1\) and \(-1\) eigenspaces of
\(P(2\mu(u))\) on \(u^\perp\). The projectors
\((I\pm P(2\mu(u)))/2\) show that the angular splitting is analytic.

Let \(g_7,g_8\) be the restrictions of the unit sphere metric to these
two angular summands, extended by zero on the other. They are
independent of \(r\). In the coordinates \(0<r<\pi\) we have
\begin{equation}\label{eq:polar-metric}
 \begin{split}
 g_t&=dr^2+a_t^2 g_7+b_t^2 g_8,\\
 a_t(r)&=\frac{\sin r}{\sqrt{1+t\sin^2 r}},\qquad
 b_t(r)=\frac{2\sin(r/2)}{\sqrt{1+t\sin^2(r/2)}} .
 \end{split}
\end{equation}
Indeed each angular squared length in \(g_0\) is divided by the
corresponding eigenvalue of \(C_t\). The radial coefficient is \(1\),
and the three summands remain orthogonal. The angular distributions
need not be tangent to factors of a local product.

We verify that \(r\) really is the distance to \(o\), both for
\(g_0\) and for \(g_t\). Radial arcs have speed one.
On the regular set \(|dr|_{g_t}=1\), so a curve there has length
at least the absolute change of \(r\). For a curve from \(o\)
to a point with parameter \(R>0\), take \(0<\epsilon<R/2\).
Stop at the first time \(r=R-\epsilon\) and begin at the last
preceding time \(r=\epsilon\). This subarc lies in \(0<r<\pi\)
and has length at least \(R-2\epsilon\). Letting \(\epsilon\)
tend to zero proves the assertion, including \(R=\pi\).
The curves \(p(r,u)\) are geodesics on the regular interval, since
the radial direction is unit and orthogonal to the angular directions
and \(\nabla_{\partial_r}\partial_r=0\) by the metric connection
formula. They are smooth up to both ends by \eqref{eq:polar}, so
the geodesic equation holds at the ends by continuity. Their initial
velocities \(\iota_o u\) exhaust the unit sphere.

The inverse coordinates are unique for \(0<r<\pi\). At \(r=\pi\)
the directions \(u,-u\) have the same endpoint and are distinct
initial velocities. Moreover
\(p(\pi+\epsilon,u)=p(\pi-\epsilon,-u)\) by the trigonometric
formula, so the radial geodesic immediately ceases to minimize.
This proves that the cut locus is precisely \(\mathcal L\).
All subsequent pointwise computations there may use any of its
radial presentations.

\section{The curvature of the Cheeger deformation}\label{sec:cheeger}

\subsection{A submersion without a singular quotient}
Use the bi-invariant metric on \(H\) obtained by translating \(Q\).
It is bi-invariant because \(Q\) is invariant under conjugation.
For \(t>0\) equip \(M\times H\) with \(\bar g=g_0+t^{-1}Q\)
and define
\[
              \pi(p,h)=h^{-1}p .
\]
The fibres are exactly the orbits of the isometric diagonal action
\(k(p,h)=(kp,kh)\). The second component makes this action free
even when \(p\) has a stabilizer in \(H\). At \((p,1)\),
\[
 d\pi(x,U)=x-A_p U,\qquad
 \ker d\pi=\{(A_p Z,Z):Z\in\mathfrak{h}\}.
\]
The differential is surjective because \(d\pi(x,0)=x\). At other
points this follows by the diagonal action. The vector
\[
                 \bar x=(x,-t A_p^*x)
\]
is orthogonal to every \((A_pZ,Z)\), since the two terms of the
pairing are \(g_0(x,A_pZ)\) and \(-Q(A_p^*x,Z)\). It maps to
\(C_t x\). Moreover,
\begin{align}
 \bar g(\bar x,\bar y)
    &=g_0(x,y)+tQ(A_p^*x,A_p^*y)
      =g_0(x,C_t y)=g_t(C_t x,C_t y). \label{eq:lift}
\end{align}
Thus \(\pi\) is a Riemannian submersion to the metric in
\eqref{eq:metric}, including above \(o\) and \(\mathcal L\).
The horizontal space, by definition the orthogonal complement
of the kernel of \(d\pi\), has constant dimension \(16\).

\subsection{The submersion identity with its sign}
We include the curvature calculation of O'Neill \cite{ON}.
For a Riemannian submersion write \(\bar X,\bar Y\) for horizontal
lifts of fields \(X,Y\) on the base, and let \(\mathcal V,\mathcal H\)
denote vertical and horizontal projection. A bracket of a lift
with a vertical field is vertical. This follows by applying the
bracket to any function pulled back from the base, since a vertical
field kills such functions and a lift differentiates them by the
corresponding base field. The same test shows that
\(\mathcal H[\bar X,\bar Y]\) lifts \([X,Y]\).

For clarity, the connection formula used below is
\begin{align}
 2g(\nabla_XY,Z)
 &=Xg(Y,Z)+Yg(Z,X)-Zg(X,Y)\notag\\
 &\quad-g(X,[Y,Z])+g(Y,[Z,X])+g(Z,[X,Y]).\label{eq:koszul}
\end{align}
It follows by expanding the three derivatives by metric compatibility
and using \(\nabla_XY-\nabla_YX=[X,Y]\).
For three horizontal lifts the right hand side is the pullback of
the corresponding expression downstairs. With the third field
vertical, all but the last term vanish. Indeed the first two
pairings are identically zero, the third is pulled back from the
base, and the first two brackets are vertical. We obtain
\[
 \bar\nabla_{\bar X}\bar Y
      =\overline{\nabla_XY}+\mathcal A_{\bar X}\bar Y,
 \qquad \mathcal A_{\bar X}\bar Y
      =\tfrac12\mathcal V[\bar X,\bar Y].
\]
The second term is tensorial in both horizontal arguments, since
derivatives of scalar coefficients in the bracket multiply horizontal
vectors. In particular it is alternating.

Set \(N=\mathcal A_{\bar X}\bar Y\).
We pair each term of \(\bar R(\bar X,\bar Y)\bar Y\) with \(\bar X\).
The term \(\bar\nabla_{\bar X}\bar\nabla_{\bar Y}\bar Y\) gives
only the base contribution, since \(\mathcal A_{\bar Y}\bar Y=0\).
For the term with \(\bar\nabla_{\bar Y}\bar\nabla_{\bar X}\bar Y\)
the additional pairing before its minus sign is
\[
 \bar g(\bar\nabla_{\bar Y}N,\bar X)
    =-\bar g(N,\bar\nabla_{\bar Y}\bar X)
    =-\bar g(N,-N)=|N|^2_{\bar g}.
\]
The remaining bracket is \(\overline{[X,Y]}+2N\). Since
\([N,\bar Y]\) is vertical, torsion freeness gives
\(\bar g(\bar\nabla_N\bar Y,\bar X)
=\bar g(\bar\nabla_{\bar Y}N,\bar X)\).
This contributes another \(2|N|_{\bar g}^2\) before its minus sign.
It follows that the curvature numerator of the base is
\begin{equation}\label{eq:ON}
                \mathcal{R}_g[X\wedge Y]=\mathcal{R}_{\bar g}[\bar X\wedge\bar Y]
                                     +3|N|_{\bar g}^2 .
\end{equation}
No orthonormality or division by an area is used.

\subsection{The group coefficient and the full representative}
For left invariant fields on \(H\), all derivative terms in
\eqref{eq:koszul} vanish. Invariance
\(Q([U,V],W)=Q(U,[V,W])\) makes the remaining cyclic pairings
equal up to their displayed signs. Thus \(\nabla_UV=[U,V]/2\),
also for \(t^{-1}Q\). The Jacobi identity gives
\[
 R_H(U,V)W=\tfrac14[U,[V,W]]-\tfrac14[V,[U,W]]
                 -\tfrac12[[U,V],W]=-\tfrac14[[U,V],W].
\]
The numerator is
\((t^{-1}Q)(R_H(U,V)V,U)=|[U,V]|_Q^2/(4t)\).
For \(\bar x,\bar y\) as in \eqref{eq:lift} it is therefore
\begin{equation}\label{eq:group}
       \frac1{4t}\big|[-tA_p^*x,-tA_p^*y]\big|_Q^2
                       =\frac{t^3}{4}|[A_p^*x,A_p^*y]|_Q^2 .
\end{equation}
In particular both a metric scaling and the curvature factor \(1/4\)
enter this coefficient. This agrees with the bracket term in
\cite[Proposition~1.3]{Ziller}. The corresponding display in the proof
of Theorem~2.8 of \cite[arXiv version 1]{BM} prints \(t^3\) in front
of the bracket pairing. We use \eqref{eq:group} throughout.

Define linear maps on bivectors by
\[
 D_p(x\wedge y)=[A_p^*x,A_p^*y],\qquad
 \mathcal{A}_t(x\wedge y)=\mathcal A_{\bar x}\bar y .
\]
The first norm below uses \(Q\) on the Lie algebra and the last
one uses \(\bar g\) on the vertical space. The curvature of a product
is the sum of the two factor curvatures on the projected vectors.
Indeed lifts from opposite factors commute, have zero mutual pairing
and differentiate the other factor's metric to zero. Applying
\eqref{eq:koszul} gives zero mixed covariant derivatives and the
original connections within each factor. The stated curvature
identity follows by multilinearity. In view of \eqref{eq:ON}
and \eqref{eq:group}, the symmetric form \(S_t\) given by
\begin{equation}\label{eq:S}
       S_t[\xi]=\mathcal{R}_0[\xi]+\frac{t^3}{4}|D_p\xi|_Q^2
                                      +3|\mathcal{A}_t\xi|_{\bar g}^2
\end{equation}
agrees with \((\Lambda^2 C_t)^*\mathcal{R}_{g_t}\) on simple squares.
Thus \(S_t-(\Lambda^2 C_t)^*\mathcal{R}_{g_t}\) is a four-form by
Lemma~\ref{lem:four}. The formula defines \(S_t\) on all
bivectors by the three bilinear pairings. In particular \(S_t\ge0\)
everywhere. The inequality pertains to the representative \(S_t\).

\subsection{An explicit expression for the vertical square}
We record this calculation both to identify the fixed-point curvature
and to make the global four-form in Section~\ref{sec:global} computable
from the action. Let \(Z^\#(p)=A_pZ\) and let \(\nabla^0\)
denote the connection of \(g_0\). Define
\begin{equation}\label{eq:E}
 Q(\mathcal E_p(x\wedge y),Z)=g_0(\nabla^0_x Z^\#,y),\qquad
                 G_{t,p}=A_p^*A_p+t^{-1}I_{\mathfrak{h}}.
\end{equation}
The first expression is alternating in \(x,y\). Differentiating the
isometry identity for the flow of \(Z^\#\) gives
\(0=(\mathcal L_{Z^\#}g_0)(x,y)
=g_0(\nabla_x^0Z^\#,y)+g_0(x,\nabla_y^0Z^\#)\).
Here the last equality follows by expanding the Lie derivative and
the two brackets using the metric and torsion identities.

A vertical field associated with \(Z\) on \(M\times H\) is
\(\widetilde Z=(Z^\#,Z^R)\), where \(Z^R(h)=\left.\frac d{ds}\right|_0
\exp(sZ)h\) is right invariant. Let \(j_pZ=(A_pZ,Z)\).
Its induced inner product satisfies
\(\bar g(j_pZ,j_pZ')=Q(G_{t,p}Z,Z')\).
Differentiate the orthogonality of a horizontal lift to \(\widetilde Z\).
For \(U=-t A_p^*x,\ V'=-t A_p^*y\) this gives
\begin{align*}
 \bar g(\mathcal{A}_t(x\wedge y),j_p Z)
 &=-g_0(\nabla^0_x Z^\#,y)-t^{-1}Q(\nabla_U Z^R,V')\\
 &=-Q(\mathcal E_p(x\wedge y),Z)-\frac{1}{2t}Q([Z,U],V')\\
 &=-Q\bigl(\mathcal E_p(x\wedge y)+\tfrac t2 D_p(x\wedge y),Z\bigr).
\end{align*}
In the second equality, right invariant fields have the negative
Lie bracket of left invariant fields, so at the identity
\(\nabla_U Z^R=-[U,Z]/2\). The last equality uses invariance of \(Q\).
As \(j_p\) is an isomorphism onto the vertical space, solving this
linear system for the vertical vector proves
\begin{equation}\label{eq:vertical}
 |\mathcal{A}_t\xi|_{\bar g}^2=Q(G_{t,p}^{-1}Y,Y),\qquad
                   Y=\mathcal E_p\xi+\tfrac t2 D_p\xi .
\end{equation}
All terms are intrinsic. In the matrix model the derivative
\(\nabla_x^0Z^\#\) can be obtained by projecting the derivative of
the linear action field to \(T_pM\). The Gram matrix \(G_{t,p}\)
has eigenvalues at least \(t^{-1}\). These formulas prove real
analyticity for fixed \(t>0\), even at a change of orbit dimension,
and equivariance under the action, since all adjoints, brackets,
connections and pairings are preserved.

At \(o\), \(A_o=0\), so \(D_o=0\) and \(G_{t,o}^{-1}=tI\).
The derivative of \(Z^\#\) is precisely \(\rho(Z)\) in \(\iota_o\),
by differentiating \eqref{eq:spinact} on the off-diagonal block.
This derivative is tangent, and \(\mathcal E_o=B\) by \eqref{eq:B}.
Therefore \(S_t(o)=(1+3t)\mathcal{R}_0(o)\) and \(C_t(o)=I\).
Both \((1+3t)\mathcal{R}_0\) and \(\mathcal{R}_{g_t}\) obey the first Bianchi
identity and agree on simple squares at \(o\). Lemma~\ref{lem:four}
now gives the exact equality
\begin{equation}\label{eq:origin}
                   \mathcal{R}_{g_t}(o)=(1+3t)\mathcal{R}_0(o).
\end{equation}
By Proposition~\ref{prop:obstruction} the Cheeger deformation by
itself still fails strong positivity at \(o\).

\section{Two four-forms and a strict estimate on the punctured plane}\label{sec:forms}

Fix \(p\ne o\), choose the presentation in Section~\ref{sec:orbit},
and use the transported \(g_0\)-orthonormal frame. All unmarked
norms in the following argument are Euclidean on \(S\) and its
exterior powers, or \(Q\)-norms on \(\mathfrak{h}\). There is an orthogonal
decomposition
\begin{equation}\label{eq:split}
 \xi=\alpha+\beta+\gamma,\qquad
 \alpha\in\Lambda^2 V,\quad \beta\in\Lambda^2 W,\quad
 \gamma\in V\wedge W .
\end{equation}
The dimensions are \(28,28,64\). The map \(B\) is isometric on
each pure summand, but the images of the two pure summands coincide.
Also the mixed space maps to an eight-dimensional target. These
are precisely the sources of the kernel of the initial operator.
We need lower bounds that allow both cancellations at once.
Appendix~\ref{ssec:nullity} shows why each of the next two four-forms
is needed in their linear combination. At \(q=3/4\) the kernel of
\(S_t\) has both a \(21\)-dimensional pure part and a
\(48\)-dimensional mixed part. The two parts impose different sign
conditions, computed explicitly in \eqref{eq:kernel-signs}.

\subsection{A four-form on the second summand}
Use the isometry \(J:W\to\mathfrak{l}\) from \eqref{eq:Astar}. Define
\begin{equation}\label{eq:UF}
 \mathcal U(w\wedge w')=[Jw,Jw']\in\mathfrak{h}_0,\qquad
 F\beta=(\mathcal U\beta)\cdot e\in V_0 .
\end{equation}
For \(a,b\) in the vector space \(U\) put
\(E_{ab}=ab^{\mathsf T}-ba^{\mathsf T}\) in this paragraph,
writing \(E_{0a}\) for \(E_{b_0a}\). The map
\(a\mapsto E_{0a}\) is an isometry \(b_0^\perp\to\mathfrak{l}\).
If \(a,b\perp b_0\), direct multiplication gives
\[
 E_{0a}E_{0b}=-\langle a,b\rangle b_0b_0^{\mathsf T}-ab^{\mathsf T},
 \qquad [E_{0a},E_{0b}]=-E_{ab}.
\]
It follows first that \(\mathcal U:\Lambda^2 W\to\mathfrak{h}_0\) is an
isometry, because the wedges of an orthonormal basis map to an
orthonormal skew basis. If \(w,w'\) are orthonormal, choose the
corresponding orthonormal \(a,b\) with \(Jw=E_{0a}\) and
\(Jw'=E_{0b}\). By expanding in the basis \(b_i\) and using
\(\langle a,b\rangle=0\), we have
\(\rho(E_{ab})=P(a)P(b)/2\). Thus
\[
                  F(w\wedge w')=-\tfrac12 P(a)P(b)e .
\]
Both Clifford factors are orthogonal for unit arguments, so the
norm is \(1/2\). A nonzero simple bivector is its norm times
a wedge of two orthonormal vectors, by orthogonalization. Hence the
symmetric bilinear form
\begin{equation}\label{eq:Psi}
 \Psi(\beta,\beta')=\langle \beta,\beta'\rangle-4\langle F\beta,F\beta'\rangle
\end{equation}
vanishes on all simple squares in \(\Lambda^2 W\).
Lemma~\ref{lem:four} proves that it is a four-form on \(W\).
We extend by pulling back along orthogonal projection onto \(W\),
so its quadratic form on \(\xi\) is exactly
\(|\beta|^2-4|F\beta|^2\).

\subsection{The bracket component that cannot cancel}
The term \(-4|F\beta|^2\) must be offset even if the two pure
brackets have large opposite components. Define
\[
             \mathcal T(v\wedge v')=[B(e,v),B(e,v')]\in\mathfrak{h}_0.
\]
For \(v,v'\in V_0\), the two matrices on \(V\) in this commutator
are \(K_v=ve^{\mathsf T}-ev^{\mathsf T}\) and \(K_{v'}\),
by Lemma~\ref{lem:triality}. Their products give
\[
 K_v K_{v'}=-v(v')^{\mathsf T}-\langle v,v'\rangle ee^{\mathsf T},\qquad
 [K_v,K_{v'}]=v'v^{\mathsf T}-v(v')^{\mathsf T}.
\]
The commutator annihilates \(e\). For arbitrary \(v,v'\) only
their components perpendicular to \(e\) contribute, since \(B(e,e)=0\).
The isometry on \(\mathfrak{h}_0\) in the proof of Lemma~\ref{lem:triality}
therefore gives, for every \(\alpha\),
\begin{equation}\label{eq:T}
     (\mathcal T\alpha)\cdot e=0,\qquad
     |\mathcal T\alpha|=|\operatorname{pr}_{\Lambda^2 V_0}\alpha|\le|\alpha|.
\end{equation}

By the adjoint formula and the bracket types,
\begin{equation}\label{eq:Dsplit}
 \operatorname{pr}_{\mathfrak{h}_0}D_p\xi
       =\sin^2 r\,\mathcal T\alpha+s^2\mathcal U\beta
       =q\bigl(4(1-q)\mathcal T\alpha+\mathcal U\beta\bigr),
 \qquad D_p\gamma\in\mathfrak{l} .
\end{equation}
For \(Z\in\mathfrak{h}_0\), \(|Z\cdot e|\le |Z|\). To see the bound in this
normalization, complete \(e\) to an orthonormal basis of \(V\).
The sum of the squares of the entries in the first column of a skew
matrix is bounded by the sum of the squares strictly below its
diagonal. The latter is \(-\operatorname{tr}_V(\rho(Z)|_V^2)/2=|Z|^2\).
Applying the evaluation map to \eqref{eq:Dsplit} and using
\eqref{eq:T} now gives
\begin{equation}\label{eq:charge}
               |D_p\xi|^2\ \ge\
      |(\operatorname{pr}_{\mathfrak{h}_0}D_p\xi)\cdot e|^2=q^2|F\beta|^2 .
\end{equation}
At the far endpoint \(q=1\), the \(V\)-part of \(A_p^*\) vanishes,
so in fact \(D_p\xi=\mathcal U\beta\) and \(|D_p\xi|^2=|\beta|^2\).
This endpoint will also be important for the analytic construction.

\subsection{The four-form of bidegree \((2,2)\)}
Prescribe
\begin{equation}\label{eq:Phi}
 \Phi(v,v',w,w')=Q(B(v,v'),B(w,w')),\quad v,v'\in V,\quad w,w'\in W,
\end{equation}
extend by alternation, and put all other bidegrees equal to zero.
This defines a four-form uniquely. Indeed the right hand side is
alternating in each of the two pairs, which are the only permutations
preserving the indicated order of summands. Extend multilinearly
after projecting every argument onto \(V\) and \(W\).

For the mixed part set
\[
 T=\mathcal{R}_0(v\wedge w,v'\wedge w'),\qquad
 T'=\mathcal{R}_0(v\wedge w',v'\wedge w).
\]
By \eqref{eq:mixednorm}, polarizing first in \(v\) gives
\(\mathcal{R}_0(v\wedge w,v'\wedge w)=\langle v,v'\rangle|w|^2/4\).
Replacing \(w\) by \(w+w'\) and subtracting the diagonal terms gives
\[
                    T+T'=\tfrac12\langle v,v'\rangle\langle w,w'\rangle .
\]
The Bianchi identity gives
\[
 0=\mathcal{R}_0(v\wedge w,v'\wedge w')
   +\mathcal{R}_0(w\wedge v',v\wedge w')
   +\mathcal{R}_0(v'\wedge v,w\wedge w')
   =T-T'-\Phi(v,v',w,w').
\]
On the mixed block the value of the four-form is
\(\Phi(v,w,v',w')=-\Phi(v,v',w,w')=T'-T\).
Consequently it equals
\(\langle v,v'\rangle\langle w,w'\rangle/2-2T\).
These pairs of elementary mixed bivectors span the two input
spaces of the bilinear form, so this identity holds after bilinear
extension. On the three summands together it reads
\begin{equation}\label{eq:Phi-full}
 \Phi[\xi]=2Q(B\alpha,B\beta)+\tfrac12|\gamma|^2-2|B\gamma|^2 .
\end{equation}
The coefficient \(2\) of the pure cross term comes from the two
orders of the pure blocks in a symmetric quadratic form. The
other cross terms have the wrong bidegree and vanish.

\subsection{An identity on the entire bivector space}
Let
\[
    X=B\alpha+B\beta,\qquad Y=B\beta,\qquad Z=B\gamma,
    \qquad \Omega=\Psi+\tfrac14\Phi .
\]
Since \(X\in\mathfrak{h}_0\) and \(Z\in\mathfrak{l}\), they are orthogonal. Hence
\(|B\xi|^2=|X|^2+|Z|^2\).
Lemma~\ref{lem:triality} gives \(|\alpha|=|X-Y|\) and
\(|\beta|=|Y|\). In these variables \eqref{eq:Psi} and
\eqref{eq:Phi-full} give
\begin{equation}\label{eq:Omega}
 \Omega[\xi]=\tfrac12|Y|^2+\tfrac12 Q(X,Y)-4|F\beta|^2
                     +\tfrac18|\gamma|^2-\tfrac12|Z|^2 .
\end{equation}

\begin{lemma}\label{lem:square}
For every \(d\in\mathbb{R}\) we have
\begin{align}
 &|B\xi|^2+d\bigl(\Omega[\xi]+4|F\beta|^2\bigr)
                                -\tfrac d8|\xi|^2 \notag\\
 &\hspace{1.5em}=
 \left(1-\tfrac{11d}{16}\right)|X|^2
       +\tfrac d4\left|Y+\tfrac32 X\right|^2
       +\left(1-\tfrac d2\right)|Z|^2 . \label{eq:square}
\end{align}
\end{lemma}
\begin{proof}
Subtract \(d(|X-Y|^2+|Y|^2+|\gamma|^2)/8\) from
\(|X|^2+|Z|^2+d(\Omega[\xi]+4|F\beta|^2)\).
The mixed squared norm cancels. The terms in \(X,Y\) are
\[
        (1-d/8)|X|^2+\tfrac{3d}{4}Q(X,Y)+\tfrac d4|Y|^2 .
\]
Completing the square in \(Y\) subtracts \(9d|X|^2/16\) from
the coefficient of \(|X|^2\), leaving \(1-11d/16\).
The term in \(Z\) is exactly the one displayed.
\end{proof}

\begin{proposition}\label{prop:outside}
At every \(p\ne o\), for \(0<t\le1\) the metric \(g_t\) has a
pointwise curvature representative bounded below by
\begin{equation}\label{eq:outside}
                         \frac{t^3 q^2}{512}\,\mathcal{I}_{g_t}.
\end{equation}
\end{proposition}
\begin{proof}
Set \(d=t^3 q^2/16\), so \(0<d\le1/16\).
By \eqref{eq:charge},
\[
       \frac{t^3}{4}|D_p\xi|^2-4d|F\beta|^2
                  =\frac{t^3}{4}\bigl(|D_p\xi|^2-q^2|F\beta|^2\bigr)
                  \ge0 .
\]
All three terms on the right of \eqref{eq:square} are nonnegative.
Add the preceding nonnegative difference and \(3|\mathcal{A}_t\xi|^2\)
to \eqref{eq:square}. By \eqref{eq:S} this proves
\begin{equation}\label{eq:point}
        (S_t+d\Omega)[\xi]\ \ge\ \tfrac{d}{8}|\xi|^2
                                =\frac{t^3q^2}{128}|\xi|^2 .
\end{equation}
This estimate includes all bivectors in the kernel of \(B\).
Only after obtaining it do we undo the reparametrization.

By \eqref{eq:lift}, the pullback of \(g_t\) by \(C_t\) is
\(g_0(\cdot,C_t\cdot)\). In a \(g_0\)-orthonormal eigenbasis of
\(C_t\) with eigenvalues \(c_i\in[1,2]\), the induced squared
lengths on the basis bivectors are \(c_i c_j\le4\). Hence
\begin{equation}\label{eq:metricconvert}
                    \mathcal{I}_{g_t}[\Lambda^2 C_t\,\xi]\le4|\xi|^2 .
\end{equation}
Pulling \(S_t+d\Omega\) back by \(\Lambda^2 C_t^{-1}\) gives a
representative of \(\mathcal{R}_{g_t}\), since pullback preserves four-forms.
Dividing the right hand side of \eqref{eq:point} by \(4\) gives
\eqref{eq:outside}. At \(q=1\) the frame can be chosen from any
radial presentation. Only pointwise existence is asserted here.
\end{proof}

\section{The conformal change and the global lower bound}\label{sec:finish}

\subsection{The Hessian of a radial function}
We first compute a Hessian in \eqref{eq:polar-metric}. Write
\(N=\partial_r\), and take angular fields \(X,Y\) extended
independently of \(r\), so \([N,X]=[N,Y]=0\).
The bracket \([X,Y]\) is angular even when \(X,Y\) are in the
same summand and their distribution is not integrable.
Formula~\eqref{eq:koszul} gives
\[
 2g_t(\nabla^t_XN,Y)=\partial_r g_t(X,Y),\quad
 g_t(\nabla^t_X N,N)=0,\quad \nabla^t_NN=0 .
\]
For the last equality pair with \(N\) and each angular \(X\)
and use that \(g_t(N,N)=1\) and \(g_t(N,X)=0\).
Therefore the map \(X\mapsto\nabla^t_X N\) acts by \(a_t'/a_t\)
on the first angular summand and \(b_t'/b_t\) on the second, with
no cross term. The gradient of a radial function \(h\) is \(h'N\).
The eigenvalues of \(\operatorname{Hess}_{g_t}h\) relative to \(g_t\) are then
\begin{equation}\label{eq:hessrad}
         h'',\qquad h'\frac{a_t'}{a_t},\qquad h'\frac{b_t'}{b_t}
\end{equation}
in the order \(\mathbb{R} e,V_0,W\). Logarithmically differentiating the
positive coefficients for \(0<r<\pi\), we find
\begin{align*}
 \frac{a_t'}{a_t}
 &=\cot r-\frac{t\sin r\cos r}{1+t\sin^2 r}
   =\frac{\cot r}{1+t\sin^2 r},\\
 \frac{b_t'}{b_t}
 &=\tfrac12\cot(r/2)-\frac{t\sin(r/2)\cos(r/2)}{2(1+ts^2)}
   =\frac{\cot(r/2)}{2(1+ts^2)} .
\end{align*}

Differentiate \(f=7\sin^2 r+8\sin^2(r/2)\) to obtain
\[
 f'=7\sin(2r)+4\sin r=(14\cos r+4)\sin r,\qquad
 f''=14\cos(2r)+4\cos r .
\]
With \(z=\cos r=1-2q\), the three eigenvalues of
\(\operatorname{Hess}_{g_t}f\) in \eqref{eq:hessrad} become
\begin{equation}\label{eq:hesseigs}
 14(2z^2-1)+4z,\qquad
 \frac{(14z+4)z}{1+t\sin^2 r},\qquad
 \frac{(14z+4)(1+z)}{2(1+tq)} .
\end{equation}
In the last expression we used
\(\sin r\,\cot(r/2)=1+\cos r\). All expressions have finite
limits at both ends. The functions \(f,g_t\) are smooth in the
original charts. Consequently along any fixed ray the component
identities extend by continuity in the smooth frame \(\iota_r\).
In particular
\[
 df(o)=0,\quad \operatorname{Hess}_{g_t}f(o)=18g_t(o),\qquad
 df|_{\mathcal L}=0,\quad
 \text{the three limits at \(\mathcal L\) are }10,10,0 .
\]
Equivalently \(f=9r^2+O(r^4)\) at the pole, with the coefficient
\(7+8/4=9\). This computation uses no derivative of \(r\) at
either singular orbit.

\begin{lemma}\label{lem:bounds}
Uniformly for \(0\le t\le1\),
\begin{equation}\label{eq:Hbound}
 |df|_{g_t}\le11,\qquad
       -18g_t\le\operatorname{Hess}_{g_t}f\le18g_t,\qquad
       \operatorname{Hess}_{g_t}f\ge6g_t\ \ \text{where }q\le1/10 .
\end{equation}
\end{lemma}
\begin{proof}
The first inequality is \(|7\sin(2r)+4\sin r|\le11\).
The first expression in \eqref{eq:hesseigs} has absolute value
at most \(14+4\). In the others use \(|14z+4|\le18\),
\(|z|\le1\), \(0\le(1+z)/2\le1\), and the lower bound one for
\(1+t\sin^2 r\) and \(1+tq\).
For \(q\le1/10\) we have \(z\ge4/5\). In this interval the first
expression is at least \(14(7/25)+16/5=178/25\).
The second is at least \((76/5)(4/5)/2=152/25\).
The third is at least \((76/5)(9/5)/4=171/25\).
Each exceeds \(6\).
\end{proof}

\subsection{Derivation of the conformal curvature formula}
For a symmetric two-tensor \(L\) on a Euclidean space with metric \(g\),
define its Kulkarni--Nomizu product with \(g\) by
\begin{align}
 (g\mathbin{\boxtimes} L)(x\wedge y,z\wedge w)
   &=g(x,z)L(y,w)+g(y,w)L(x,z)\notag\\
   &\quad-g(x,w)L(y,z)-g(y,z)L(x,w). \label{eq:KN}
\end{align}
In a \(g\)-orthonormal eigenbasis of \(L\) the bivector basis
diagonalizes this form, with eigenvalues \(\lambda_i+\lambda_j\).
In particular \(g\mathbin{\boxtimes} g=2\mathcal{I}_g\). The cyclic sum in the first
three slots of \eqref{eq:KN} vanishes by pairwise cancellation.

Let \(\widehat{g}=e^{2u}g\). The two connections satisfy
\[
 \widehat\nabla_XY=\nabla_XY+D(X,Y),\qquad
 D(X,Y)=du(X)Y+du(Y)X-g(X,Y)\operatorname{grad}_g u.
\]
Indeed \eqref{eq:koszul} for \(e^{2u}g\) gives the original
expression multiplied by \(e^{2u}\) plus the three derivatives of
this factor. Dividing by \(2e^{2u}\) gives the displayed tensor.
Write \(U_u=\operatorname{grad}_g u\), \(H_u=\operatorname{Hess}_g u\). Substitution in the
curvature definition and cancellation of the first derivative
terms using torsion freeness give
\begin{align*}
 \widehat R(X,Y)Z-R(X,Y)Z
   &=(\nabla_XD)(Y,Z)-(\nabla_YD)(X,Z)\\
   &\quad+D(X,D(Y,Z))-D(Y,D(X,Z)).
\end{align*}
In fact the terms \(D(\nabla_XY-\nabla_YX-[X,Y],Z)\) vanish,
and those of the form \(D(Y,\nabla_XZ)\) cancel the terms with
the opposite sign from the other derivative. Metric compatibility
gives
\[
 (\nabla_XD)(Y,Z)
    =H_u(X,Y)Z+H_u(X,Z)Y-g(Y,Z)\nabla_X U_u .
\]

Take an orthonormal pair \(X,Y\) for \(g\) and write
\(a=du(X), b=du(Y)\). Evaluate at \(Z=Y\) and pair with \(X\).
The derivative terms give \(-H_u(X,X)-H_u(Y,Y)\), respectively
from \((\nabla_XD)(Y,Y)\) and \(-(\nabla_YD)(X,Y)\).
For the remaining terms use
\(D(Y,Y)=2bY-U_u\), \(D(X,Y)=aY+bX\), and
\(D(X,U_u)=|U_u|^2 X\). This gives
\[
 \begin{aligned}
 g(D(X,D(Y,Y)),X)&=2b^2-|U_u|^2,\\
 g(D(Y,D(X,Y)),X)&=-a^2+b^2 .
 \end{aligned}
\]
The difference is \(a^2+b^2-|U_u|^2\).
The metric used for the last pairing with \(\widehat R\) contributes
the factor \(e^{2u}\). We have now checked on each orthonormal
simple square the identity
\begin{equation}\label{eq:conformal}
 e^{-2u}\mathcal{R}_{\widehat{g}}=\mathcal{R}_g+
      g\mathbin{\boxtimes}\bigl(-\operatorname{Hess}_g u+du\otimes du-\tfrac12|du|_g^2 g\bigr).
\end{equation}
Every simple square is a nonnegative multiple of one of those
squares, and both sides satisfy Bianchi. Lemma~\ref{lem:four}
therefore gives equality on the full space. In particular the
Hessian contribution has the indicated minus sign.

\subsection{The uniform choice of parameter}
Set \(\lambda=\delta t^3\), \(u=-\lambda f\), and use \(g=g_t\)
in \eqref{eq:conformal}. The correction on bivectors is
\begin{equation}\label{eq:correction}
 \mathcal C=g_t\mathbin{\boxtimes}\left(\lambda\operatorname{Hess}_{g_t} f+
            \lambda^2(df\otimes df-\tfrac12|df|_{g_t}^2g_t)\right).
\end{equation}
The tensor \(g_t\mathbin{\boxtimes}(df\otimes df)\) is nonnegative by the
eigenvalue description after \eqref{eq:KN}. The last term in
\eqref{eq:correction} is \(-\lambda^2|df|_{g_t}^2\mathcal{I}_{g_t}\).
By Lemma~\ref{lem:bounds} and \(0<\lambda\le10^{-7}\),
\begin{align}
  \mathcal C&\ge (12-121\lambda)\lambda\,\mathcal{I}_{g_t}
           \ \ge\ 11\lambda\,\mathcal{I}_{g_t}
                          &&(q\le1/10),\label{eq:near}\\
  \mathcal C&\ge -(36+121\lambda)\lambda\,\mathcal{I}_{g_t}
           \ \ge\ -37\lambda\,\mathcal{I}_{g_t}
                          &&(\text{everywhere}).\label{eq:far}
\end{align}
At \(o\) the correction equals \(36\lambda\mathcal{I}_{g_t}\) exactly.

If \(q\le1/10\), use the nonnegative representative
\((\Lambda^2 C_t^{-1})^* S_t\) and \eqref{eq:near}.
If \(q\ge1/10\), use \eqref{eq:outside} and \eqref{eq:far}.
In the latter region a representative of \(\mathcal{R}_{g_t}+\mathcal C\)
has lower bound
\[
       t^3\left(\frac{1}{51200}-37\delta\right)\mathcal{I}_{g_t}
                         \ \ge\ 11\lambda\,\mathcal{I}_{g_t}.
\]
Indeed \(48\cdot10^{-7}<1/51200\).
We can thus choose at each point a four-form \(\theta_p\) with
\(\mathcal{R}_{g_t}+\theta_p+\mathcal C\ge11\lambda\mathcal{I}_{g_t}\).
For the conformal metric \(\widehat{g}=\widehat{g}_{t,\delta}\) this yields
\begin{equation}\label{eq:changebound}
 \mathcal{R}_{\widehat{g}}+e^{2u}\theta_p
   \ \ge\ 11\lambda e^{2u}\mathcal{I}_{g_t}
   =11\lambda e^{-2u}\mathcal{I}_{\widehat{g}}
   \ \ge\ 11\lambda\mathcal{I}_{\widehat{g}}.
\end{equation}
The equality uses \(\mathcal{I}_{\widehat{g}}=e^{4u}\mathcal{I}_{g_t}\).
The last inequality follows from \(u\le0\), since \(f\ge0\) by
\eqref{eq:orbit-sum}.

\subsection{From pointwise modifying forms to a smooth one}
Here is a direct globalization for each fixed \(t,\delta\).
In a coordinate coframe around a point \(p\), extend the components
of \(e^{2u(p)}\theta_p\) as constants to obtain a smooth four-form
\(\eta_p\). At \(p\) the form
\(\mathcal{R}_{\widehat{g}}+\eta_p-10\lambda\mathcal{I}_{\widehat{g}}\) is positive definite
by \eqref{eq:changebound}. On the Euclidean unit sphere of
bivector coefficients in the frame its minimum at \(p\) is positive
by compactness. Continuity of the finitely many matrix entries makes
their total change in quadratic value smaller than half this minimum
in a neighborhood. Hence the \(10\lambda\) lower bound holds on
that neighborhood. This argument is valid at the cut locus, since
the only quantity extended there is an alternating tensor at a
single point.

For explicit details of the patching, choose in each such coordinate
neighborhood a ball of radius \(2r_p\) centered at \(p\) with compact
closure in the neighborhood. Finitely many inner balls of radii
\(r_p\) cover \(M\). In each of their larger balls take
\(\psi_i=\exp(-1/(1-|x|^2/(4r_i^2)))\), extended by zero outside.
All derivatives vanish at the boundary because \(e^{-1/s}\)
times every negative power of \(s\) tends to zero as \(s\downarrow0\).
The functions \(\chi_i=\psi_i/\sum_j\psi_j\) are smooth and
nonnegative with sum one. Extending each supported product by zero
gives \(\omega=\sum_i\chi_i\eta_i\). Then
\[
          \mathcal{R}_{\widehat{g}}+\omega
           =\sum_i\chi_i(\mathcal{R}_{\widehat{g}}+\eta_i)
                          \ \ge\ 10\lambda\,\mathcal{I}_{\widehat{g}}.
\]
This proves strong positivity on all of \(M\).
There are no derivatives of the \(\chi_i\) in this inequality,
since only the four-forms are combined. In particular, the existence
and smoothness conclusion does not depend on the more explicit
construction in the next section.

\section{One real analytic four-form on the entire plane}\label{sec:global}

The pointwise proof above permits unrelated choices of radial frame
at different points. To specify a single invariant form we will
express the two tensors
\[
                   q^2\Phi,\qquad q^2(1-q)\Psi
\]
using only globally defined analytic data. The factor \(1-q\)
removes the dependence of \(\Psi\) on the radial direction at
\(\mathcal L\). We first show that this loss is harmless. The key
is that the bracket term there controls all of \(\beta\), as seen
at the end of the proof of \eqref{eq:charge}.

\subsection{A choice of coefficients that works up to the opposite line}
Retain the notation \(X,Y,Z\) of Section~\ref{sec:forms}. For \(q>0\)
put
\begin{equation}\label{eq:weights}
 k=4(1-q),\qquad d_*=\frac{t^3q^2}{64},\qquad
 L=\frac{|D_p\xi|}{q}.
\end{equation}
Here \(0\le k\le4\), \(0<d_*\le1/64\), and the group contribution
to \eqref{eq:S} is \(16d_*L^2\). In a chosen radial frame define
\begin{equation}\label{eq:theta-local}
        \Theta_t=d_*\bigl(k\Psi+\tfrac14\Phi\bigr)
        =\frac{t^3}{64}\left(4q^2(1-q)\Psi+\frac{q^2}{4}\Phi\right).
\end{equation}

\begin{lemma}\label{lem:analytic-bound}
For any radial presentation with \(0<q\le1\) and any bivector \(\xi\),
\[
 \mathcal{R}_0[\xi]+\frac{t^3}{4}|D_p\xi|^2+\Theta_t[\xi]
             \ \ge\ \frac{d_*}{8}|\xi|^2
             =\frac{t^3q^2}{512}|\xi|^2 .
\]
\end{lemma}
\begin{proof}
By \eqref{eq:charge}, \(L\ge |F\beta|\). In addition
\eqref{eq:Dsplit} gives \(L\ge|k\mathcal T\alpha+\mathcal U\beta|\).
We claim that
\begin{equation}\label{eq:weighted-psi}
             16L^2+k\Psi[\xi]\ \ge\
                           \tfrac78|Y|^2-4|X|^2 .
\end{equation}
In fact \(\Psi[\xi]=|Y|^2-4|F\beta|^2\), so the left side is
at least \((16-4k)L^2+k|Y|^2\). If \(1\le k\le4\), this
is at least \(|Y|^2\), proving the claim in this range.

Suppose \(0\le k\le1\). Since \(\mathcal U\) is an isometry
and \(|\mathcal T\alpha|\le|\alpha|=|X-Y|\), the triangle inequality
gives
\[
 |Y|=|\mathcal U\beta|
   \le |k\mathcal T\alpha+\mathcal U\beta|+k|\mathcal T\alpha|
   \le L+k|X|+k|Y|.
\]
Both sides of \((1-k)|Y|\le L+k|X|\) are nonnegative. Squaring
and using \(2Lk|X|\le L^2+k^2|X|^2\) gives
\[
  4L^2\ge 2(1-k)^2|Y|^2-4k^2|X|^2.
\]
Here \(16-4k\ge12\ge4\). Adding \(k|Y|^2\) and using
\(k+2(1-k)^2=7/8+2(k-3/4)^2\) proves \eqref{eq:weighted-psi}.

Now add \(|B\xi|^2\) and \(d_*\Phi[\xi]/4\) to \(d_*\)
times \eqref{eq:weighted-psi}. By \eqref{eq:Phi-full} the result
is bounded below by
\[
 (1-4d_*)|X|^2+(1-d_*/2)|Z|^2+
 d_*\left(\tfrac38|Y|^2+\tfrac12 Q(X,Y)+\tfrac18|\gamma|^2\right).
\]
Indeed the pure cross term is \(Q(X-Y,Y)/2\), accounting for
the change of \(7/8\) to \(3/8\). Subtract
\(d_*(|X-Y|^2+|Y|^2+|\gamma|^2)/8=d_*|\xi|^2/8\).
The coefficient of \(|Y|^2\) becomes \(d_*/8\), that of
\(Q(X,Y)\) becomes \(3d_*/4\), and that of \(|X|^2\) becomes
\(1-33d_*/8\). Completing the square leaves exactly
\[
    (1-21d_*/4)|X|^2+\tfrac{d_*}{8}|Y+3X|^2
                       +(1-d_*/2)|Z|^2 .
\]
All coefficients are nonnegative since \(d_*\le1/64\).
This proves the estimate. Notice that it has used no part of the
vertical square \(3|\mathcal{A}_t\xi|^2_{\bar g}\).
\end{proof}

\subsection{Recovering the two summands from a global Hessian}
Set \(h=\operatorname{grad}_{g_0}q\), and define the endomorphism \(K_q\) by
\(g_0(K_q x,y)=\operatorname{Hess}_{g_0}q(x,y)\). By \eqref{eq:polar},
\(q'=\tfrac12\sin r\) and \(q''=\tfrac12\cos r\).
In particular
\[
                    h=\tfrac12\sin r\,\partial_r,\qquad
                    |h|^2=q(1-q).
\]
Applying \eqref{eq:hessrad} at \(t=0\) gives the eigenvalues of \(K_q\)
on \(\mathbb{R} e,V_0,W\) respectively as
\[
 \tfrac12\cos r,\qquad \tfrac12\sin r\cot r=\tfrac12\cos r,\qquad
 \tfrac14\sin r\cot(r/2)=\tfrac12(1-q).
\]
The first two equal \(1/2-q\). Thus the analytic endomorphisms
\begin{equation}\label{eq:scaledprojs}
             V_q=(1-q)I-2K_q,\qquad W_q=2K_q-(1-2q)I
\end{equation}
are \(q\operatorname{pr}_V\) and \(q\operatorname{pr}_W\) on the regular set. Here the
projections are in the moving \(g_0\)-orthonormal frame of
Section~\ref{sec:orbit}. The two endomorphisms vanish at \(o\) and are
well defined at \(\mathcal L\) by their global definitions. We never
need to divide either one by \(q\) at the pole.

For a bivector \(\zeta\) use \(R_0(\zeta)\) for the skew endomorphism
obtained by linear extension of \(x\wedge y\mapsto R_0(x,y)\).
The next identity allows us to replace the map \(F\) in \eqref{eq:Psi}
by ordinary curvature.

\begin{lemma}\label{lem:intrinsicF}
In the transported frame on \(0<q<1\),
\[
                       F\beta=R_0(\beta)e,\qquad
               |R_0(\beta)h|^2=q(1-q)|F\beta|^2 .
\]
\end{lemma}
\begin{proof}
We first record how curvature acts as a skew endomorphism.
By \eqref{eq:B} and Proposition~\ref{prop:spectrum} we have for
any \(x,y\in S\)
\[
 g_0(R_0(\zeta)x,y)=\mathcal{R}_0(\zeta,y\wedge x)
        =Q(B\zeta,B(y,x))=-\langle \rho(B\zeta)x,y\rangle.
\]
Thus \(R_0(\zeta)=-\rho(B\zeta)\). Also \(Jw\in\mathfrak{l}\) gives
\(\rho(Jw)e\in W\). For \(a\in W\) we have
\[
 \langle \rho(Jw)e,a\rangle=Q(Jw,B(e,a))
           =\tfrac12Q(Jw,Ja)=\tfrac12\langle w,a\rangle,
\]
so \(\rho(Jw)e=w/2\). By linearity it suffices to take
\(\beta=w\wedge w'\). Bracket preservation by \(\rho\) gives
\[
 F(w\wedge w')=\tfrac12\bigl(\rho(Jw)w'-\rho(Jw')w\bigr).
\]
For \(v\in V\), pairing with \(v\) and using \eqref{eq:B}
and \(Jw=2B(e,w)\) gives
\begin{align*}
 \langle F(w\wedge w'),v\rangle
 &=Q(B(e,w),B(w',v))-Q(B(e,w'),B(w,v))\\
 &=-\mathcal{R}_0(e\wedge w,v\wedge w')+\mathcal{R}_0(e\wedge w',v\wedge w)\\
 &=-\mathcal{R}_0(e\wedge v,w\wedge w')
   =\mathcal{R}_0(w\wedge w',v\wedge e).
\end{align*}
The third equality is the Bianchi calculation preceding
\eqref{eq:Phi-full}. The last expression is \(g_0(R_0(w,w')e,v)\).
For \(v\in W\) both sides vanish, by \eqref{eq:UF} on the left
and \eqref{eq:types} on the right. This proves the vector identity.
In the frame \(h=\sqrt{q(1-q)}e\), giving the second assertion.
\end{proof}

\subsection{Two global alternating tensors}
We use the alternating projection \(\mathfrak b\) of \eqref{eq:cyclic}.
For an endomorphism \(L_0\) of \(TM\), let \(L_0^{[4]}\) act on
four-forms by
\[
 (L_0^{[4]}\eta)(x_1,x_2,x_3,x_4)
          =\sum_{i=1}^4\eta(x_1,\ldots,L_0x_i,\ldots,x_4).
\]
This is the coefficient of \(s\) in \((I+sL_0)^*\eta\), obtained
by multilinear expansion. In particular it preserves alternation.
It is different from inserting \(L_0\) in all four slots at once.

Define symmetric forms on bivectors using \(g_0\), \(h\) and
\(W_q\) from \eqref{eq:scaledprojs} by
\[
 \begin{aligned}
 U_q(\xi,\eta)
  &=\mathcal{R}_0((\Lambda^2W_q)\xi,\eta)+\mathcal{R}_0(\xi,(\Lambda^2W_q)\eta),\\
 H_q(\xi,\eta)
  &=g_0(R_0(\xi)h,R_0(\eta)h).
 \end{aligned}
\]
The following formulas involve no division by \(q\) or \(1-q\).
\begin{equation}\label{eq:global-forms}
 \Phi_q=3\mathfrak b(U_q),\qquad
 \Psi_q=-2\bigl(W_q^{[4]}-2q I\bigr)\mathfrak b(H_q).
\end{equation}
Both are analytic four-forms on \(M\). All the operations are
intrinsic and the starting tensors \(q,g_0\) are \(H\)-invariant,
so the two forms are \(H\)-invariant as well.

\begin{lemma}\label{lem:global-forms}
In the frame of any regular radial presentation,
\[
                    \Phi_q=q^2\Phi,\qquad
                    \Psi_q=q^2(1-q)\Psi .
\]
\end{lemma}
\begin{proof}
We evaluate on arguments each lying in \(V\) or \(W\). Such
arguments suffice by multilinearity. The number of arguments in
the two summands is called the bidegree. On \(\Lambda^2 W\) the
map \(\Lambda^2 W_q\) is \(q^2 I\), and it is zero on the two
other summands of \eqref{eq:split}. On four \(W\)-entries, \(U_q\)
is \(2q^2\mathcal{R}_0\), whose cyclic projection vanishes by Bianchi.
On four \(V\)-entries it is zero. With an odd number of \(W\)-entries
the two pairs have orthogonal \(B\)-images by \eqref{eq:types},
so each term in the cyclic sum vanishes. Finally, for the ordered
arguments \(v,v',w,w'\) the first term in \(3\mathfrak b(U_q)\)
is \(q^2\mathcal{R}_0(v\wedge v',w\wedge w')\). The other two terms have
mixed pairs and are zero. The surviving term is \(q^2\Phi(v,v',w,w')\)
by \eqref{eq:Phi}, proving the first identity.

For \(H_q\) the relation \(R_0(\zeta)=-\rho(B\zeta)\) and
\(h=\sqrt{q(1-q)}e\) show that \(R_0(\zeta)h\) lies in \(V\)
for each pure bivector and in \(W\) for a mixed one. Hence again
there are no terms with an odd number of \(W\)-entries. We check
the other three bidegrees separately.

\emph{Four \(V\)-entries.}
On \(\Lambda^2 V\) the curvature action is \(-\kappa(\alpha)\)
on \(V\), by Lemma~\ref{lem:triality}. If \(e^*(v)=\langle e,v\rangle\),
then \(\kappa(v\wedge v')e=e^*(v)v'-e^*(v')v\).
Taking pairings of two such differences gives
\[
 H_q\big|_{\Lambda^2 V}
       =q(1-q)\,\bigl(g_0|_V\mathbin{\boxtimes}(e^*\otimes e^*)\bigr)
\]
with the four terms of \eqref{eq:KN}. This has zero cyclic projection.

\emph{Two entries from each summand.}
On a tuple with \(j\) arguments in \(W\), the operation
\(W_q^{[4]}\) multiplies the value of a four-form by \(jq\), since
\(W_q\) acts by \(q\) on \(W\) and by zero on \(V\).
Thus \(W_q^{[4]}-2qI\) kills exactly the contribution under
consideration, regardless of the value of \(\mathfrak b(H_q)\) there.

\emph{Four \(W\)-entries.}
Here \(H_q(\beta,\beta')=q(1-q)\langle F\beta,F\beta'\rangle\) by
Lemma~\ref{lem:intrinsicF}. As a bilinear form on \(\Lambda^2 W\)
this is \(q(1-q)(\mathcal{I}_{g_0}-\Psi)/4\) by \eqref{eq:Psi}.
The identity form has zero cyclic projection, since it is
\(g_0\mathbin{\boxtimes} g_0/2\), and the projection of \(\Psi\) is itself.
Hence \(\mathfrak b(H_q)=-q(1-q)\Psi/4\) on this block.
The multiplier in \eqref{eq:global-forms} is
\(-2(4q-2q)=-4q\), which gives \(q^2(1-q)\Psi\), as required.
\end{proof}

We can now define the global correction simply by
\begin{equation}\label{eq:global-theta}
        \boxed{\displaystyle
        \Theta_t=\frac{t^3}{64}\left(4\Psi_q+\tfrac14\Phi_q\right).}
\end{equation}
This equals \eqref{eq:theta-local} on \(0<q<1\) by
Lemma~\ref{lem:global-forms}. At \(o\) both \(W_q\) and \(h\)
vanish, so \(\Theta_t=0\). At \(\mathcal L\) we have \(h=0\)
and \(W_q\) is the orthogonal projection onto \(T\mathcal L\).
Indeed in the frame \(\iota_\pi\) it is the projection onto \(W\)
by continuity of \eqref{eq:scaledprojs}, and \eqref{eq:A} gives
\(W\) as the entire eight-dimensional orbit tangent space there.
The orbit is \(\mathcal L\) by transitivity on the directions \(u\)
in \eqref{eq:polar}. Thus \(\Psi_q\) vanishes at this end and
\(\Phi_q\) is independent of the choice of ray. The global formula
also proves analyticity across both singular orbits.

\subsection{The final modifying form}
Restore the original tangent coordinates, and put
\begin{equation}\label{eq:omega}
 \boxed{\displaystyle
 \omega_{t,\delta}=e^{-2\delta t^3 f}
  \left((\Lambda^2 C_t^{-1})^*(S_t+\Theta_t)-\mathcal{R}_{g_t}\right).}
\end{equation}
Here \(S_t\) is given by \eqref{eq:S} and \eqref{eq:vertical}.
The expression in parentheses is a four-form by the representative
property and Lemma~\ref{lem:four}. It is analytic because all its
constituents are analytic. In particular the curvature of an analytic
metric is analytic, as is seen by expressing the connection from
\eqref{eq:koszul} with the inverse metric and first derivatives
and differentiating once more. Invariance follows from the
equivariance established in Section~\ref{sec:cheeger} and the invariant
expression \eqref{eq:global-theta}.

Add \(3|\mathcal{A}_t\xi|_{\bar g}^2\) to the left side of
Lemma~\ref{lem:analytic-bound}. The resulting estimate
\(S_t+\Theta_t\ge (t^3q^2/512)\mathcal{I}_{g_0}\) passes to both endpoints
by continuity. Indeed all its terms are global continuous tensors,
and it may be tested on a continuous local extension of any given
bivector. By \eqref{eq:metricconvert},
\[
 (\Lambda^2 C_t^{-1})^*(S_t+\Theta_t)
                  \ \ge\ \frac{t^3 q^2}{2048}\mathcal{I}_{g_t}.
\]
This is nonnegative everywhere. On \(q\ge1/10\) it is at least
\((t^3/204800)\mathcal{I}_{g_t}\), since \(q^2\ge1/100\).
The parameter bound was chosen so that
\[
 48\delta\le48\cdot10^{-7}<\frac1{204800}
 \qquad\bigl(48\cdot204800=9830400<10^7\bigr).
\]
Hence \eqref{eq:far} leaves at least \(11\delta t^3\mathcal{I}_{g_t}\)
there. On \(q\le1/10\) the same conclusion follows from
\eqref{eq:near}. Equation~\eqref{eq:changebound}, now with the
specific four-form \eqref{eq:omega}, gives \eqref{eq:main-bound}.
This proves the analytic assertion without a partition of unity.

\subsection{A formula using only the initial geometry}
One may also compute \(\omega_{t,\delta}\) without differentiating
\(g_t\). Define
\[
  T_t(\xi,\eta)=\bar g(\mathcal{A}_t\xi,\mathcal{A}_t\eta)
   =Q\bigl(G_{t,p}^{-1}(\mathcal E_p\xi+\tfrac t2D_p\xi),
                              \mathcal E_p\eta+\tfrac t2D_p\eta\bigr).
\]
The last equality is the polarization of \eqref{eq:vertical}.
The symmetric form \(Q(D_p\cdot,D_p\cdot)\) satisfies Bianchi.
Indeed, on writing \(a=A_p^*x,\ b=A_p^*y,\ c=A_p^*z,\ d=A_p^*w\),
the first term in its cyclic sum is
\(Q([a,b],[c,d])=Q([[a,b],c],d)\). Summing cyclically in
\(a,b,c\) gives zero by Jacobi. The term \(\mathcal{R}_0\) in \eqref{eq:S}
also satisfies Bianchi. It follows from \eqref{eq:cyclic} that
\(\mathfrak b(S_t)=3\mathfrak b(T_t)\).
Since \(\mathfrak b\) commutes with pullback in all four slots,
the difference \(S_t-(\Lambda^2 C_t)^*\mathcal{R}_{g_t}\) equals this
four-form. We obtain the equivalent expression
\begin{equation}\label{eq:omega-initial}
 \omega_{t,\delta}
   =e^{-2\delta t^3 f}\,(C_t^{-1})^*
                         \bigl(3\mathfrak b(T_t)+\Theta_t\bigr).
\end{equation}
Here the pullback acts on four-forms by inserting \(C_t^{-1}\)
in each of their four arguments. Equations~\eqref{eq:orbit-sum},
\eqref{eq:E}, \eqref{eq:scaledprojs} and \eqref{eq:global-theta}
give all inputs in terms of \(g_0\), \(q\) and the action.
In particular at the pole \(T_t=t\mathcal{R}_0\) and \(\Theta_t=0\),
so this form vanishes there, as it must by invariance.

\section{Nonhomogeneity and the scope of the result}\label{sec:scope}

\subsection{A comparison of sections at the two ends}
The \(H\)-action used in the construction fixes \(o\). To rule out
homogeneity under \emph{any} isometry group we compare an intrinsic
curvature at the opposite line with all sectional curvatures at \(o\).
This requires no classification of transitive actions.

\begin{lemma}\label{lem:radial-K}
For a unit vector \(Y\) in the \(W\)-summand at a regular point
and \(N=\partial_r\), the sectional curvature of the radial plane
for \(g_t\) equals \(-b_t''/b_t\). Its limit at \(r=\pi\) is
\(1/(4(1+t))\).
\end{lemma}
\begin{proof}
Extend the angular direction along the ray as a field \(X\) independent
of \(r\) in the polar coordinates, with \(g_8(X,X)=1\) on this ray.
Then \([N,X]=0\) and \(g_t(X,X)=b_t^2\). The computation preceding
\eqref{eq:hessrad} and torsion freeness give
\(\nabla^t_N X=\nabla^t_X N=(b_t'/b_t)X\).
With \(\nabla^t_N N=0\) the definition of curvature yields
\[
 R_{g_t}(X,N)N=-\nabla^t_N\bigl((b_t'/b_t)X\bigr)
        =-\bigl((b_t'/b_t)'+(b_t'/b_t)^2\bigr)X
        =-(b_t''/b_t)X .
\]
Pairing with \(X\) and dividing by \(b_t^2\) proves the first claim.
Since \(b_t=2s(1+ts^2)^{-1/2}\) and \(s'=c/2\), we get
\[
 b_t'=c(1+ts^2)^{-3/2},\quad
 b_t''=-\tfrac{s}{2}(1+ts^2)^{-3/2}
             -\tfrac{3t}{2}sc^2(1+ts^2)^{-5/2}.
\]
At \(r=\pi\) we have \(s=1,c=0\), and \(b_t=2/\sqrt{1+t}\).
These give the claimed limit. The limiting plane exists because
in the transported frame its directions can be taken to be the
fixed vectors \(e,w\) with \(w\in W\) of length one. Both are
nonzero at the endpoint, so continuity gives an actual sectional
curvature there.
\end{proof}

\begin{proof}[Completion of the proof of Theorem~\ref{thm:main}]
We have proved \eqref{eq:main-bound} in Section~\ref{sec:global}.
Write again \(\lambda=\delta t^3\). At \(o\) one has \(f=0\),
\(df=0\), \(g_t=g_0\). Equations~\eqref{eq:origin} and
\eqref{eq:correction} show that the ordinary curvature form there is
\[
           \mathcal{R}_{\widehat{g}}(o)=(1+3t)\mathcal{R}_0(o)+36\lambda\,\mathcal{I}_{g_0}(o).
\]
In particular the minimum sectional curvature at \(o\) is
\((1+3t)/4+36\lambda\).

At \(r=\pi\) one has \(f=8\), \(df=0\), and the Hessian
eigenvalues for the plane of Lemma~\ref{lem:radial-K} are \(10\)
and \(0\) by \eqref{eq:hesseigs}. For vectors orthonormal in \(g_t\),
the curvature numerator in \(\widehat{g}\) has the factor \(e^{2u}\)
from \eqref{eq:conformal} and the squared area has the factor
\(e^{4u}\). The sectional curvature of this particular plane is
therefore
\[
                    e^{16\lambda}
                  \left(\frac{1}{4(1+t)}+10\lambda\right).
\]
For \(0\le x\le1/2\), the exponential series gives
\(e^x\le(1-x)^{-1}\le1+2x\).
As \(0<\lambda\le10^{-7}\), the last curvature is at most
\[
 (1+32\lambda)(1/4+10\lambda)
        =1/4+18\lambda+320\lambda^2
        <1/4+36\lambda .
\]
This is strictly below every sectional curvature at \(o\).
An isometry maps tangent planes bijectively and preserves their
sectional curvatures, so no isometry can take that endpoint to \(o\).
This proves nonhomogeneity.

The analyticity and invariance of the metric follow from
\eqref{eq:orbit-sum} and \eqref{eq:hat}. Finally, \(C_t^{-1}\)
and \(e^{-2\delta t^3 f}\) depend smoothly on \((p,t)\) up to
\(t=0\), where they equal the identity and \(1\), respectively.
Indeed \(C_t\) stays invertible even for \(|t|<1/2\) by the
bounds on \(AA^*\). On a finite collection of relatively compact
coordinate charts covering the compact manifold, every derivative
in \(p\) is uniformly continuous on the chart closures times a compact
parameter interval about zero. Applying this separately to each order
proves \(C^\infty\) convergence. This completes the proof.
\end{proof}

\subsection{Why a conformal change of the symmetric metric cannot suffice}
There is a general obstruction on a compact manifold. If \(e^{2v}g\)
has strongly positive curvature, let \(p\) be a minimum of \(v\).
At \(p\) we have \(dv=0\) and \(\operatorname{Hess}_g v\ge0\).
For any modifying form \(\eta\) for \(e^{2v}g\),
\eqref{eq:conformal} gives at this point
\[
 \mathcal{R}_g+e^{-2v}\eta
    =e^{-2v}\bigl(\mathcal{R}_{e^{2v}g}+\eta\bigr)+g\mathbin{\boxtimes}\operatorname{Hess}_g v>0 .
\]
The last inequality uses the nonnegative pairwise eigenvalue sums
of the Hessian. Thus \(g\) must already be strongly positive at
\(p\). Proposition~\ref{prop:obstruction} excludes this for \(g_0\)
at every point. On the other hand, \eqref{eq:origin} excludes the
uncorrected \(g_t\) at \(o\) for every \(t>0\). The two calculations
explain the separate roles of the two changes of metric.

\subsection{The order of the lower bound}
There is an intrinsic limit to the estimate for this family.
For a metric \(g\) let
\[
 m(g)=\sup\{b\in\mathbb{R}:\text{some smooth four-form }\eta
                       \text{ satisfies }\mathcal{R}_g+\eta\ge b\mathcal{I}_g\}.
\]
For the metrics constructed here one has
\begin{equation}\label{eq:order}
       10\delta t^3\le m(\widehat{g}_{t,\delta})\le36\delta t^3 .
\end{equation}
The left inequality is Theorem~\ref{thm:main}. For the right
inequality, restrict any such estimate to \(o\) and average there
over the finite group \(\Gamma\) of Proposition~\ref{prop:obstruction}.
The metric at \(o\) is \(g_0(o)\), and the curvature form there
is \((1+3t)\mathcal{R}_0(o)+36\delta t^3\mathcal{I}_{g_0}(o)\), both invariant.
The average of \(\eta_o\) vanishes by the signed permutation argument.
Choose a \(g_0\)-unit bivector in the \(84\)-dimensional kernel of
\(\mathcal{R}_0(o)\) and evaluate the averaged estimate on it. The result is
\(36\delta t^3\ge b\), proving the claim after taking the supremum.
Thus for fixed \(\delta\) the power \(t^3\) cannot be improved to
a smaller positive exponent with a coefficient independent of \(t\).

\subsection{Relation to the general metric existence problem}
A consequence can be stated using the homogeneous classification,
which is external to the proof above. By Theorem~B of \cite{Flag},
a closed simply connected manifold carrying a homogeneous metric of
positive sectional curvature admits a homogeneous strongly positive
metric unless it is the Cayley plane. Applying Theorem~\ref{thm:main}
in precisely that exceptional case gives a strongly positive metric
on every manifold in this class, allowing the new metric to be
nonhomogeneous. The classification of the original homogeneous
examples is reviewed in \cite{WZ}.

The unrestricted question asks whether the existence of \emph{some}
metric with positive sectional curvature on a closed manifold implies
the existence of \emph{some} strongly positive metric. Our proof uses
the explicit spin action, the isometries of the two pure bivector
summands and the bracket identity \eqref{eq:charge}. The hypothesis
of positive sectional curvature by itself supplies none of these
identities. The general implication remains open. We next prove a criterion
for deforming a metric near an exceptional submanifold. This will
allow the homogeneous conclusion above to be extended to arbitrary
deck groups in Section~\ref{sec:covers}.

\clearpage
\section{A conformal criterion along a submanifold}\label{sec:removal}

The conformal step has a version without a group action. In this
section \(X\) is any closed Riemannian manifold. At a point \(p\)
we call a curvature form \emph{strongly positive} if a four-form
at \(p\) makes it positive definite. By the local extension and
finite partition argument in Section~\ref{sec:finish}, pointwise strong
positivity everywhere implies the existence of a smooth global form.

\begin{theorem}\label{thm:removal}
Let \(S\subset X\) be a closed embedded submanifold of positive
codimension. Suppose that \(g\) has positive sectional curvature
and is strongly positive at each point of \(X\setminus S\).
Assume that at every \(p\in S\) there is
\(\zeta_p\in\Lambda^4 T_p^*S\) with
\[
         \mathcal{R}_g|_{\Lambda^2T_pS}+\zeta_p>0 .
\]
There is a smooth function \(h\) such that \(e^{-2\varepsilon h}g\)
has strongly positive curvature for every sufficiently small
\(\varepsilon>0\). In particular such metrics can be chosen
arbitrarily close to \(g\) in \(C^\infty\).
The tangential hypothesis holds automatically if \(\dim S\le4\).
\end{theorem}

Here the restriction is that of the \emph{ambient} curvature form
to tangential bivectors. We make no assumption on the second
fundamental form or on the intrinsic curvature of \(S\).

\subsection{Positivity on a kernel}
\begin{lemma}\label{lem:kernel}
Let \(P,A\) be symmetric forms on a finite dimensional Euclidean
space with \(P\ge0\) and \(A\) positive definite on \(\ker P\).
Then \(P+sA\) is positive definite for every sufficiently small
\(s>0\). Equivalently \(A+LP\) is positive definite for every
sufficiently large \(L\).
\end{lemma}
\begin{proof}
If the first assertion failed, for \(s_j\downarrow0\) along a
sequence there would be unit vectors \(v_j\) with
\(P[v_j]+s_j A[v_j]\le0\). Because \(P\ge0\), this implies
\(A[v_j]\le0\). Pass to a convergent subsequence on the compact
unit sphere with unit limit \(v\). Boundedness of \(A[v_j]\)
gives \(P[v]=0\), hence \(v\in\ker P\) by diagonalization of \(P\).
But \(A[v]\le0\), a contradiction. The second formulation follows
on multiplying by \(L=1/s>0\).
\end{proof}

\subsection{Construction of the conformal factor}
We show that any smooth \(h\) with \(dh=0\) on \(S\) and
\(\operatorname{Hess}_g h\ge0\) there with kernel exactly \(TS\) will work.
Here is a construction. Around any point of \(S\) use coordinates
\((x^1,\ldots,x^d,y^1,\ldots,y^k)\) in which \(S\) is \(y=0\),
where \(k>0\). Put \(h_i=\sum_a(y^a)^2/2\) in this chart. At \(y=0\)
both \(h_i\) and \(dh_i\) vanish, and
\(\operatorname{Hess}_g h_i=\sum_a dy^a\otimes dy^a\). Indeed the connection
term in the coordinate Hessian is multiplied by a first derivative.
Use finitely many such charts with nonnegative smooth cutoffs
\(\psi_i\) of compact support inside the charts, positive on smaller
sets covering \(S\). The functions of Section~\ref{sec:finish} supply the
cutoffs. The sum \(h=\sum_i\psi_i h_i\), extended by zero off the
supports, is smooth. At any \(p\in S\) its Hessian is the sum of
\(\psi_i(p)\operatorname{Hess}_g h_i(p)\) over the relevant charts. All terms
are nonnegative and at least one has kernel exactly \(T_pS\).
Each annihilates \(T_pS\), proving the required property.

\begin{proof}[Proof of the conformal assertion in Theorem~\ref{thm:removal}]
First, at every \(x\in X\) there exists a nonnegative representative
\(N_x=\mathcal{R}_g(x)+\nu_x\). Off \(S\) this is immediate. At \(p\in S\)
take \(x_j\notin S\) tending to \(p\), possible since \(S\) has
positive codimension. Use a smooth orthonormal frame near \(p\)
and choose positive representatives at \(x_j\). In the associated
orthonormal basis of simple bivectors the four-form has zero
diagonal. The traces of the representatives are therefore
\(\operatorname{tr}\mathcal{R}_g(x_j)\), a bounded sequence. A nonnegative symmetric
matrix has norm bounded by its trace. A subsequence of these
matrices converges to a nonnegative one, and its difference from
\(\mathcal{R}_g(p)\) is alternating by passage to the limit in the component
identities. No continuous choice of the \(N_x\) is required.

Put \(D=g\mathbin{\boxtimes}\operatorname{Hess}_g h\). In a basis diagonalizing the Hessian
at \(p\in S\), the eigenvalues on \(T_pS\) vanish and those on
its orthogonal complement are positive. Their pairwise sums are
zero exactly for pairs of tangent directions. Thus \(D(p)\ge0\)
and \(\ker D(p)=\Lambda^2 T_p S\). Extend \(\zeta_p\) by pulling
it back along the orthogonal projection \(T_pX\to T_pS\), giving
an ambient four-form \(\theta_p\). The hypothesis says precisely
that \(\mathcal{R}_g(p)+\theta_p\) is positive on \(\ker D(p)\).
Lemma~\ref{lem:kernel} supplies \(L_p>0\) for which
\(\mathcal{R}_g(p)+\theta_p+L_pD(p)>0\).

Extend each \(\theta_p\) locally as in Section~\ref{sec:finish}.
Strict positivity persists with a positive lower bound on a
neighborhood. A finite selection covers \(S\) by open sets \(U_i\)
on which
\[
             \mathcal{R}_g+\theta_i+L_iD\ \ge\ c\,\mathcal{I}_g
\]
for a common \(c>0\), the minimum of the finitely many lower bounds.
Write \(L_-=\min_i L_i>0\), \(L_+=\max_i L_i\).
For \(0<\varepsilon<L_-\), any \(x\in U_i\) admits the representative
\[
 (1-\varepsilon/L_i)N_x+
        (\varepsilon/L_i)\bigl(\mathcal{R}_g(x)+\theta_i(x)+L_i D(x)\bigr)
          \ \ge\ (\varepsilon c/L_+)\,\mathcal{I}_g(x).
\]
The curvature terms sum to \(\mathcal{R}_g(x)\), the term in \(D\) is
\(\varepsilon D(x)\), and the remaining terms form a four-form.
With \(u=-\varepsilon h\) the other contribution to
\(e^{-2u}\mathcal{R}_{e^{2u}g}\) in \eqref{eq:conformal} is
\[
      \varepsilon^2 g\mathbin{\boxtimes}
       (dh\otimes dh-\tfrac12|dh|_g^2g)
           \ \ge\ -\varepsilon^2 B_1\,\mathcal{I}_g,\qquad
            B_1=\max_X |dh|_g^2 .
\]
For \(0<\varepsilon<c/(2L_+(1+B_1))\) the sum still has
lower bound \(\varepsilon c/(2L_+)>0\) on this union.

The closed complement of the union is compact and disjoint from
\(S\). If nonempty, it admits a uniform positive lower bound
\(c_0\) for local representatives of \(\mathcal{R}_g\) by the same finite
cover argument. With \(B_2=\max_X\|D\|_{\mathcal{I}_g}\), choose also
\(\varepsilon<1\) and \(\varepsilon<c_0/(2(1+B_1+B_2))\).
The two new terms diminish the bound by at most
\(\varepsilon B_2+\varepsilon^2 B_1<c_0/2\).
We have strict positivity everywhere modulo pointwise four-forms.
Multiplication by \(e^{2u}>0\) and the smooth patching of
Section~\ref{sec:finish} finish the proof. Since \(h\) is fixed and
\(X\) compact, all derivatives of \(e^{-2\varepsilon h}g\)
converge to those of \(g\) as \(\varepsilon\to0\).
If \(S\) is empty we may simply take \(h=0\).
\end{proof}

\subsection{The four-dimensional argument}
We supply the linear algebra behind the last assertion, often called
Thorpe's trick \cite{Thorpe4}. On a Euclidean space \(E\) of
dimension at most four let \(A\) be any symmetric form on bivectors
that is positive on nonzero simple bivectors. We prove that
\(A+\zeta>0\) for some four-form \(\zeta\).

First, in these dimensions a bivector \(\xi\) is simple or zero
exactly when \(\xi\wedge\xi=0\). For the nontrivial implication
choose two basis vectors \(e_1,e_2\) whose wedge has nonzero
coefficient \(a\), and let \(E'\) be their orthogonal complement.
Write
\[
 \xi=a e_1\wedge e_2+e_1\wedge u+e_2\wedge v+\eta,
         \qquad u,v\in E',\quad\eta\in\Lambda^2 E'.
\]
Completing the exterior product gives
\[
 \xi=a(e_1-v/a)\wedge(e_2+u/a)+\eta',
                  \qquad \eta'=\eta+v\wedge u/a .
\]
Since \(\dim E'\le2\), the square is \(2a e_1\wedge e_2\wedge\eta'\).
Wedging with \(e_1\wedge e_2\) is injective on \(\Lambda^2 E'\)
by the basis expansion, proving the claim. This also deals with
dimensions at most three, in which \(\Lambda^4 E=0\) and every
nonzero bivector is simple. In dimensions zero and one there are no
nonzero bivectors to test.

For dimension four orient \(E\) and let \(J\) be the symmetric
form on bivectors of the unit volume form. Its quadratic value is
the coefficient of \(\xi\wedge\xi\) in the oriented unit volume
element. It takes values \(1,-1\) on the respective unit bivectors
\((e_1\wedge e_2\pm e_3\wedge e_4)/\sqrt2\) for an oriented
orthonormal basis. Define
\[
                    m(s)=\min_{|\xi|=1}(A+sJ)[\xi].
\]
The minimum exists by compactness. Comparing the values at a
minimizer for either parameter gives
\(|m(s)-m(t)|\le|s-t|\|J\|\). The two test vectors just given
show that \(m(s)\to-\infty\) at both ends of the real line.
Hence \(m\) has a maximum at some \(s_0\).

Let \(E_0\) be the lowest eigenspace of \(A+s_0J\).
If \(J|_{E_0}\) were positive definite, apply Lemma~\ref{lem:kernel}
to \(P=A+s_0J-m(s_0)I\) and the form \(J\). It would give
\(m(s_0+s)>m(s_0)\) for small \(s>0\). Negative definiteness
gives the same contradiction with \(-J\). Thus \(E_0\) contains
a unit \(\xi\) with \(J[\xi]=0\), either in the kernel of the
restriction or by taking a linear combination of eigenvectors
of opposite signs. This \(\xi\) is simple by the calculation above.
Consequently \(m(s_0)=A[\xi]>0\), so \(s_0J\) is the desired
four-form. Applying this to \(E=T_p S\) and \(A=\mathcal{R}_g|_{\Lambda^2 E}\)
proves the last assertion of Theorem~\ref{thm:removal}.

In particular, a finite exceptional set can be removed this way.
For \(g_t\) on the Cayley plane that set consists of the single
point \(o\). The explicit conformal factor of Theorem~\ref{thm:main}
also supplies a uniform bound as the deformation parameter varies.

\section{A projective bundle over the Cayley plane}\label{sec:bundle}

A second application uses the whole exceptional fibre over \(o\)
in place of the single exceptional point. It gives the following
metric on a quotient of the Wallach flag manifold. We use the
matrix notation of Section~\ref{sec:spin} and the inner product and
brackets proved in Appendix~\ref{sec:lie}.

\subsection{The two bundles}
Let \(G=F_4\), \(H=\operatorname{Spin}(9)\) and, in the vector action of \(H\)
on \(U\), put
\[
    L=\{h\in H:h b_0=b_0\},\qquad
    N=\{h\in H:h\mathbb{R} b_0=\mathbb{R} b_0\}.
\]
Here \(L=\operatorname{Spin}(8)\). Indeed it is the full inverse image of
\(\operatorname{SO}(b_0^\perp)\), generated by the lifted rotations with indices
\(1,\ldots,8\), including the lift of a full turn. This is the
even-product construction of Section~\ref{sec:spin} in that subspace.
The map \(N\to\{1,-1\}\) given by the sign on \(b_0\) is onto,
by a rotation through \(\pi\) in the \(b_0,b_1\) plane, and has
kernel \(L\). Therefore
\[
  W^{24}=G/L\ \longrightarrow\ E=G/N
          \ \xrightarrow{\ \pi\ }\ M=G/H
\]
is a double covering followed by a bundle with fibre
\(H/N=\mathbb{RP}^8\). In fact \(H\) acts transitively on both unit
vectors and lines in \(U\), with the two indicated stabilizers.
If \(s\) is a local section of \(G\to M\), then
\((p,hN)\mapsto s(p)hN\) trivializes the latter bundle, with
inverse \(gN\mapsto (go,s(go)^{-1}gN)\).
Local sections were obtained at the end of Section~\ref{sec:spin}
from analytic maps with invertible differential. The same construction
on \(H\to S^8\), using rotations in the planes through \(b_0\),
gives local sections there. The first map in the display is fibrewise
the antipodal quotient \(S^8\to\mathbb{RP}^8\).

\begin{proposition}\label{prop:flag-bundle}
There is an \(H\)-invariant real analytic metric of strongly positive
curvature on \(E\). Its lift to \(W^{24}\) is invariant under left
translation by \(H\) and right translation by \(N/L\).
\end{proposition}

\subsection{A starting metric and its remaining kernel}
Use the orthogonal decomposition
\(\mathfrak g=\mathfrak{m}\oplus\mathfrak{l}\oplus\mathfrak{h}_0\) in Appendix~\ref{sec:lie}
and Section~\ref{sec:spin}, where \(\mathfrak{m}=T_o M\),
\(\mathfrak{h}=\mathfrak{l}\oplus\mathfrak{h}_0\), and \(\mathfrak{h}_0=\operatorname{Lie}(N)\).
At the identity coset of \(E\) define
\[
           g_E=Q_G|_{\mathfrak{m}}+\tfrac12 Q|_{\mathfrak{l}}.
\]
This extends by left translations. Indeed \(N\subset H\) preserves
\(\mathfrak{h}\), its orthogonal complement \(\mathfrak{m}\), the Lie algebra
\(\mathfrak{h}_0\) of \(N\), and its complement \(\mathfrak{l}\) in \(\mathfrak{h}\).
Thus the two inner products are \(\operatorname{Ad}(N)\)-invariant. The projection
\(\pi\) is a Riemannian submersion onto \(g_0\), since at the identity
coset its differential is the isometry on \(\mathfrak{m}\) of
Appendix~\ref{ssec:radial-generator} and is zero on \(\mathfrak{l}\).
Throughout this computation use the unscaled \(Q_G\) for norms
on the summands and their exterior powers.

Consider also
\[
 \varpi:(G,Q_G)\times(H,Q)\longrightarrow (E,g_E),
                        \qquad \varpi(g,h)=gh^{-1}N .
\]
At \((1,1)\) its differential is
\((X,Z)\mapsto\operatorname{pr}_{\mathfrak{m}\oplus\mathfrak{l}}(X-Z)\).
The horizontal lift of \(x+U\in\mathfrak{m}\oplus\mathfrak{l}\) is
\((x+U/2,-U/2)\). It has the prescribed image, and its pairing
with any vector in the kernel is zero, since such a vector has
zero first \(\mathfrak{m}\)-component and equal \(\mathfrak{l}\)-components.
The squared length of the lift is
\(|x|^2+|U|^2/4+|U|^2/4=g_E[x+U]\).
Simultaneous right translation of both factors by \(h^{-1}\)
changes \((g,h)\) to \((gh^{-1},1)\) without changing \(\varpi\).
Left translation of the first factor by \((gh^{-1})^{-1}\)
then takes this point to \((1,1)\) and induces an isometry of
the base. This proves the submersion assertion everywhere.

Decompose a bivector as \(\alpha+\beta+\gamma\) in
\(\Lambda^2\mathfrak{m}\oplus\Lambda^2\mathfrak{l}\oplus(\mathfrak{m}\wedge\mathfrak{l})\).
Denote the bracket maps on these three spaces by \(B,L_1,T_1\),
respectively. The first is \(B\) of \eqref{eq:B} by the appendix.
The second is an isometry onto \(\mathfrak{h}_0\) by
\([E_{0i},E_{0j}]=-E_{ij}\) for \(i\ne j\).
The third takes values in \(\mathfrak{m}\) and satisfies
\[
             |T_1(x\wedge U)|^2=|x|^2|U|^2/4.
\]
In fact \(U=E_{0a}\) for \(a\in b_0^\perp\) with \(|a|=|U|\),
and \([x,U]=-\rho(U)x=-P_0 P(a)x/2\).
Each Clifford factor is a multiple of an orthogonal matrix
when nonzero.

By \eqref{eq:ON} and the group calculation of Section~\ref{sec:cheeger},
a representative for \(g_E\) is the sum of three times the
nonnegative vertical square of this submersion and the form
\[
 P[\alpha+\beta+\gamma]=
     \frac14|B\alpha+\tfrac14L_1\beta+\tfrac12T_1\gamma|^2
       +\frac1{64}|L_1\beta|^2 .
\]
Indeed the first projection of the lift multiplies vertical vectors
by \(1/2\), hence pure vertical bivectors by \(1/4\) and mixed ones
by \(1/2\). The second projection kills horizontal vectors and
multiplies vertical bivectors by \(1/4\). Both group numerators have
the factor \(1/4\).

Let \(\Xi\) be the alternating form of bidegree \((2,2)\) determined
by \(\Xi(x,y,U,V)=Q_G([x,y],[U,V])\) for \(x,y\in\mathfrak{m}\) and
\(U,V\in\mathfrak{l}\). The bracket pairing on \(\mathfrak g\) satisfies
Bianchi, since the cyclic sum is
\(Q_G([[x,y],z]+[[y,z],x]+[[z,x],y],w)=0\).
Thus we may apply the two polarizations and the cyclic identity
of \eqref{eq:Phi-full} with the full bracket in place of \(B\).
Explicitly the two terms
\(Q_G([x,U],[y,V])\) and \(Q_G([x,V],[y,U])\) have sum
\(\langle x,y\rangle\langle U,V\rangle/2\) and difference \(\Xi(x,y,U,V)\).
Interchanging the middle slots negates this difference, giving
\[
       \Xi[\alpha+\beta+\gamma]=
       2 Q(B\alpha,L_1\beta)+\tfrac12|\gamma|^2-2|T_1\gamma|^2.
\]
Writing \(a=B\alpha\), \(b=L_1\beta\), and using
\(\mathfrak{h}\perp\mathfrak{m}\), we get
\begin{equation}\label{eq:bundle-square}
 \begin{aligned}
 (P+\Xi/128)[\alpha+\beta+\gamma]
     &=\tfrac14|a+\tfrac9{32}b|^2+\tfrac{47}{4096}|b|^2\\
     &\qquad+\tfrac3{64}|T_1\gamma|^2+\tfrac1{256}|\gamma|^2 .
 \end{aligned}
\end{equation}
For the pure terms the coefficients before completing the square are
\(1/4,9/64,1/32\) on \(|a|^2,Q(a,b),|b|^2\), respectively.
The subtraction \(1/32-81/4096=47/4096\) gives the displayed
remainder. For the mixed bracket the coefficient is
\(1/16-2/128=3/64\).

Restoring the nonnegative submersion square, we have at every point
\(z\) a nonnegative representative \(P_z\) whose kernel is contained
in the horizontal bivectors projecting to \(\ker\mathcal{R}_0\).
Indeed \eqref{eq:bundle-square} forces \(b=0\), hence \(\beta=0\),
and then \(a=0,\gamma=0\). Translation by \(G\) transports this
description to all \(z\). No nonzero simple bivector lies in that
kernel. To see this, horizontal projection preserves a horizontal
bivector and sends a simple bivector to a simple bivector or zero.
On the horizontal space \(d\pi\) is an isometry, and
Proposition~\ref{prop:spectrum} excludes nonzero simple elements
of \(\ker\mathcal{R}_0\). Consequently \(g_E\) has positive sectional curvature.

\subsection{Deforming the total space}
\begin{proof}[Proof of Proposition~\ref{prop:flag-bundle}]
Apply the Cheeger deformation with parameter \(1\) to \(g_E\)
using the left \(H\)-action. Let \(g_E'\) be the new metric,
\(A_z^E\) the infinitesimal action and
\(C_z^E=I+A_z^E(A_z^E)^*\), with adjoint for \(g_E,Q\).
Write \(D_z^E(x\wedge y)=[(A_z^E)^*x,(A_z^E)^*y]\).
In variables pulled back by \(\Lambda^2 C_z^E\), \eqref{eq:S}
gives a representative
\[
         S_z^E[\xi]=P_z[\xi]+\tfrac14|D_z^E\xi|^2
                              +3|\mathcal A^E\xi|^2 .
\]
Here \(\mathcal A^E\) is the vertical tensor for this second
submersion. In \eqref{eq:S} one can replace the initial curvature
form by \(P_z\) because their difference is a four-form.
The kernel of \(S_z^E\) is contained in \(\ker P_z\). Since
\(\Lambda^2 C_z^E\) is invertible and carries simple bivectors
bijectively to simple bivectors, \(g_E'\) still has positive
sectional curvature everywhere.

Let \(p=\pi(z)\). For a horizontal vector \(x\) of \(g_E\),
equivariance \(d\pi\, A_z^E Z=A_p Z\) gives
\[
 Q((A_z^E)^*x,Z)=g_E(x,A_z^E Z)
              =g_0(d\pi\,x,A_pZ)=Q(A_p^*d\pi\,x,Z).
\]
The middle equality uses the horizontal projection of \(A_z^E Z\),
since its vertical part is orthogonal to \(x\).
For \(\xi\in\ker S_z^E\), put \(\eta=(\Lambda^2 d\pi)\xi\).
The kernel description and vanishing of the second square give
\[
       \mathcal{R}_0[\eta]=0,\qquad D_p\eta=D_z^E\xi=0,\qquad
                  |\eta|_{g_0}=|\xi|_{g_E}.
\]
If \(p\ne o\), Lemma~\ref{lem:analytic-bound} at \(t=1\)
and the extension \eqref{eq:global-theta} imply
\[
             (\pi^*\Theta_1)[\xi]=\Theta_1[\eta]
                       \ge \frac{q(p)^2}{512}|\eta|^2 .
\]
In particular \(\pi^*\Theta_1\) is positive on the kernel.
Lemma~\ref{lem:kernel} now makes \(S_z^E\) positive definite by
adding a sufficiently small positive multiple of that four-form.
Pullback by \(\Lambda^2(C_z^E)^{-1}\) proves strong positivity
at \(z\) for \(g_E'\). This argument also covers \(p\in\mathcal L\).

It remains to consider \(S=\pi^{-1}(o)\), a closed embedded
\(\mathbb{RP}^8\). There \(A_o=0\), so the image of \(A_z^E\)
is vertical. The map \(C_z^E\) preserves the vertical space
and is the identity on its \(g_E\)-orthogonal complement.
No nonzero vertical bivector is in \(\ker S_z^E\), by
\eqref{eq:bundle-square}. This remains true after undoing the
change of variables. Restricting that representative to
\(\Lambda^2T_zS\) proves the tangential hypothesis of
Theorem~\ref{thm:removal}.

We may take the function there to be \(h=2q\circ\pi\).
Indeed \(dq(o)=0\) and \(\operatorname{Hess}_{g_0}q(o)=g_0(o)/2\)
by \eqref{eq:scaledprojs}. The chain rule in coordinates then
gives \(\operatorname{Hess}_{g_E'}h(z)(x,y)=g_0(d\pi\,x,d\pi\,y)\) along \(S\).
All terms involving second derivatives of \(\pi\) or connection
coefficients are multiplied by a first derivative of \(q\) at \(o\)
and vanish. The kernel is \(\ker d\pi=T_zS\).
It follows that \(e^{-4\varepsilon q\circ\pi}g_E'\) has strongly
positive curvature for all sufficiently small \(\varepsilon>0\).
The starting metric is analytic by its description using analytic
local sections and left translations. The action, the inverse orbit
endomorphism and \(q\circ\pi\) are analytic and the resulting metric
is \(H\)-invariant. Pulling it and its modifying form back through
the double covering gives strong positivity on \(W^{24}\).
The lifted metric is invariant under its deck group \(N/L\) and
under \(H\) by equivariance.
\end{proof}

\section{Manifolds with a homogeneous Riemannian cover}\label{sec:covers}

The following application uses the classification of positively
curved homogeneous spaces. We state the conclusion for the metric
on the universal cover, since a deck transformation need not commute
with a chosen transitive group. The distinction matters for descent.

\begin{theorem}\label{thm:cover}
Suppose a closed connected manifold \(Y\) of dimension at least two
has a metric of positive sectional curvature whose Riemannian
universal cover is homogeneous. Then \(Y\) admits a metric of strongly
positive curvature.
\end{theorem}

\subsection{Descent and the transitive group}
Let \((X,g)\) be the universal cover with the lifted metric, and
let \(\Gamma\) be the deck group. Since the given metric downstairs
is positive on a compact bundle of unit two-planes, there is a
constant \(c>0\) with \(\sec_g\ge c\). The cover is complete
since geodesics lift and the base is compact. We recall the
diameter argument in this case of Bonnet--Myers \cite{Petersen}.
By Hopf--Rinow any two distinct points of \(X\) are joined by a
minimizing unit speed geodesic of length \(l\). Take a parallel
unit normal field \(E\) along it and put \(V(s)=\sin(\pi s/l)E(s)\).
This field vanishes at the endpoints. Variation by its exponential
keeps the endpoints fixed, so the geodesic minimizes energy by
Cauchy--Schwarz. The second derivative computation given explicitly
in Lemma~\ref{lem:synge} yields
\[
 0\le \mathcal E''(0)
 \le\int_0^l\left((\pi/l)^2\cos^2(\pi s/l)-c\sin^2(\pi s/l)\right)ds
 =\tfrac l2\bigl((\pi/l)^2-c\bigr).
\]
Both squared trigonometric functions integrate to \(l/2\).
Thus \(l\le\pi/\sqrt c\). The exponential map at one fixed
point sends the compact closed ball of this radius in its tangent
space onto \(X\), proving compactness. The fibres over \(Y\) are
closed discrete subsets of a compact space, hence finite.
The map \(\Gamma\to X\) evaluating a deck transformation at one
point takes values in its fibre and is injective by uniqueness of
path lifting. This proves finiteness of \(\Gamma\).

We only have to construct a \(\Gamma\)-invariant strongly positive
metric \(g'\) on \(X\). Indeed, given a modifying form \(\eta\),
the tensor \(\bar\eta=|\Gamma|^{-1}\sum_{\gamma\in\Gamma}\gamma^*\eta\)
is invariant and \(\mathcal{R}_{g'}+\bar\eta\) is the average of the positive
pullbacks of \(\mathcal{R}_{g'}+\eta\). Both \(g'\) and \(\bar\eta\) descend
using local inverse branches of the covering, since different
branches differ by deck transformations. The covering is a local
isometry for the descended metric, so the curvature inequality
descends too. We never have to average metrics.

In dimensions at most four the linear algebra of Section~\ref{sec:removal}
applied downstairs, followed by smooth patching, already proves the
theorem. Assume henceforth that \(\dim X\ge5\). The isometry group
is a compact Lie group by the isometry group theorem \cite{MS}.
Its identity component is transitive. In fact it has finite index
by compactness, its orbits are closed by compactness, and transitivity
of the full group makes \(X\) a finite disjoint union of these closed
orbits. Each is then also open, and \(X\) is connected.

We use the theorem and Tables~A and B of Wilking and Ziller
\cite{WZ} for this connected effective group. For clarity the
following table lists the transitive simple factors that will be
used. We pass to finite covering groups acting with a finite kernel
where convenient. Write \(\mathrm{Sp}(r)\) for the group of
quaternionic unitary \(r\times r\) matrices.
\begin{center}
\begin{tabular}{@{}ll@{}}
\toprule
Space & Transitive simple group \(K\)\\
\midrule
\(S^n\) & \(\operatorname{SO}(n+1)\), or one of the groups below\\
\(S^{2m+1},\,S^{4m+3}\) & \(\mathrm{SU}(m+1),\,\mathrm{Sp}(m+1)\), respectively\\
\(S^6,\,S^7,\,S^{15}\) & \(G_2,\,\operatorname{Spin}(7),\,\operatorname{Spin}(9)\), respectively\\
\(\mathbb C\mathrm P^m,\,\mathbb H\mathrm P^m\)
    & \(\mathrm{SU}(m+1),\,\mathrm{Sp}(m+1)\), respectively\\
\(\mathbb C\mathrm P^{2m+1},\,\mathbb{C}\mathrm{aP}^{2}\)
    & \(\mathrm{Sp}(m+1),\,F_4\), respectively\\
Berger spaces \(B^7,B^{13}\) & \(\mathrm{Sp}(2),\,\mathrm{SU}(5)\), respectively\\
Aloff--Wallach spaces \(W^7_{p,q}\)&\(\mathrm{SU}(3)\)\\
Wallach flags \(W^6,W^{12},W^{24}\)&
   \(\mathrm{SU}(3),\,\mathrm{Sp}(3),\,F_4\), respectively\\
\bottomrule
\end{tabular}
\end{center}

In each presentation the image of \(K\) has the unique simple ideal
of largest dimension in the connected isometry algebra. Here are
the checks when extra factors occur in the classification. For
\(\mathrm U(m+1)\) the special unitary factor is already transitive
on the unit sphere, since a unitary map carrying one unit vector
to another can have its determinant adjusted on the complement.
For \(\mathrm{Sp}(m+1)\mathrm{Sp}(1)\) and
\(\mathrm{Sp}(m+1)\mathrm U(1)\) the left factor is transitive by
completion of a quaternionic unit vector to an orthonormal basis.
It has dimension \((m+1)(2m+3)>3\) in the dimensions considered.
For the \(\mathrm U(3)\)-presentation of \(W^7_{p,q}\) the stabilizer
torus in Table~A has determinant mapping onto the circle, so
\(\mathrm{SU}(3)\) is transitive. In the
\(\mathrm{SU}(3)\times\operatorname{SO}(3)\)-presentation of \(W^7_{1,1}\)
the stabilizer \(\mathrm U(2)\) projects onto the \(\operatorname{SO}(3)\)
factor via its action on the traceless skew-Hermitian \(2\times2\)
matrices. This is onto because the \(\mathrm{SU}(2)\) subgroup
acts as the unit quaternions by rotations of the imaginary ones.
In each product case the surjective projection lets one cancel
the additional factor by multiplication inside the stabilizer.
The simple algebra of dimension eight is larger than the one of
dimension three. All remaining presentations have simple algebra.

Conjugation by any isometry preserves the identity component and
permutes its simple ideals, preserving their dimensions. It follows
that every deck transformation normalizes the image of \(K\).
The connected subgroup is determined by its Lie algebra, since it
is generated by its exponentials. Let \(X=K/L\) and \(x_0=1L\).
For a given deck transformation first compose it with a left
translation taking its value at \(x_0\) back to \(x_0\). The
resulting map \(F\) fixes \(x_0\), and its conjugation on the
infinitesimal action induces a Lie algebra automorphism. If a group
automorphism \(\varphi\) of \(K\) realizes this differential, then
\begin{equation}\label{eq:deck}
                F(kL)=\varphi(k)L,\qquad \varphi(L)=L .
\end{equation}
Indeed conjugation has this effect on the flows of the action
fields, hence on every product of exponentials. Evaluating at
\(x_0\) proves the first formula, and applying it to the stabilizer
for both \(F\) and \(F^{-1}\) proves the second. This argument works
also for the covering groups with finite kernel, since their
infinitesimal actions are faithful.

We will use the following elementary consequence. A diffeomorphism
commuting with \(K\) has the form \(kL\mapsto knL\) for
\(n\in N_K(L)\). Its value at \(1L\) determines it by transitivity.
If this value is \(nL\), its stabilizer is both \(L\) and \(nLn^{-1}\),
since the map and its inverse are equivariant. Conversely all such
right translations commute with \(K\), and the parameter is determined
modulo \(L\).

\subsection{Spheres and projective spaces}
The standard metric on a round sphere has positive curvature
operator. Its complex and quaternionic Hopf quotients are strongly
positive by \eqref{eq:ON}. In detail, multiplication on the right
by unit scalars acts freely and isometrically on the respective
unit sphere. The quotient is the space of lines. A local unit
representative of each line is obtained by making a chosen nonzero
entry positive real by right multiplication. The horizontal metric
is independent of the lift because the scalar action is isometric.
If \(j\) denotes horizontal lift at one point, a representative
downstairs is the pullback of the round curvature form by
\(\Lambda^2j\) plus \(3\) times a nonnegative square. Since \(j\)
is an isometry onto its image, the first term is positive definite.
Local extension and patching give the conclusion. This works for
any positive constant scaling of these metrics. Indeed scaling a
metric by \(a>0\) multiplies its covariant curvature form by \(a\),
and one can multiply the modifying form by the same constant.

In the standard symmetric presentations of \(S^n\),
\(\mathbb C\mathrm P^m\) and \(\mathbb H\mathrm P^m\), every
invariant metric is proportional to the one just described.
For the sphere the isotropy \(\operatorname{SO}(n)\) is transitive on unit
tangent vectors. At the line of the last coordinate in projective
space the isotropy contains the special unitary or quaternionic
unitary group on the first \(m\) entries. The affine coordinates
give its usual transitive action on the unit tangent sphere.
In each case an invariant squared norm is constant on that sphere,
hence proportional everywhere by homogeneity in the vector and by
transitivity on the manifold. Here we can keep the given metric
and descend its averaged modifying form.

The same proportionality holds on \(\mathbb{C}\mathrm{aP}^{2}\) by Section~\ref{sec:spin},
but we must change that metric. We explain why there is no
nontrivial deck action to respect. By Lemma~\ref{lem:auto}
of Appendix~\ref{sec:automorphisms} every automorphism of
\(\mathfrak f_4\) is inner. Thus after composing a deck transformation
with a left translation we obtain a map commuting with \(F_4\).
Its value at \(o\) must be fixed by \(H\). Equation~\eqref{eq:f}
shows that the only such point is \(o\). By transitivity the map is
the identity. Every deck transformation is consequently a left
translation. By Lemma~\ref{lem:torus} each element of \(F_4\) is
conjugate into \(H\), so each left translation on \(F_4/H\)
fixes a point. A deck transformation with a fixed point is the
identity, by uniqueness of lifts of paths from that point.
Thus Theorem~\ref{thm:main} applies on the quotient itself.

For the remaining sphere presentations, choose the standard round
models of Table~B of \cite{WZ}. By Lemma~\ref{lem:auto} every
automorphism of the transitive group's Lie algebra is
realized by an inner automorphism, possibly composed with complex
conjugation for \(\mathrm{SU}(m+1)\). Both are realized on the
sphere by round isometries, namely a group element and entrywise
complex conjugation. After composing with the inverse of this
isometry the deck transformation commutes with \(K\).
On \(S^{2m+1}\) the points fixed by the stabilizer
\(\mathrm{SU}(m)\) of the last basis vector are precisely its
complex unit multiples. Thus the commuting maps are multiplication
on the right by those scalars. On \(S^{4m+3}\) the same reasoning
with stabilizer \(\mathrm{Sp}(m)\) gives right quaternionic unit
multiples. Both kinds preserve the round metric. For the \(G_2\),
\(\operatorname{Spin}(7)\) and \(\operatorname{Spin}(9)\) sphere actions Table~B gives
\(|N_K(L)/L|=2\). The antipodal isometry commutes with each of
these linear actions and is nontrivial, so it accounts for the
entire nonidentity part. This proves invariance of the round metric
under every deck map.

For the \(\mathrm{Sp}(m+1)\)-presentation of
\(\mathbb C\mathrm P^{2m+1}\), use right multiplication by
\(\mathrm i\) as the complex structure on \(\mathbb H^{m+1}\).
Again automorphisms are inner and the commuting group has order
two by Table~B. Right multiplication by \(\mathrm j\) is an
isometry on the unit sphere and carries each complex line to a
complex line, since \(z\mathrm j=\mathrm j\bar z\) for
\(z\in\mathbb C\). It induces a nontrivial involution on lines,
commuting with \(\mathrm{Sp}(m+1)\), and preserves the horizontal
metric of the complex Hopf quotient. Thus the Fubini--Study metric
is invariant under the deck group.

\subsection{The Berger and Aloff--Wallach spaces}
Two general observations simplify these cases. Automorphisms
preserve the negative Killing form \(Q_K\) of a compact simple
algebra, because they intertwine the adjoint maps by conjugation
and the Killing form is their trace pairing. They therefore
preserve the normal homogeneous metric when they preserve \(L\).
More generally, for \(L\subset J\subset K\), decompose
\[
  \mathfrak l_K^\perp=\mathfrak j^\perp
                \oplus(\mathfrak j\cap\mathfrak l_K^\perp),
   \qquad \mathfrak l_K=\operatorname{Lie}(L),\quad
          \mathfrak j=\operatorname{Lie}(J),
\]
using \(Q_K\). Multiplying the inner product on the second summand
by a fixed positive factor gives a \(K\)-invariant metric on \(K/L\).
It is well defined because \(\operatorname{Ad}(L)\) preserves both summands.
Every automorphism preserving both \(L\) and \(J\) preserves this
metric at \(1L\) and hence everywhere by \eqref{eq:deck}.

On \(B^7=\mathrm{Sp}(2)/\mathrm{Sp}(1)_{\max}\) the normal
homogeneous metric is strongly positive by \cite[\S5.4]{BM}.
Appendix~\ref{ssec:berger-models} identifies the two presentations
via the double covering \(\mathrm{Sp}(2)\to\operatorname{SO}(5)\).
An invariant inner product on a compact simple algebra is a
multiple of \(Q_K\), since the self-adjoint map
comparing them commutes with the adjoint action and its eigenspaces
are ideals. Thus the normalization is
immaterial. For \(B^{13}\) and \(W^7_{p,q}\) use the metric
with factor \(1/2\) in the second summand above. Strong positivity
for these choices is the conclusion of \cite[Theorem~4.2 and
\S\S5.3, 5.5]{BM}. Appendix~\ref{sec:estimates} proves all three
metric assertions directly. We specify the intermediate groups and check
their invariance.

For \(B^{13}\) the chain is
\[
    L=\mathrm{Sp}(2)\cdot S^1\ \subset\
      J=\mathrm U(4)\ \subset\ K=\mathrm{SU}(5),
 \qquad A\longmapsto\operatorname{diag}(A,\det(A)^{-1}).
\]
The identity component of the center of \(L\) is
\(\{\operatorname{diag}(zI_4,z^{-4}):|z|=1\}\), since the center of
\(\mathrm{Sp}(2)\) is finite. Its centralizer in \(K\) is exactly
\(J\). Indeed commuting with one member having distinct eigenvalues
\(z,z^{-4}\) forces preservation of the four-plane and the line,
and block diagonality suffices for the whole circle. Every
automorphism preserving \(L\) preserves this central circle and
therefore \(J\).

For \(W^7_{p,q}\) one has
\[
 L=\{\operatorname{diag}(z^p,z^q,z^{-p-q}): |z|=1\}\ \subset\
        J=\mathrm U(2)\ \subset\ K=\mathrm{SU}(3),
        \qquad p\ge q\ge1,\quad \gcd(p,q)=1,
\]
with the analogous block inclusion of \(J\). These are the
\(\mathrm{SU}(3)\) presentations in Table~A of \cite{WZ},
including the case \(p=q=1\). Entrywise conjugation preserves
both subgroups. By Lemma~\ref{lem:auto} it remains to check an
inner automorphism preserving \(L\). Its restriction to the
circle sends \(z\) to \(z\) or \(z^{-1}\), since an invertible
endomorphism of its integral lattice acts by \(1\) or \(-1\).
Conjugation cannot send the infinitesimal generator to its negative.
The eigenvalues after division by \(\mathrm i\) have two positive
and one negative entries, and negation reverses these counts.
Hence the conjugating matrix preserves the positive two-plane
and the negative line. It lies in \(J\), proving the required
invariance even when \(p=q\).

\subsection{The Wallach flags and the fixed-point argument}
We treat the three Wallach flags together. For \(W^6\) and
\(W^{12}\), \cite[Theorem~A]{Flag} already implies that the
given lifted metric is strongly positive. We give an independent
descent using the explicit metrics of Appendix~\ref{sec:estimates},
to exhibit the common argument with \(W^{24}\). First we need a
restriction on the possible deck groups.

\begin{lemma}[Synge's argument {\cite{Synge}}]\label{lem:synge}
Every orientation-preserving isometry of a closed connected
oriented even-dimensional manifold of positive sectional curvature
has a fixed point.
\end{lemma}
\begin{proof}
If the isometry \(\gamma\) is fixed-point free, choose a minimum
of \(p\mapsto d(p,\gamma p)\), of value \(l>0\).
Let \(c:[0,l]\to X\) be a minimizing unit speed geodesic from
\(p\) to \(\gamma p\), which exists by completeness and compactness.
For any smooth field \(V\) along \(c\) with
\(V(l)=d\gamma\,V(0)\), consider the variation
\(F(s,t)=\exp_{c(t)}(sV(t))\). The endpoints remain related by
\(\gamma\), since isometries preserve geodesics and their velocities.
Thus each varied curve has length at least \(l\). Its energy
\(\mathcal E(s)=\tfrac12\int_0^l|\partial_t F|^2\,dt\)
is at least \(l/2\) by Cauchy--Schwarz, with equality at \(s=0\).

Write \(T=\partial_t F\), \(U=\partial_s F\). Torsion freeness
gives \(\nabla_sT=\nabla_t U\). Since \(\nabla_t T=0\) at
\(s=0\), differentiation and integration by parts give
\(0=\mathcal E'(0)=\langle V(l),\dot c(l)\rangle-\langle V(0),\dot c(0)\rangle\).
Every initial vector is allowed, by interpolating its two prescribed
endpoint values in a parallel frame. Hence \(d\gamma\,\dot c(0)=\dot c(l)\).

Let \(P\) be parallel translation along \(c\), which preserves
orientation by continuity. The special orthogonal map
\(P^{-1}d\gamma\) fixes \(\dot c(0)\). On its odd-dimensional
orthogonal complement it has a unit fixed vector. Indeed nonreal
eigenvalues come in conjugate pairs and the multiplicity of \(-1\)
is even by the determinant. Take \(V\) to be the parallel translate
of this fixed vector. It satisfies the endpoint condition.
Differentiating the energy once more and using
\(\nabla_sU=0\) for this exponential variation gives
\[
 \mathcal E''(0)
  =\int_0^l \bigl(|\nabla_t V|^2+
        g(R(V,\dot c)V,\dot c)\bigr)\,dt
  =-\int_0^l\sec_g(V,\dot c)\,dt<0 .
\]
Here \(\nabla_s\nabla_t U=\nabla_t\nabla_s U+R(U,T)U\)
and the sign in the last equality is skew-symmetry in the last
pair. This contradicts minimality.
\end{proof}

\begin{proof}[Completion of the proof of Theorem~\ref{thm:cover}]
The remaining three spaces are \(X=K/L\) with
\((K,L)=(\mathrm{SU}(3),T^2),(\mathrm{Sp}(3),\mathrm{Sp}(1)^3)\)
or \((F_4,\operatorname{Spin}(8))\). In the last case use the notation of
Section~\ref{sec:bundle}. If \(\Gamma\) is trivial use the metrics in
Appendix~\ref{ssec:matrixchains} for the first two spaces and
Proposition~\ref{prop:flag-bundle} for the third. Suppose it is
nontrivial. The manifold \(X\) is orientable since it is simply
connected. The orientation character of \(\Gamma\) is injective by
Lemma~\ref{lem:synge} and freeness. Thus \(\Gamma\) is generated
by a single involution \(\gamma\).

Write \(\chi\) for entrywise complex conjugation on \(\mathrm{SU}(3)\)
or the identity on the other two groups. It preserves \(L\).
By Lemma~\ref{lem:auto} and the commuting-map description after
\eqref{eq:deck} we can write
\[
           \gamma(kL)=a\,\chi^\epsilon(k)\,nL,\qquad
       a\in K,\quad \epsilon\in\{0,1\},\quad n\in N_K(L).
\]
Indeed a left translation composed with \(\chi^\epsilon\) induces
the prescribed automorphism on the infinitesimal action. Composing
with its inverse then gives a commuting transformation.

In each case the normalizer quotient permutes three objects.
For the first two groups the only complex or quaternionic lines
in the defining three-dimensional vector space fixed as lines by
\(L\) are the three coordinate lines. In the complex case use a
diagonal matrix of three different eigenvalues. In the quaternionic
case, changing the sign of one nonzero coordinate of a vector with
another nonzero coordinate cannot give a right scalar multiple,
because the unchanged coordinate forces the scalar to be one.
The subgroup fixing all three lines is \(L\), and real signed
permutation matrices of determinant one realize every permutation.
Hence \(N_K(L)/L\cong S_3\), and \(\chi\) induces the identity on it.

In the \(F_4\) case the common fixed
points of \(L\) on \(M\) are the three diagonal coordinate
projections. Indeed \((I,-I)\in L\) forces \(z=0\) in
\eqref{eq:J}, and the rotations of \(b_0^\perp\) force \(v\)
to lie in \(\mathbb{R} b_0\). The projection is then diagonal with
exactly one diagonal entry equal to one. Conversely \(L\) fixes
all three. The subgroup fixing all three is exactly \(L\), since
fixing the first puts an element in \(H\), and fixing the second
forces \(b_0\) to be fixed. Consequently the normalizer of \(L\)
acts by permutations of this triple, with kernel \(L\), and every
permutation is realized by a real permutation matrix acting by
conjugation. Thus \(N_G(L)/L\cong S_3\), and \(N/L\) is the
subgroup exchanging the last two projections.

In each of the three cases the group of left translations is
centerless. In fact the kernel of the \(K\)-action is a normal
subgroup contained in the proper subgroup \(L\). Its Lie algebra
is zero by simplicity. The kernel is therefore discrete and central
by connectedness. Conversely the center is contained in \(L\).
For \(\mathrm{SU}(3)\) and \(\mathrm{Sp}(3)\) a central element
preserves each coordinate line, since it commutes with the diagonal
action and cannot permute lines with different diagonal entries.
For \(F_4\) the center is trivial by Appendix~\ref{sec:lie}.
Thus the kernel is precisely the center. If a left translation
were central as a transformation, the group commutator of a
representative with each \(k\in K\) would lie in this discrete
kernel. The commutator varies continuously with \(k\) and equals
the identity when \(k=1\), so the representative itself is central.
This proves the claim.

The right translations commute with the left translations, hence
their intersection is trivial. Squaring the formula for \(\gamma\)
gives left factor \(a\chi^\epsilon(a)\) and right factor
\(\chi^\epsilon(n)n\). The latter has class \((nL)^2\) since
\(\chi\) acts trivially on the quotient. It follows that
\((nL)^2=1\). Conjugating by a right translation from the
normalizer, we can put this class in any chosen transposition
subgroup of \(S_3\). All transpositions are conjugate, and we
can use representatives fixed by \(\chi\). The order reversal
in composition of right translations leaves conjugacy unchanged.

For \(W^6,W^{12}\) choose the transposition of the first two
lines. It has a representative in \(J\) from the table of
Appendix~\ref{ssec:matrixchains}. Its right translation preserves
the indicated metric. Indeed compose it with inverse left translation
by the same representative to obtain a conjugation preserving both
\(L\) and \(J\). The map \(\chi\) also preserves both. Therefore
the whole conjugated involution is an isometry of that strongly
positive metric. For \(W^{24}\) use the subgroup \(N/L\) above.
By Lemma~\ref{lem:torus} an additional left translation conjugates
\(a\) into \(H\) without altering the right factor. The resulting
involution preserves the metric of Proposition~\ref{prop:flag-bundle}.
In all cases pulling the chosen metric back by the conjugating
diffeomorphism gives invariance under the original deck action.
The descent argument at the start of the section finishes the proof.
\end{proof}

\section{Isotropic curvature and weak quarter-pinching}\label{sec:pinch}

In this section all curvature conventions are those of
Section~\ref{sec:result}. For an orthonormal four-frame write
\(R_{ijkl}=\mathcal{R}_g(e_i\wedge e_j,e_k\wedge e_l)\).
Nonnegative isotropic curvature means
\begin{equation}\label{eq:isotropic}
      R_{1313}+R_{1414}+R_{2323}+R_{2424}-2R_{1234}\ge0
\end{equation}
for every such frame. The relevant hypothesis below concerns
the product with a Euclidean line.

\begin{theorem}\label{thm:pinch}
Let \(Y\) be a closed connected manifold of dimension at least two
with a metric \(g\) of positive sectional curvature. Either of
the following additional assumptions implies that \(Y\) admits
a metric of strongly positive curvature.
\begin{enumerate}[label=\textup{(\roman*)},leftmargin=2em]
 \item \((Y,g)\times\mathbb{R}\) has nonnegative isotropic curvature.
 \item At every \(p\in Y\) the maximum and minimum of the sectional
       curvatures at \(p\) satisfy \(K_{\max}(p)\le4K_{\min}(p)\).
\end{enumerate}
\end{theorem}

\subsection{From the pinching bound to the four-frame inequality}
Dimensions at most four are already covered by Section~\ref{sec:removal}.
Assume the dimension is at least five. We prove the implication
from \textup{(ii)} to \textup{(i)} pointwise. This gives a direct
way to see the constant in this reduction. The classification
in the weakly pinched case is also given in \cite{BSweak} and
\cite[Corollary~5.5]{BS}.

At a fixed point write \(M_1=K_{\max}\), \(m_1=K_{\min}\), and
for an orthonormal four-frame in \(Y\) put
\(A=R_{1234}, B=R_{1324}, C=R_{1423}\).
The cyclic identity reads \(A+C-B=0\). For distinct indices set
\[
 D_{ik;jl}=\sum_{\varepsilon,\eta=\pm1}\varepsilon\eta\,
  \mathcal{R}_g\left[
     \frac{e_i+\varepsilon e_k}{\sqrt2}
         \wedge\frac{e_j+\eta e_l}{\sqrt2}\right].
\]
There are two positive and two negative signs, and each pair in
the formula is orthonormal. Therefore
\(|D_{ik;jl}|\le2(M_1-m_1)\). On expansion the signed summation
selects the terms odd in each sign. These come from the pairings
of \(e_i\wedge e_j\) with \(e_k\wedge e_l\) and
\(e_i\wedge e_l\) with \(e_k\wedge e_j\), each in two orders.
The square contributes \(1/4\) and the four sign choices contribute
a factor four, giving \(D_{ik;jl}=2(R_{ijkl}+R_{ilkj})\).
In particular
\[
 D_{13;24}=2(A-C),\qquad D_{14;23}=2(-A-B),\qquad
             D_{13;24}-D_{14;23}=6A .
\]
This proves Berger's estimate
\(|R_{1234}|\le 2(M_1-m_1)/3\le2m_1\) under \textup{(ii)}.

For an orthonormal four-frame in \(Y\times\mathbb{R}\), regard its span
as a Hermitian plane with complex structure sending the first
vector to the second and the third to the fourth. The left side
of \eqref{eq:isotropic} is \(\mathcal{R}(\zeta,\bar\zeta)\), using the
complex bilinear extension of the product curvature form and
\[
       \zeta=(e_1+\mathrm i e_2)\wedge(e_3+\mathrm i e_4).
\]
Indeed the real and imaginary parts of \(\zeta\) give the squares of
\(e_1\wedge e_3-e_2\wedge e_4\) and
\(e_1\wedge e_4+e_2\wedge e_3\). The cross terms combine to
\(-2B+2C=-2A\). A unitary change of frame preserves this expression,
because it multiplies \(\zeta\) by a determinant of modulus one.
Unitary maps act transitively on the real unit sphere in a Hermitian
plane, by completing a unit vector to a unitary basis. We can
therefore arrange that the projection of the direction of \(\mathbb{R}\)
onto the span is parallel to the last vector, unless that projection
is zero, when no adjustment is needed.

The first three vectors now belong to \(TY\). The last projects
to a vector of the form \(\mu e_4'\) in \(TY\), with \(0\le\mu\le1\)
and \(e_4'\) a unit vector perpendicular to the first three.
If the projection vanishes choose any such vector. Product
curvature uses only these projections. The expression tested in
\eqref{eq:isotropic} is thus at least
\[
       2(1+\mu^2)m_1-2\mu(2m_1)=2(1-\mu)^2m_1\ge0.
\]
This proves \textup{(i)}.

\subsection{The classification input}
The metric is locally irreducible. A nontrivial local product
would have a plane with one direction in each factor of sectional
curvature zero, by the product computation of Section~\ref{sec:cheeger}.
Under \textup{(i)} we can therefore apply the following external
result of Brendle and Schoen \cite[Theorem~5.4]{BS}. For a compact
locally irreducible manifold of dimension at least four whose
product with a line has nonnegative isotropic curvature, one of
three conclusions holds. The rescaled Ricci flow converges to a
metric of constant sectional curvature one, the given metric is
locally symmetric, or its universal cover is K\"ahler.

In the first case the limiting metric has curvature operator the
identity, by Lemma~\ref{lem:four} and Bianchi. In the second,
the complete simply connected locally symmetric cover is globally
symmetric by the local-to-global theorem for symmetric spaces
\cite[Ch.~IV]{Helgason}. It is homogeneous, since the symmetry
at the midpoint of a minimizing geodesic interchanges the two
endpoints. Now Theorem~\ref{thm:cover} applies. In the third
case we give the descent argument in detail.

\subsection{A positively curved K\"ahler cover}
Let \(X\) be the universal cover, with the lifted metric still
denoted \(g\). It is compact and has finite deck group by the
argument at the start of Section~\ref{sec:covers}. Let \(J\) be its
parallel orthogonal complex structure. Parallelism gives
\(R(x,y)J=J R(x,y)\) by expanding the definition of curvature.
Thus
\(\mathcal{R}_g(x\wedge y,Jz\wedge Jw)=\mathcal{R}_g(x\wedge y,z\wedge w)\),
and pair interchange gives the corresponding identity in the first
pair. Apply Bianchi to \(x,Jx,y\) with fourth argument \(Jy\).
The second term is \(\mathcal{R}_g(Jx\wedge y,x\wedge Jy)=-\mathcal{R}_g[x\wedge Jy]\)
by applying \(J\) to the first pair. The third is
\(\mathcal{R}_g(y\wedge x,Jx\wedge Jy)=-\mathcal{R}_g[x\wedge y]\).
Consequently for nonzero \(x,y\),
\begin{equation}\label{eq:bisectional}
 \mathcal{R}_g(x\wedge Jx,y\wedge Jy)=\mathcal{R}_g[x\wedge y]+\mathcal{R}_g[x\wedge Jy]>0 .
\end{equation}
At least one wedge is nonzero since \(y,Jy\) are independent.
This is positive holomorphic bisectional curvature. The theorem
of Siu and Yau \cite{SY} identifies \(X\) biholomorphically with
\(\mathbb C\mathrm P^m\).

We check that every deck map is holomorphic or antiholomorphic.
For such an isometry the pullback \(J'\) of \(J\) is another
parallel orthogonal complex structure. The parallel self-adjoint
endomorphism \(A=-(JJ'+J'J)/2\) must be scalar. Indeed it
commutes with every \(R(x,y)\), again by parallelism. If \(x,y\)
are unit eigenvectors in distinct eigenspaces then \(R(x,y)y\)
lies in the eigenspace of \(y\), so \(g(R(x,y)y,x)=0\), impossible.
Write \(A=aI\). The scalar is constant by parallelism. Then
\(B=J'-aJ\) is skew, anticommutes with \(J\), and satisfies
\(B^2=-(1-a^2)I\) by multiplication. Thus \(|Bx|^2=(1-a^2)|x|^2\).
If \(|a|<1\), the map \(K=B/\sqrt{1-a^2}\) is a parallel
orthogonal complex structure anticommuting with \(J\). Applying
it to the last pair of \eqref{eq:bisectional} gives
\[
 \mathcal{R}_g(x\wedge Jx,y\wedge Jy)
       =-\mathcal{R}_g(x\wedge Jx,Ky\wedge JKy)<0,
\]
contrary to that equation. Therefore \(B=0\), \(J'=\pm J\).
The differential of each deck map is everywhere complex linear
or everywhere conjugate linear, as claimed.

\subsection{An invariant projective metric}
We include the projective linearity argument to make clear the
effect of the deck group on the choice of metric. A holomorphic
automorphism of \(\mathbb C\mathrm P^m\) carries projective lines
to projective lines and acts projectively on each of them. Here
are the details. The group \(H_2(\mathbb C\mathrm P^m;\mathbb Z)\)
is generated freely by the class of a projective line. Indeed
the filtration by coordinate projective subspaces has one cell
in each even dimension and none in odd dimensions. A characteristic
map for the \(2k\)-cell is
\[
     \{z\in\mathbb C^k:|z|\le1\}\longrightarrow\mathbb C\mathrm P^k,
                  \qquad z\longmapsto[z:\sqrt{1-|z|^2}].
\]
Its interior parametrizes the last affine chart and the boundary
maps into the preceding projective subspace. Thus the cellular
boundary maps vanish and the two-dimensional subspace
\(\mathbb C\mathrm P^1\) gives the generator. Any line is carried
to this one by a unitary matrix, which can be joined to the identity
by diagonalizing it and varying its eigenvalue angles.
The oriented intersection of this class with a hyperplane is one,
as seen by choosing a transverse coordinate line. An automorphism
acts on the generator by \(1\) or \(-1\).

Restrict the automorphism to a projective line. A holomorphic map
of the Riemann sphere to projective space is given by homogeneous
polynomials of the same degree \(d\) in two variables with no
common zero. To see this, divide its coordinates by one that is
not identically zero. The ratios are meromorphic on the sphere,
since locally they are quotients of holomorphic functions. Each
is rational. In an affine variable subtract its principal parts
at the finitely many finite poles, then subtract the polynomial
part at infinity. The remainder is holomorphic on the compact
sphere and hence constant. Clear common denominators of the ratios,
cancel the common polynomial factors and homogenize to the largest
degree. There is no common finite zero and at infinity some leading
coefficient is nonzero. Agreement wherever the ratios were defined
gives agreement everywhere by continuity.

A hyperplane not containing the image cuts this polynomial tuple
in \(d\) zeros counted with multiplicities, by the fundamental
theorem of algebra including the zero at infinity when present.
This count is the oriented intersection number. In a local
coordinate a zero of order \(r\) is \(z^r\) times a nonvanishing
holomorphic factor, so its local winding number and intersection
multiplicity are \(r\). The map is nonconstant, thus \(d>0\).
The homology calculation forces \(d=1\). Its two coefficient
vectors are independent since there is no common zero. This proves
the line assertion including projective linearity on that line.

To pass from lines to the entire space, apply the assertion to
the automorphism and its inverse. They preserve projective spans
because adjoining one point to a projective subspace spans the
union of the lines from that point to the subspace. In particular
the images of the \(m+1\) coordinate points are independent.
Composing with a projective linear map, fix all these points.
The hyperplane at infinity is then fixed as a set. In the affine
chart with origin the first coordinate point, each coordinate
axis is preserved and the restriction fixes its origin and point
at infinity. A degree-one transformation of a line fixing zero
and infinity is multiplication by a nonzero scalar. Compose with
a diagonal map to make the restrictions the identity. A line
parallel to an axis has that axis's fixed point at infinity, so
is carried to a parallel line. Varying one affine coordinate
therefore leaves every other output coordinate unchanged.
Each output coordinate depends only on its own input, and on its
axis it is the identity. The normalized map is the identity on
the affine chart and hence everywhere. This proves projective
linearity. For an antiholomorphic map compose first with ordinary
complex conjugation.

\begin{proof}[Completion of the proof of Theorem~\ref{thm:pinch}]
Choose for each element \(\gamma\in\Gamma\) a complex linear or
conjugate-linear lift \(A_\gamma\) to \(\mathbb C^{m+1}\).
Normalize the complex matrix part to have determinant of modulus
one by multiplying by a positive scalar. Two lifts of the same
type with the same projectivization differ by a complex scalar.
Indeed their relative linear map fixes every line and hence is
scalar by applying it to the basis vectors and their pairwise
sums. The matrix part of a composite is the product of the two
matrix parts, with the second conjugated when the first map
is conjugate linear. Its determinant again has modulus one.
Thus \(A_\gamma A_\eta\) differs from \(A_{\gamma\eta}\) by a
scalar of modulus one.

The squared norm \(H(z)=\sum_{\gamma\in\Gamma}|A_\gamma z|^2\)
is positive Hermitian. Each term from a conjugate-linear map is
also Hermitian, since \(|C\bar z|^2=|\bar C z|^2\).
Right multiplication permutes the summands up to unit scalars,
so \(H(A_\eta z)=H(z)\). The unit sphere of this Hermitian norm
is round for its own real metric, by a complex linear change of
basis to an orthonormal basis. All the lifts act by isometries and
preserve the circle fibres of its Hopf projection onto projective
space. They therefore preserve the horizontal metric downstairs.
This gives a deck-invariant Fubini--Study metric on \(X\).
It has strongly positive curvature by the Hopf calculation in
Section~\ref{sec:covers}. Averaging the modifying form and descending
proves the assertion on \(Y\).
\end{proof}

These applications give sufficient hypotheses for the existence of
a strongly positive metric. They leave open the general existence
question of Section~\ref{sec:scope}, where no extra hypothesis is placed
on a metric of positive sectional curvature.

\clearpage
\appendix
\section{An independent adjoint calculation of the orbit map}\label{sec:lie}

The computation of \eqref{eq:Astar} in the body of the proof used
only a real \(3\times3\) rotation. Here we recover it by exponentiating
the adjoint action on \(\mathfrak f_4\). We include the trace calculation
that determines the relative normalization of the group and the plane.

\subsection{The symmetric decomposition and its inner product}
Regard \(G=F_4\) as a subgroup of the orthogonal group of \(\mathcal{J}\),
as in Section~\ref{sec:spin}. The Lie algebra consists of the
derivations \(D\) of the product on \(\mathcal{J}\). Indeed, differentiating
product preservation at the identity gives
\(D(X\circ Y)=DX\circ Y+X\circ DY\). Conversely for a derivation,
differentiating
\(e^{-sD}(e^{sD}X\circ e^{sD}Y)\) gives zero, so \(e^{sD}\in G\).
This identifies the algebra with a real vector subspace of
\(\mathfrak{so}(\mathcal{J})\), closed under commutators by expanding the two product
rules. Define
\begin{equation}\label{eq:Qext}
            Q_G(D,D')=-\tfrac16\operatorname{Tr}_{\mathcal{J}}(DD').
\end{equation}
This is positive definite since the derivations are skew.
Cyclicity of trace gives invariance under conjugation and
\(Q_G([D,D'],D'')=Q_G(D,[D',D''])\).

On \(\mathfrak{h}\), \eqref{eq:spinact} has two trivial real summands, the
vector action on \(U\) and the spin action on \(S\). For a basis
element \(E_{ij}\) the square in the vector representation has
trace \(-2\), and the square in the spin representation has trace
\(-16/4=-4\). Distinct basis elements are trace orthogonal in
both representations by the matrix units and Lemma~\ref{lem:traces}.
The total trace \(-6\) in \eqref{eq:Qext} gives exactly
\(Q_G|_{\mathfrak{h}}=Q\).

Let \(s_o=(I,-I)\) be the symmetry at \(o\) and use conjugation by
\(s_o\) as an involution of the derivation algebra. Its \(+1\)
eigenspace equals \(\mathfrak{h}\). In fact the elements of \(H\) commute
with \(s_o\). Conversely a fixed derivation \(D\) satisfies
\(Do=s_o(Do)\), while \(Do\in T_o M\), on which \(s_o\) acts as
\(-I\). Thus \(Do=0\) and \(e^{sD}\) fixes \(o\), so \(D\in\mathfrak{h}\).
Write \(\mathfrak{m}\) for the \(-1\) eigenspace. The two spaces are
\(Q_G\)-orthogonal because the involution is isometric. Multiplication
of eigenvalue signs in a commutator yields
\[
     [\mathfrak{h},\mathfrak{h}]\subset\mathfrak{h},\qquad [\mathfrak{h},\mathfrak{m}]\subset\mathfrak{m},\qquad
                                  [\mathfrak{m},\mathfrak{m}]\subset\mathfrak{h} .
\]
The map \(\mathfrak{m}\to T_o M\), \(D\mapsto Do\), is injective since its
kernel lies in \(\mathfrak{h}\). It is onto because the velocities of
\(hL_r h^{-1}\) at zero give all unit tangent directions and the
\(\mathfrak{h}\)-component acts trivially at \(o\).

\subsection{The length of the radial generator}\label{ssec:radial-generator}
Let \(E=\left.\frac d{dr}\right|_0 L_r\), so that \(L_r=\exp(rE)\)
as transformations of \(\mathcal{J}\). Conjugating \(D_r\) by
\(\operatorname{diag}(1,-1,-1)\) changes \(r\) to \(-r\). Its conjugation action
on \(\mathcal{J}\) is \(s_o\), so \(E\in\mathfrak{m}\) and \(Eo=\iota_o e\).
To compute \(\operatorname{Tr}_{\mathcal{J}} E^2\), decompose a Hermitian octonionic
matrix into its real symmetric part and its seven imaginary skew
parts. As a representation of real rotations this is
\[
         \mathcal{J}=\operatorname{Sym}_3(\mathbb{R})\oplus
                                \bigoplus_{j=1}^7\mathfrak{so}(3).
\]
On real symmetric matrices the trace of the first \(2\times2\)
block and the \(33\)-entry are fixed. The pair of entries in
positions \(13,23\) rotates with angular speed \(1/2\). In the
traceless first block, conjugation of
\(\left(\begin{smallmatrix}x&y\\y&-x\end{smallmatrix}\right)\)
sends \((x,y)\) to
\((x\cos r-y\sin r,x\sin r+y\cos r)\), of speed one.
A rotation of speed \(a\) on a real plane has infinitesimal square
\(-a^2 I_2\). Thus the symmetric summand contributes
\(-2(1/4+1)=-5/2\). Each skew summand has one fixed coordinate
and a rotating pair of speed \(1/2\), contributing \(-1/2\).
The sum is \(-5/2-7/2=-6\). This proves \(Q_G(E,E)=1\).

The map \(D\mapsto Do\) intertwines conjugation by \(H\) with the
isotropy action, since \(h o=o\). Every \(g_0\)-unit tangent vector
is a translate of \(Eo\). Thus its unique preimage in \(\mathfrak{m}\)
has \(Q_G\)-norm one by invariance, and scaling and polarization
give the full isometry. We may now identify \(\mathfrak{m}=S\), \(E=e\).
Differentiating the intertwining identity shows
\([Z,x]=\rho(Z)x\) in this identification. Invariance then gives
\[
 Q_G([x,y],Z)=Q_G([Z,x],y)=\langle Z\cdot x,y\rangle
     \qquad(x,y\in\mathfrak{m},\ Z\in\mathfrak{h}).
\]
As \([x,y]\in\mathfrak{h}\), this identifies it with \(B(x,y)\) of
\eqref{eq:B}, including its sign.

\subsection{The odd part of the exponential}
For \(p=\exp(re)o\), transport \(A_pZ\) back to \(o\) by
\(\exp(-re)\). Differentiating
\[
  \exp(-re)\exp(sZ)\exp(re)o
        =\exp\bigl(s\operatorname{Ad}_{\exp(-re)}Z\bigr)o
\]
shows that in \(\iota_r\) the result is
\(\operatorname{pr}_{\mathfrak{m}}\operatorname{Ad}_{\exp(-re)} Z\). Since \(\operatorname{Ad}\) is \(Q_G\)-orthogonal,
the adjoint is
\begin{equation}\label{eq:adjoint}
             A_p^*\iota_r x=\operatorname{pr}_{\mathfrak{h}}\operatorname{Ad}_{\exp(re)}x
                              =\operatorname{pr}_{\mathfrak{h}}\exp(r\operatorname{ad}_e)x .
\end{equation}
The last equality follows by differentiating
\(\exp(re)x\exp(-re)\), obtaining the linear equation
\(Y'=[e,Y]\), \(Y(0)=x\).

The map \(\operatorname{ad}_e\) is skew for \(Q_G\) by invariance. For \(x,y\in\mathfrak{m}\)
we have
\[
 Q_G(-\operatorname{ad}_e^2 x,y)=Q_G([e,x],[e,y])=Q(B(e,x),B(e,y)).
\]
On \(\mathbb{R} e,V_0,W\) the last form has eigenvalues \(0,1,1/4\)
by Lemma~\ref{lem:triality} and orthogonality of the images.
The bracket inclusions show that the even powers of \(\operatorname{ad}_e\)
take \(\mathfrak{m}\) to \(\mathfrak{m}\), and the odd powers take it to \(\mathfrak{h}\).
If \(-\operatorname{ad}_e^2 x=\nu^2 x\) with \(\nu>0\), the surviving part
of \eqref{eq:adjoint} is
\[
 \sum_{k=0}^{\infty}
       \frac{r^{2k+1}(-\nu^2)^k}{(2k+1)!}\,[e,x]
                       =\frac{\sin(\nu r)}{\nu}\,[e,x].
\]
For the zero eigenspace \([e,x]=0\). Taking \(\nu=1\) on \(V_0\)
and \(\nu=1/2\) on \(W\) recovers
\(
 A_p^*\iota_r(v+w)=\sin r\,B(e,v)+2\sin(r/2)B(e,w).
\)
This is precisely \eqref{eq:Astar}, with no division by a vanishing
orbit length.

\subsection{The kernel before the four-forms are added}\label{ssec:nullity}

There is a useful way to see why \(\Phi\) and \(\Psi\) enter
together in Section~\ref{sec:forms}. We can find the exact kernel of
the nonnegative representative \(S_t\) in \eqref{eq:S} before
either four-form is added. This kernel is a property of the chosen
representative in the \(C_t\) variables. A change by a four-form
can alter it.

\begin{proposition}\label{prop:nullity}
For every \(t>0\) the kernel of \(S_t\) in any radial presentation
is the orthogonal direct sum of its parts in
\(\Lambda^2 V\oplus\Lambda^2 W\) and \(V\wedge W\).
Their dimensions are as follows.
\begin{center}
\begin{tabular}{@{}lrrr@{}}
\toprule
Position & Pure part & Mixed part & Total\\
\midrule
\(q=0\) &28&56&84\\
\(0<q<1,\ q\ne3/4\) &0&48&48\\
\(q=3/4\) &21&48&69\\
\(q=1\) &0&56&56\\
\bottomrule
\end{tabular}
\end{center}
At the regular orbit \(q=3/4\), or \(r=2\pi/3\), the restriction of
\(a\Phi+b\Psi\) to \(\ker S_t\) is positive definite if and only if
\(a>0\) and \(b>2a\). At all other points with \(q>0\) the only
condition on these two coefficients is \(a>0\).
\end{proposition}

\begin{proof}
We work on the ray through \(e\), suppressing \(\iota_r\) in all
tangent arguments. Equivariance gives the other rays. Split
\(\mathfrak{h}_0=\mathfrak h_7\oplus\mathfrak h_{21}\) orthogonally by
\[
 \mathfrak h_7=\{B(e,v):v\in V_0\},\qquad
 \mathfrak h_{21}=\{Z\in\mathfrak{h}_0:Z\cdot e=0\}.
\]
The subscripts denote dimensions. Indeed the first map is isometric
by Lemma~\ref{lem:triality}, and its orthogonal complement is the
second space by \eqref{eq:B}. In particular the map \(Z\mapsto
Z\cdot e\) on \(\mathfrak{h}_0\) is isometric on \(\mathfrak h_7\) and
annihilates \(\mathfrak h_{21}\). For the first assertion apply
\(\rho(B(e,v))|_V=ve^{\mathsf T}-ev^{\mathsf T}\) to \(e\).
Write \(\pi_7,\pi_{21},\pi_\ell\) for the three orthogonal
projections in \(\mathfrak{h}=\mathfrak h_7\oplus\mathfrak h_{21}\oplus\mathfrak{l}\).

\emph{The vertical square on the joint kernel.}
For \(Z\in\mathfrak g\) let \(Z^\#\) be its action field on \(M\).
At \(o\), the endomorphism \(x\mapsto\nabla_x^0 Z^\#\) equals
\(\rho(\operatorname{pr}_{\mathfrak{h}} Z)\). The assertion for \(Z\in\mathfrak{h}\) was proved
just before \eqref{eq:origin}. For \(Z\in\mathfrak{m}\), the symmetry \(s_o\)
pushes the field to \(-Z^\#\), since \(\operatorname{Ad}_{s_o}Z=-Z\).
An isometry preserves the connection by \eqref{eq:koszul}.
Thus it conjugates the derivative endomorphism at \(o\) by
\(ds_o=-I\), leaving it unchanged, while the sign change of the
field negates it. Hence that endomorphism is zero.

Transport the derivative for \(Z\in\mathfrak{h}\) at \(p\) back by
\(\exp(-re)\). The transported field is the action field of
\(\operatorname{Ad}_{\exp(-re)}Z\), as follows by differentiating conjugation
of its flow. By \eqref{eq:E}, the assertion at \(o\) and invariance
of \(Q_G\),
\[
 \begin{aligned}
 Q(\mathcal E_p\xi,Z)
  &=Q_G(B\xi,\operatorname{pr}_{\mathfrak{h}}\operatorname{Ad}_{\exp(-re)}Z)\\
  &=Q_G(\operatorname{Ad}_{\exp(re)}B\xi,Z).
 \end{aligned}
\]
In particular \(\mathcal E_p\) vanishes on \(\ker B\). The first
two squares of \eqref{eq:S} vanish exactly when \(B\xi=D_p\xi=0\).
Under these conditions \(\mathcal E_p\xi+tD_p\xi/2=0\), so
\eqref{eq:vertical} makes the last square zero as well. We have proved
\begin{equation}\label{eq:joint-kernel}
                       \ker S_t=\ker B\cap\ker D_p .
\end{equation}

\emph{The three action components.}
Put \(J_0=\operatorname{ad}_e\) in this proof. On \(\mathfrak{m}\) its square was computed
in the preceding subsection. For \(Z\in\mathfrak h_{21}\) we have
\(J_0Z=-Z\cdot e=0\). Every element of \(\mathfrak h_7\) is
\(J_0 v\) with \(v\in V_0\), and every element of \(\mathfrak{l}\)
is \(J_0 w\) with \(w\in W\), by \eqref{eq:Astar}. Since
\(J_0^2J_0 x=J_0 J_0^2x\), this gives
\[
                J_0^2|_{\mathfrak{h}}=-\pi_7-\tfrac14\pi_\ell .
\]
For example the even part of the exponential in the preceding
formula for \(\mathcal E_p\) now gives
\begin{equation}\label{eq:even}
      \mathcal E_p=\bigl(\pi_{21}+(1-2q)\pi_7+c\,\pi_\ell\bigr)B .
\end{equation}
Indeed the odd powers send \(\mathfrak{h}\) into \(\mathfrak{m}\), and the even
series are \(1,\cos r,\cos(r/2)\), respectively.

For a pure bivector write \(A=B\alpha\) and \(Y=B\beta\) as in
\eqref{eq:split}. The calculation of \([K_v,K_{v'}]\) before
\eqref{eq:T} gives \(\mathcal T\alpha=\pi_{21}A\).
In detail, on \(V\) that commutator is \(\kappa(v\wedge v')\)
for \(v,v'\in V_0\), exactly the action of \(B(v,v')\).
The action of \(\mathfrak{h}_0\) on \(V\) is faithful. These elements
span the \(21\)-dimensional stabilizer, and the \(e\wedge V_0\)
component is annihilated by \(\mathcal T\).

For the other bracket use the derivation identity twice. For
arbitrary \(x,y\in\mathfrak g\) Jacobi gives
\[
 J_0^2[x,y]=[J_0^2x,y]+2[J_0x,J_0y]+[x,J_0^2y].
\]
Putting \(x=w,y=w'\) in \(W\) gives, for \(Y=B(w,w')\),
\[
        -\pi_7Y=-\tfrac12Y+\tfrac12\mathcal U(w\wedge w').
\]
Here \(2J_0w=Jw\) by \eqref{eq:Astar}. Thus on all of
\(\Lambda^2W\) we have
\(\mathcal U\beta=\pi_{21}Y-\pi_7Y\).
For \(x=v\in V_0,y=w\in W\) the left side of the twice
differentiated bracket is \(-[v,w]/4\), since \([v,w]\in\mathfrak{l}\).
The first and last terms on the right sum to \(-5[v,w]/4\).
Therefore \([J_0v,J_0w]=[v,w]/2\).

Split the mixed part uniquely as \(\gamma=e\wedge w+\gamma_0\)
with \(\gamma_0\in V_0\wedge W\).
The adjoint in \eqref{eq:Astar} kills \(e\), acts on \(V_0\)
as \(2scJ_0\) and on \(W\) as \(2sJ_0\).
Using the three bracket calculations just made gives
\begin{equation}\label{eq:joint-blocks}
 \begin{aligned}
  D_p(\alpha+\beta)&=q\bigl(4c^2\pi_{21}A+\pi_{21}Y-\pi_7Y\bigr),\\
  D_p\gamma&=2qc\,B\gamma_0 .
 \end{aligned}
\end{equation}
For instance the mixed coefficient is
\((2sc)(2s)/2=2qc\). The pure and mixed images are orthogonal
for both maps in \eqref{eq:joint-kernel}, lying in \(\mathfrak{h}_0\)
and \(\mathfrak{l}\), respectively.

\emph{Counting the dimensions.}
On the pure part \(B\xi=0\) reads \(A=-Y\). Both pure \(B\)-maps
are isomorphisms, so this leaves \(28\) free parameters in \(Y\).
For \(q>0\), \eqref{eq:joint-blocks} imposes
\[
           \pi_7Y=0,\qquad (1-4c^2)\pi_{21}Y=0 .
\]
The second coefficient is \(4q-3\). The pure part therefore has
dimension \(21\) at \(q=3/4\) and zero elsewhere for \(q>0\).
At \(q=0\) no further condition is imposed.

On the mixed part the only equation at \(q=0,1\) is \(B\gamma=0\).
The map \(e\wedge W\to\mathfrak{l}\) induced by \(B\) is onto by
\eqref{eq:Astar}, so the dimension is \(64-8=56\).
For \(0<q<1\) we need both \(B\gamma_0=0\) and \(B(e,w)=0\),
the latter forcing \(w=0\). Fix any unit \(v\in V_0\). The map
\(w'\mapsto B(v,w')\) from \(W\) to \(\mathfrak{l}\) is injective by
\eqref{eq:mixednorm}, hence onto by equal dimensions. Thus
\(B:V_0\wedge W\to\mathfrak{l}\) has rank eight, leaving \(7\cdot8-8=48\)
dimensions. This proves the table.

\emph{Signs of the four-forms.}
For \(q>0\) on the joint kernel we have \(A=-Y\), \(B\gamma=0\)
and \(\pi_7Y=0\). Thus \(F\beta=(\mathcal U\beta)\cdot e=0\).
Substituting in \eqref{eq:Phi-full} and \eqref{eq:Psi} gives
\begin{equation}\label{eq:kernel-signs}
        (a\Phi+b\Psi)[\xi]
             =(b-2a)|Y|^2+\tfrac a2|\gamma|^2 .
\end{equation}
The mixed component is present everywhere. The pure component with
arbitrary \(Y\in\mathfrak h_{21}\) is present precisely at \(q=3/4\).
Testing each separately proves necessity. Conversely \(Y=0\)
forces both pure components to vanish because \(A=-Y\) and the
pure maps are isomorphisms. Hence the stated conditions suffice.
\end{proof}

\begin{corollary}\label{cor:all-t}
For each fixed \(t>0\), the Cheeger metric \(g_t\) is strongly
positive precisely on \(M\setminus\{o\}\). For every sufficiently
small \(\lambda>0\), depending on \(t\), the analytic metric
\(e^{-2\lambda f}g_t\) has strongly positive curvature on all of \(M\).
\end{corollary}
\begin{proof}
At \(p\ne o\) choose \(a=1/4,b=1\) in \eqref{eq:kernel-signs}.
Lemma~\ref{lem:kernel} applied to \(S_t\ge0\) shows that adding
a sufficiently small positive multiple of \(\Phi/4+\Psi\) makes
it positive definite. Pullback by \(\Lambda^2 C_t^{-1}\) preserves
this property and changes the representative back to the tangent
variables of \(g_t\). At \(o\) equation~\eqref{eq:origin} and
Proposition~\ref{prop:obstruction} exclude strong positivity, but
all sectional curvatures are positive. The function \(f\) has
\(df(o)=0\) and \(\operatorname{Hess}_{g_t}f(o)=18g_t(o)\) for every \(t>0\),
by \eqref{eq:hesseigs} at \(z=1\). Apply the construction in
Theorem~\ref{thm:removal} with \(S=\{o\}\) and \(h=f\).
The tangential condition is vacuous and the Hessian has zero kernel
there. This proves the assertion. Theorem~\ref{thm:main} gives
the additional quantitative bound and a single analytic formula
for the modifying form throughout its parameter range.
\end{proof}

\clearpage
\subsection{An explicit choice for \(t\ge1\)}
One can also keep quantitative control for large \(t\). If \(t\ge1\)
and \(0<\lambda\le10^{-7}/t^2\), put \(g'=e^{-2\lambda f}g_t\) and
\[
 \eta=e^{-2\lambda f}(C_t^{-1})^*\bigl(3\mathfrak b(T_t)+\Theta_1\bigr).
\]
Only the correction \(\Theta_1\) is frozen at parameter one.
The endomorphism \(C_t\) and vertical square \(T_t\) retain
their actual parameter. Then
\begin{equation}\label{eq:large-t}
                  \mathcal{R}_{g'}+\eta\ \ge\ (10\lambda/t)\mathcal{I}_{g'} .
\end{equation}
Indeed the proof of \eqref{eq:omega-initial} uses only the
submersion identity and Bianchi, valid for every \(t>0\).
As \(t^3\ge1\), the group term of \(S_t\) is at least the group
term at \(t=1\), and the vertical square can be discarded. Hence
Lemma~\ref{lem:analytic-bound} at parameter one gives
\(S_t+\Theta_1\ge(q^2/512)\mathcal{I}_{g_0}\).
By the eigenvalues in Section~\ref{sec:orbit}, \(C_t\le(1+t)I\le2tI\).
The area comparison of \eqref{eq:metricconvert} therefore costs
at most \(4t^2\), giving the lower bound
\((q^2/(2048t^2))\mathcal{I}_{g_t}\) after pullback.

The absolute bounds on \(df\) and \(\operatorname{Hess}_{g_t}f\) in
Lemma~\ref{lem:bounds} still hold, since the angular denominators
in \eqref{eq:hesseigs} are at least one. For \(q\le1/10\) these
denominators increase by a factor at most \(t\) relative to their
values at \(t=1\), because \(1+tx\le t(1+x)\) for \(x\ge0\).
The three numerators are positive there and the radial eigenvalue
is independent of \(t\). Thus \(\operatorname{Hess}_{g_t}f\ge(6/t)g_t\).
The conformal contribution in this region is at least
\((12/t-121\lambda)\lambda\,\mathcal{I}_{g_t}\ge(11\lambda/t)\mathcal{I}_{g_t}\),
since \(121\lambda t\le121\cdot10^{-7}\).
For \(q\ge1/10\), subtracting the possible loss of
\(37\lambda\,\mathcal{I}_{g_t}\) leaves a coefficient at least
\[
              \frac1{204800t^2}-37\lambda
                       \ \ge\ 11\lambda\ \ge\ 11\lambda/t .
\]
Multiplication by the conformal factor as in \eqref{eq:changebound}
gives \eqref{eq:large-t}. The comparison of sectional curvatures
in Section~\ref{sec:scope} used only \(t>0\) and \(\lambda\le10^{-7}\),
so these analytic metrics are also nonhomogeneous.

\clearpage
\subsection{Identifying the exceptional Lie type}
For readers starting with the matrix model, we verify the name \(F_4\)
directly at the level of roots. This also identifies the compact
group used above without any choice of covering group.

First, \(G\) is connected. Indeed for each \(g\in G\) the point
\(go\) is \(hL_r o\) for some \(h\in H\), so \(g=hL_r h'\)
for some \(h'\in H\). Both \(H\) and the rotation family are joined
to the identity by paths. The group is compact since it is a closed
subgroup of the orthogonal group of \(\mathcal{J}\). Its center is trivial.
If \(g\) is central, \(go\) is fixed by \(H\). By \eqref{eq:f},
\(f=q(36-28q)>0\) at every \(q>0\), so the orbit map cannot vanish
there. Thus \(go=o\) and \(g\in H\). The adjoint action of a central
element on \(\mathfrak{m}\) is trivial, so the intertwining in Appendix~\ref{ssec:radial-generator}
gives \(K=I\) on \(S\). Equation~\eqref{eq:intertwine} forces
\(D=I\), since \(P(v)^2=|v|^2 I\) implies injectivity of \(P\).

The Lie algebra is simple. An ideal is stable under each
\(\exp(\operatorname{ad}_Z)\), by its power series, and hence under \(H\),
which is generated by the lifted rotations. In particular it
is stable under the involution defined by \(s_o\), so it splits
into its intersections with \(\mathfrak{h}\) and \(\mathfrak{m}\) by the two
eigenprojections. If its intersection with \(\mathfrak{m}\) is nonzero,
transitivity on the unit sphere shows it contains \(\mathfrak{m}\). It then
contains \([\mathfrak{m},\mathfrak{m}]=\mathfrak{h}\), since the \(36\) vectors \(B^* E_{ij}\)
are independent by Proposition~\ref{prop:spectrum}. Otherwise the
ideal lies in \(\mathfrak{h}\) and commutes with \(\mathfrak{m}\), because its bracket
with \(\mathfrak{m}\) belongs to both the ideal and \(\mathfrak{m}\). The action
\(\rho\) is faithful by the trace computation, so the ideal is zero.

Let \(\mathfrak t\) be spanned by \(E_{12},E_{34},E_{56},E_{78}\)
and let \(\varepsilon_j\) be the dual real coordinate functionals
in this order. In writing weights we suppress a common factor
\(\mathrm i=\sqrt{-1}\) on the compact Lie algebra. The complexified
vector representation of this commuting family has weights \(0\)
and \(\pm\varepsilon_j\), since each of the four real planes has
the two complex eigenlines of a rotation and \(b_0\) is fixed.
The action on \(\mathfrak{h}_{\mathbb C}\) is the exterior square of this
representation by \eqref{eq:kappa} and conjugation. Thus the
weights on wedges are the sums of the two corresponding weights.
The four wedges of pairs with opposite weights span the
four-dimensional weight space of weight zero. The remaining weights are
\[
 \{\pm\varepsilon_j:1\le j\le4\}\ \cup\
 \{\pm\varepsilon_j\pm\varepsilon_k:1\le j<k\le4\}.
\]

On \(\mathfrak{m}_{\mathbb C}\) write \(J_j=P_{2j-1}P_{2j}\).
These four operators commute by the Clifford relations and have
square \(-I\). For signs \(\eta_j=\pm1\) the projector onto the
simultaneous eigenvalues \(\mathrm i\eta_j\) is
\[
                  2^{-4}\prod_{j=1}^4(I-\mathrm i\eta_j J_j).
\]
Each nonconstant term in the expansion is traceless by
Lemma~\ref{lem:traces}. The trace of the projector is therefore
\(16/16=1\), and an idempotent has rank equal to its trace since
its eigenvalues are zero and one. By \eqref{eq:rho}, the weights
here are the sixteen vectors
\[
       \tfrac12(\pm\varepsilon_1\pm\varepsilon_2
                        \pm\varepsilon_3\pm\varepsilon_4)
\]
with independent signs. In particular there are no additional
zero weights. The centralizer of \(\mathfrak t\) has dimension
four and contains \(\mathfrak t\), so this abelian subalgebra is
maximal. The \(8+24+16=48\) nonzero adjoint weights just listed
are exactly the coordinate description of the root system \(F_4\).
This explains the Lie type directly from the matrices.

\clearpage
\section{A direct check in local coordinates}\label{sec:coordinates}

The following procedure computes the curvature from the definition
of the metric, using neither the submersion identity nor the conformal
curvature formula. It gives an independent way of checking the
coefficients of the proof. We give the derivative formulas so that
the check can be reproduced in any coordinate implementation.
The proof of Theorem~\ref{thm:main} is independent of both the
pivot tests and the interpolation check below.

\subsection{Derivatives in a chart centered at the test point}
For any one radial presentation, including \(r=\pi\), use the chart
\(\mathcal P(x)=L_r p(x/2)\) from \eqref{eq:chart}. Here the
matrix \(L_r\) is \emph{constant} as \(x\) varies.
Denote by \(p=\mathcal P(0)\) its center and by \(p_i,p_{ij},p_{ijk}\)
the derivatives there in a fixed orthonormal basis \(u_i\) of \(S\).
The linear and quadratic terms in Section~\ref{sec:curv} and the
cubic term of the off-diagonal entries give
\begin{equation}\label{eq:jets}
 \begin{split}
 p_i&=\iota_r u_i,\qquad p_{ij}=L_r\mathrm{II}(u_i,u_j),\\
 p_{ijk}&=-\tfrac12\bigl(\delta_{ij}p_k+\delta_{ik}p_j+\delta_{jk}p_i\bigr).
 \end{split}
\end{equation}
Indeed \(1/(1+|x|^2/4)=1-|x|^2/4+O(|x|^4)\), so the only
cubic term is \(-|x|^2\iota_r x/4\). Its three derivatives give
the stated factor \(2/4\).

Let \(B_0\) denote the matrix of \(g_0\) in this chart and put
a comma before derivative indices. Writing all ambient pairings
with the norm of \eqref{eq:J}, differentiation of
\((B_0)_{ij}=\langle \mathcal{P}_{,i},\mathcal{P}_{,j}\rangle_{\mathcal{J}}\)
gives \(B_0(0)=I\), \(B_{0,k}(0)=0\) by normality of \(p_{ik}\),
and
\begin{equation}\label{eq:g0jets}
 (B_0)_{ij,kl}=\langle p_{ikl},p_j\rangle_{\mathcal{J}}+\langle p_i,p_{jkl}\rangle_{\mathcal{J}}
           +\langle p_{ik},p_{jl}\rangle_{\mathcal{J}}+\langle p_{il},p_{jk}\rangle_{\mathcal{J}}.
\end{equation}
All formulas with derivatives below are evaluated at the chart
center unless stated otherwise.

Let \(Z_a\) be the \(36\) orthonormal generators \(E_{ij}\), and
let \(\mathcal Z_a\) denote the corresponding linear map on \(\mathcal{J}\)
given by
\(\mathcal Z_a X(\alpha,b,v,z)=X(0,0,Z_a v,\rho(Z_a)z)\).
Write \(W_{ia}(x)=\langle \mathcal{P}_{,i},\mathcal{Z}_a\mathcal{P}\rangle_{\mathcal{J}}\).
Its two derivatives are
\begin{align*}
 W_{ia,k}&=\langle p_{ik},\mathcal{Z}_a p\rangle_{\mathcal{J}}
                         +\langle p_i,\mathcal{Z}_a p_k\rangle_{\mathcal{J}},\\
 W_{ia,kl}&=\langle p_{ikl},\mathcal{Z}_a p\rangle_{\mathcal{J}}
         +\langle p_{ik},\mathcal{Z}_a p_l\rangle_{\mathcal{J}}
         +\langle p_{il},\mathcal{Z}_a p_k\rangle_{\mathcal{J}}
         +\langle p_i,\mathcal{Z}_a p_{kl}\rangle_{\mathcal{J}}.
\end{align*}
As \(\mathcal Z_a p\) is tangent, the first term of \(W_{ia,k}\)
vanishes. In particular \(W_{ja,i}=Q(\mathcal E_p(u_i\wedge u_j),Z_a)\)
in the frame \(\iota_r\). Independently, differentiating
\(f=\sum_a|\mathcal Z_a\mathcal P|^2\) gives
\begin{align*}
 f_{,i}&=2\sum_a\langle \mathcal{Z}_a p_i,\mathcal{Z}_a p\rangle_{\mathcal{J}},\\
 f_{,ij}&=2\sum_a\left(
 \langle \mathcal{Z}_a p_i,\mathcal{Z}_a p_j\rangle_{\mathcal{J}}
             +\langle \mathcal{Z}_a p_{ij},\mathcal{Z}_a p\rangle_{\mathcal{J}}\right).
\end{align*}
For the gradient and Hessian of \(q\) in the initial metric one
can use \(- (p_i)_{11}\) and \(-(p_{ij})_{11}\) directly, since
the first metric derivatives vanish here.

For clarity, in the coordinate order
\((a,b,d,x,y,z)=(p_{11},p_{22},p_{33},p_{21},p_{31},p_{23})\),
the ambient metric has weights \(2,2,2,4,4,4\) on the respective
blocks. The last three blocks each have eight real coordinates.
Ordinary multiplication by \(D_r\) and its transpose gives
\[
 \begin{split}
 a'&=c^2a+s^2 b-2cs\operatorname{Re}x,\qquad
 b'=s^2a+c^2 b+2cs\operatorname{Re}x,\quad d'=d,\\
 x'&=cs(a-b)+c^2 x-s^2\bar x,\qquad
 y'=c y-s\bar z,\qquad z'=s\bar y+c z .
 \end{split}
\]
For example, the first two entries in the third row are
\((y,\bar z)\) multiplied on the right by the transpose of the
two-dimensional rotation. These are the coordinates of \(L_r\)
used in \eqref{eq:jets}. In the same order the components acted
on by \(Z_a\) and \(\rho(Z_a)\) are \(((b-d)/2,z)\) and
\((x,y)\), respectively. This accounts for the different factors
of two in the vector and spin components of the action.

\subsection{Differentiating the cometric}
Let \(P_*=B_0^{-1}W\). Its columns are the coordinate vectors of
the action fields, since \(W\) contains their metric duals. In
coordinates \(A^*=P_*^{\mathsf T}B_0\), so the metric matrix
of \eqref{eq:metric} and its inverse are
\[
  G=B_0(I+tP_*P_*^{\mathsf T}B_0)^{-1},\qquad
  K=G^{-1}=B_0^{-1}+tP_*P_*^{\mathsf T}.
\]
Indeed inverting the first product gives
\((I+tP_*P_*^{\mathsf T}B_0)B_0^{-1}=B_0^{-1}+tP_*P_*^{\mathsf T}\). Differentiating
\(B_0 B_0^{-1}=I\) at zero gives
\((B_0^{-1})_{,i}=0\) and \((B_0^{-1})_{,ij}=-B_{0,ij}\).
Hence \(P_*=W\), \(P_{*,i}=W_{,i}\) and
\(P_{*,ij}=W_{,ij}-B_{0,ij}W\) there. The product rule gives
\[
 \begin{aligned}
 K_{,i}&=t(P_{*,i}W^{\mathsf T}+W P_{*,i}^{\mathsf T}),\\
 K_{,ij}&=-B_{0,ij}
    +t\bigl(P_{*,ij}W^{\mathsf T}+W P_{*,ij}^{\mathsf T}
              +P_{*,i}P_{*,j}^{\mathsf T}+P_{*,j}P_{*,i}^{\mathsf T}\bigr).
 \end{aligned}
\]
Differentiating \(KG=I\) once and twice and multiplying on the
left by \(G\) gives
\begin{equation}\label{eq:inversejet}
   G_{,i}=-GK_{,i}G,\qquad
   G_{,ij}=-G(K_{,ij}G+K_{,i}G_{,j}+K_{,j}G_{,i}).
\end{equation}

To avoid evaluating an exponential in rational arithmetic, work in
this chart with
\(\widetilde G=\exp(-2\lambda(f-f(p)))G\),
where \(f(p)\) is constant and \(\lambda\) is the coefficient in
the conformal exponent, equal to \(\delta t^3\) in Theorem~\ref{thm:main}.
Its value at the center is \(G\), its first derivative there is
\(G_{,i}-2\lambda f_{,i}G\), and its second derivative there is
\begin{align*}
 \widetilde G_{,ij}
   &=G_{,ij}-2\lambda(f_{,i}G_{,j}+f_{,j}G_{,i})
            +(4\lambda^2f_{,i}f_{,j}-2\lambda f_{,ij})G .
\end{align*}
These are the usual product and chain rules. Constant multiplication
of a metric by \(a>0\) leaves the connection unchanged by
\eqref{eq:koszul} and multiplies the covariant curvature form by \(a\).
Thus the curvature of \(\widetilde G\) is
\(e^{2\lambda f(p)}\mathcal{R}_{\widehat{g}}\).

\subsection{Computing the coordinate curvature tensor}
For a metric matrix \(M=(m_{ij})\) in commuting coordinates, write
\(m^{ij}\) for its inverse entries and
\(\Gamma_{ij,k}=g(\nabla_{\partial_i}\partial_j,\partial_k)\).
The connection formula gives
\(\Gamma_{ij,k}=(m_{jk,i}+m_{ik,j}-m_{ij,k})/2\). By the product
rule and metric compatibility,
\[
 g(\nabla_{\partial_i}\nabla_{\partial_j}\partial_l,\partial_k)
   =\partial_i\Gamma_{jl,k}
           -\sum_{a,b}m^{ab}\Gamma_{jl,a}\Gamma_{ik,b}.
\]
Subtracting the same expression with \(i,j\) exchanged then gives
\begin{equation}\label{eq:jets-curv}
 \begin{split}
 \mathcal{R}_M(\partial_i\wedge\partial_j,\partial_k\wedge\partial_l)
  &=\partial_i\Gamma_{jl,k}-\partial_j\Gamma_{il,k}\\
  &\quad+\sum_{a,b}m^{ab}
       \bigl(\Gamma_{il,a}\Gamma_{jk,b}-\Gamma_{jl,a}\Gamma_{ik,b}\bigr).
 \end{split}
\end{equation}
Only the first two metric derivatives enter this formula.
Using \(B_0,G,\widetilde G\) successively yields the three curvature
forms from the charts.

At the center one has \(G=C_t^{-1}\) in the initial orthonormal
frame. For a linear map \(L\) on that frame the full \(120\times120\)
matrix of \(\Lambda^2 L\) has entries
\[
      (\Lambda^2 L)_{ij,kl}=L_{ik}L_{jl}-L_{il}L_{jk},
                \qquad i<j,\quad k<l .
\]
This follows by expanding \(Lu_k\wedge Lu_l\). Hence pullback by
\(\Lambda^2 C_t^{-1}\) is ordinary congruence by the matrix of
two-row minors of \(G\), whereas \(\mathcal{I}_{g_t}\) itself is the matrix
of those minors. This distinction is important in the lower bound.

\subsection{Exact arithmetic at selected parameter values}
The optional verification file uses Python integers and fractions,
with NumPy arrays for indexing and contraction. The extended check
can be run with
\begin{center}
\small\texttt{python check-cayley-coordinates.py -{}-extended}
\end{center}
The pairs \((c,s)=(a/n,b/n)\) come from the ten triples
\[
 \begin{gathered}
 (1,0,1),\ (4,3,5),\ (3,4,5),\ (0,1,1),\ (24,7,25),\\
 (12,5,13),\ (5,12,13),\ (9,40,41),\ (20,21,29),\ (8,15,17).
 \end{gathered}
\]
Each triple satisfies \(a^2+b^2=n^2\). For each, the extended
check uses the four pairs
\[
    (t,\delta)=(1,10^{-7}),\quad (1/3,10^{-8}),\quad
                  (2,10^{-7}),\quad (100,10^{-7}).
\]
The first two test Theorem~\ref{thm:main}, the last two test
\eqref{eq:large-t}. Thus in these tests we use the notation
\[
 \lambda=\delta\min\{t^3,t^{-2}\},\qquad
 \Theta=\min\{t^3,1\}\Theta_1,\qquad
 \kappa_*=\frac{10\lambda}{\max\{1,t\}} .
\]
For \(t\le1\) these are precisely \(\delta t^3,\Theta_t,10\lambda\).
The first and fourth radial triples include the two singular orbits.
No angular coordinate is differentiated at either singular orbit.

The kernel dimensions in Proposition~\ref{prop:nullity} have
a separate rational check. At \(q=3/4\), \(s=\sqrt3/2\)
is irrational, but \(c=1/2\) is rational. Define
\[
 L_c(v+w)=2cB(e,v)+2B(e,w),\qquad
 D_p(x\wedge y)=q[L_c x,L_c y].
\]
The second identity follows from \(A_p^*=sL_c\) in the transported
frame. Thus at each of \(q=0,9/25,3/4,1\) the two matrices
\(B,D_p\) have rational entries. The program stacks the maps into
a single \(72\times120\) matrix and computes its rank on the
\(56\) pure columns, on the \(64\) mixed columns and on all columns.
Clearing a positive denominator in each block of rows preserves
the kernel. For a pivot \(a\ne0\), replacing a lower row whose
pivot-column entry is \(b\) by \(a\) times that row minus \(b\)
times the pivot row is invertible. Dividing a nonzero row by its
integer content is also invertible over \(\mathbb Q\). The counts
of pivots on all columns are \(36,72,51,64\), respectively,
giving the four total nullities by subtraction from \(120\).
The tests in the rotated charts also compare every entry of
\(\mathcal E_p,D_p\) to \eqref{eq:even} and \eqref{eq:joint-blocks}.

There are no floating point approximations in these comparisons.
One can keep a common positive denominator for the entries of each
array. In the frame at the center the inverse of \(C_t\) is
diagonal, and the larger inverse in \eqref{eq:vertical} satisfies
\[
 G_{t,p}^{-1}=tI-t^2 W^{\mathsf T}G W .
\]
Indeed on multiplying by \(t^{-1}I+W^{\mathsf T}W\) one gets
\(I+tW^{\mathsf T}(I-G-tWW^{\mathsf T}G)W=I\), since
\((I+tWW^{\mathsf T})G=I\). These formulas require only rational
operations for the triples above.

In each calculation \eqref{eq:jets-curv} for \(B_0\) agrees with
\(B^*B\). For \(G\) the difference from the pullback of \(S_t\)
is alternating in all four indices. To test alternation, fill in
both orders in each wedge pair using skew-symmetry, and test sign
reversal under each of the three adjacent transpositions. They
generate the permutation group on the four positions. For
\(\widetilde G\) the difference from \(\mathcal{R}_G\) is exactly
\eqref{eq:correction}. The global correction \(\Theta_t\)
from \eqref{eq:global-theta} is alternating and agrees with
\eqref{eq:theta-local} for \(0<q\le1\). In this comparison
one side uses \eqref{eq:global-forms} in coordinates. The other
uses the bracket description of \(\Psi\) in \eqref{eq:UF} and
\eqref{eq:Psi}, and the six choices of the two \(V\)-slots of
\(\Phi\) in \eqref{eq:Phi}. More explicitly, alternating the
pairing
\(\mathcal{R}_0((\Lambda^2\operatorname{pr}_V)\xi,(\Lambda^2\operatorname{pr}_W)\eta)\) after adding
its transpose and applying \(3\mathfrak b\) gives \(\Phi\).
Only the prescribed pairing survives on \(v,v',w,w'\).
The insertion into four slots is computed by insertion into both
bivector arguments in turn. On a single bivector the insertion
map is
\[
 \Lambda^2(I+W_q)-I-\Lambda^2 W_q,\qquad
 x\wedge y\longmapsto W_qx\wedge y+x\wedge W_qy.
\]
The identity follows by expansion. The test also compares the
vectors \(F\beta\) and \(R_0(\beta)e\) before taking their norms.
For \(q>0\) the matrix
\[
        \mathcal{R}_0+\tfrac{t^3}{4}D_p^*D_p+\Theta
              -\tfrac{\min\{t^3,1\}q^2}{1024}\mathcal{I}_{g_0}
\]
is tested for positivity in the initial orthonormal frame.
Here \(D_p^*D_p\) denotes the form \(Q(D_p\cdot,D_p\cdot)\).
The subtracted term is half the lower bound from
Lemma~\ref{lem:analytic-bound} and the proof of \eqref{eq:large-t}.
This leaves a strict inequality even when the estimated bound
is attained.

Finally the \(120\times120\) symmetric matrix
\[
 \mathcal{R}_{\widetilde G}
   +(\Lambda^2 C_t^{-1})^*(S_t+\Theta)-\mathcal{R}_G
                                      -\kappa_*\,\mathcal{I}_{g_t}
\]
has \(120\) positive pivots in all forty cases. To see the test,
separate the first coordinate of a quadratic form as
\(a x^2+2x\,b^{\mathsf T}y+y^{\mathsf T}Cy\).
For \(a>0\) it is
\(a(x+b^{\mathsf T}y/a)^2+y^{\mathsf T}(C-bb^{\mathsf T}/a)y\).
Iterating this identity proves the pivot criterion. The shift
\(\kappa_*\,\mathcal{I}_{g_t}\) in this check is sufficient because
for the metric \(\widehat{g}=e^{-2\lambda f}g_t\) we have
\(e^{2\lambda f(p)}\mathcal{I}_{\widehat{g}}=e^{-2\lambda f(p)}\mathcal{I}_{g_t}\le\mathcal{I}_{g_t}\).
These finite identities check the normalizations independently.
The estimates of Sections~\ref{sec:forms}--\ref{sec:global} apply
to every radial position and every parameter in the theorem. Formula~\eqref{eq:large-t} covers the remaining positive
values of \(t\) with the stated change in \(\lambda\).

\subsection{Checking identities for the full parameter range}\label{ssec:interpolation}

There is an additional way to check the curvature identities, distinct
from testing positivity at individual parameter values. After the
constant metric rescaling used above, the identities are rational
in \(c,s,t,\lambda\). Their degrees are small enough to permit exact
interpolation, entry by entry. This part of the calculation treats
\(\lambda\) as an independent real variable. Set
\[
 a=1+4ts^2(1-s^2),\qquad b=1+ts^2,\qquad \Delta=ab.
\]
For the rest of the appendix \(a,b\) have this meaning. Both are
positive for all \(t\ge0\), including at \(q=0,1\), because
\(s^2\in[0,1]\). In the frame at
the center, \(K=I+tWW^{\mathsf T}\) and the candidate inverse is
\[
       G=\frac1\Delta\operatorname{diag}(\Delta,b I_7,a I_8).
\]
Multiplication by \(K\) tests the inverse identity directly from the
ambient action fields. No entry of \(K\) is obtained by differentiating
this diagonal expression for \(G\). The derivative formulas use the
full cometric in a neighborhood of the center.

Write \(T_t\) for the vertical square in Section~\ref{sec:global} and use
\(G=C_t^{-1}\) as a linear map at the center. For example, the two
matrix identities tested independently in these coordinates are
\begin{align}
 \mathcal{R}_G
  &=(\Lambda^2G)^*\bigl(S_t-3\mathfrak b(T_t)\bigr),
       \label{eq:grid-submersion}\\
 \mathcal{R}_{\widetilde G}-\mathcal{R}_G
  &=G\mathbin{\boxtimes}\left(\lambda\operatorname{Hess}_G f+
        \lambda^2(df\otimes df-\tfrac12|df|_G^2G)\right).
       \label{eq:grid-conformal}
\end{align}
The left sides are obtained from \eqref{eq:jets-curv}. For the first
right side the test constructs \(D_p\) by brackets of \(9\times9\)
matrices and \(\mathcal E_p\) from \(W_{ja,i}\). It then uses
\eqref{eq:vertical} and \eqref{eq:S}. In the implementation the
same pullback of \(\Theta_t\) occurs on each side of the comparison
of \eqref{eq:omega} and \eqref{eq:omega-initial}. Canceling this
term gives exactly \eqref{eq:grid-submersion}. For the second right
side the entries of \(\operatorname{Hess}_G f\) are computed as
\[
       f_{,ij}-\sum_{a,b}\Gamma_{ij,a}K_{ab}f_{,b}.
\]
This follows by subtracting \(df(\nabla_{\partial_i}\partial_j)\)
from \(\partial_i\partial_j f\). Thus the computation uses only the
jets of the chart, the original metric and the action fields as
geometric input.

\begin{lemma}\label{lem:degree}
On \(c^2+s^2=1\), every entry of the differences between the two
sides of \eqref{eq:grid-submersion} and \eqref{eq:grid-conformal},
multiplied by \(\Delta^5\), has a polynomial expression of total
degree at most \(54\) in \(c,s\), degree at most \(14\) in \(t\),
and degree at most \(2\) in \(\lambda\).
\end{lemma}
\begin{proof}
We record bounds without requiring cancellation of common factors.
In the table, a row \((m,d,e)\) means that after multiplication by
\(\Delta^m\) there is a polynomial expression of total degree
at most \(d\) in \(c,s\) and at most \(e\) in \(t\). Multiplication
of entries adds the three bounds. When adding two entries first
raise the lower denominator exponent to the higher one, adding
\(6\) to \(d\) and \(2\) to \(e\) for each extra \(\Delta\), and
then use the larger degrees. The reason is that \(\Delta\) itself
has degrees \(6,2\).
\begin{center}
\begin{tabular}{@{}lrrr@{}}
\toprule
Entries & \(m\)&\(d\)&\(e\)\\
\midrule
\(W,W_{,i},W_{,ij},P_{*,i},P_{*,ij},f_{,i},f_{,ij}\)&0&4&0\\
\(K,K_{,i},K_{,ij}\)&0&8&1\\
\(G\)&1&6&2\\
\(G_{,i},\widetilde G_{,i}\)&2&20&5\\
\(G_{,ij},\widetilde G_{,ij}\)&3&34&8\\
\(\mathcal{R}_G,\mathcal{R}_{\widetilde G}\)&4&48&11\\
\(D_p,\ \mathcal E_p+\tfrac t2D_p\)&0&8&1\\
\(G_{t,p}^{-1}\) on \(\mathfrak{h}\)&1&14&4\\
\(T_t,S_t\)&1&30&6\\
\((\Lambda^2 G)^*S_t,\;(\Lambda^2 G)^*\mathfrak b(T_t)\)&5&54&14\\
\(\operatorname{Hess}_G f\)&2&32&6\\
Right side of \eqref{eq:grid-conformal}&3&38&8\\
\bottomrule
\end{tabular}
\end{center}

Here are the calculations behind the table.
The rotation \(L_r\) is at most quadratic in \(c,s\), so the
chart and its first three derivatives have this bound by
\eqref{eq:jets}. Since \(L_r\) is orthogonal, all their mutual
pairings are independent of \(r\). In particular \(B_{0,ij}\)
is constant in \(c,s\). Inserting one or two fixed ambient action
matrices between the chart derivatives gives degree at most four.
This proves the first row. Products of two action columns give
degree at most eight, with at most one factor \(t\) in the cometric
and its derivatives. The diagonal numerator for \(G\) gives the
third row, and \(KG=I\) can itself be checked with bounds \((1,14,3)\).

For the first derivative in \eqref{eq:inversejet} the product has
two copies of \(G\) and one of \(K_{,i}\), giving \(6+6+8=20\)
and \(2+2+1=5\). For the second the largest degrees come from
three copies of \(G\) and two first derivatives of \(K\), giving
\(18+16=34\) and \(6+2=8\). The extra terms for the conformal
metric are no larger. For example \(f_{,i}f_{,j}G\) has bounds
\((1,14,2)\), which become \((3,26,6)\) at denominator \(\Delta^3\).
The first derivatives of the normalized metric are at most linear
in \(\lambda\), and the second derivatives at most quadratic.
The product of two Christoffel symbols of the first kind and one
inverse metric in \eqref{eq:jets-curv} has bounds
\((4,20+20+8,5+5+1)\). The differentiated symbols have bounds
\((3,34,8)\). Together these prove the curvature row, including
degree at most two in \(\lambda\).

On the Lie algebra side \(D_p\) uses two copies of \(W\),
and \(\mathcal E_p\) uses one first derivative of \(W\). In
\(tI-t^2W^{\mathsf T}GW\) the second term has bounds
\((1,4+6+4,2+2)\). Pairing the two copies of
\(\mathcal E_p+\tfrac t2D_p\) with this inverse adds at most
\(16,2\) to its two degrees. The separate group square in \(S_t\)
has bounds \((0,16,3)\). The alternating projection does not increase
degrees, and restoring the tangent coordinates uses four copies
of \(G\), adding \((4,24,8)\). This proves the two pullback bounds.

The connection term in \(\operatorname{Hess}_G f\) has bounds
\((2,20+8+4,5+1)\). The squared gradient \(df^{\mathsf T}K df\)
has bounds \((0,16,1)\). Thus the two-tensor inside parentheses
in \eqref{eq:grid-conformal} has bounds \((2,32,6)\), and the
outer \(G\) adds \((1,6,2)\). Raising all denominators in the
two target differences to \(\Delta^5\) now gives the asserted
bounds. The largest \(c,s\) degree is \(48+6=54\), also attained
as a bound by the pullback estimate, and the largest \(t\) degree
is \(14\).
\end{proof}

\begin{proposition}\label{prop:grid}
For the two matrix equalities \eqref{eq:grid-submersion} and
\eqref{eq:grid-conformal}, exact agreement at the following
\(109\cdot15\cdot3=4905\) parameter triples implies agreement
everywhere on \(0\le r\le\pi\), \(t>0\), \(\lambda\in\mathbb{R}\).
The triples are given by
\[
 \begin{gathered}
  u=j/108\quad (0\le j\le108),\qquad
  t=i/15\quad (1\le i\le15),\qquad \lambda\in\{-1,0,1\},\\
  c=(1-u^2)/(1+u^2),\qquad s=2u/(1+u^2).
 \end{gathered}
\]
\end{proposition}
\begin{proof}
Here \(i,j\) range over integers. The substitution is the
half-angle identity with \(u=\tan(r/4)\), taking the interval of
\(r\) bijectively to \([0,1]\). After multiplication by \(\Delta^5\)
apply Lemma~\ref{lem:degree} and multiply by \((1+u^2)^{54}\).
Each monomial \(c^m s^n\) with \(m+n\le54\) now contributes
\((1-u^2)^m(2u)^n(1+u^2)^{54-m-n}\), of degree at most \(108\).
The degree bounds in \(t,\lambda\) remain \(14,2\).

At each fixed grid pair \(u,t\), vanishing for the three values of
\(\lambda\) implies vanishing for every \(\lambda\). Indeed every
distinct root of a nonzero polynomial contributes a distinct linear
factor by polynomial division. Now fix any \(\lambda\) and a grid
value of \(u\). Vanishing for the fifteen values of \(t\) implies
vanishing for all \(t\). Finally, with both \(t,\lambda\) arbitrary,
the 109 values of \(u\) imply identical vanishing in \(u\).
All factors used to clear denominators are positive on the domain,
so the two matrix differences vanish there. In particular the
conclusion applies also to \(t>1\). Polynomial vanishing is global
in the variable \(t\), even though all its test values lie in
\((0,1]\).
\end{proof}

To run both the pivot and interpolation checks with the supplied
file, one may use Python 3.12 and NumPy 2.3 with the command
\begin{center}
\small\texttt{python check-cayley-coordinates.py -{}-extended -{}-identities -{}-workers 4}
\end{center}
The calculation gives equality of all matrix entries at all
\(4905\) nodes. The value \(\lambda=0\) reuses the curvature of \(G\), since
\(\widetilde G=G\) identically in that case. The values \(\pm1\)
serve only to recover the coefficients of the normalized curvature.
They impose no change on the interval \(0<\delta\le10^{-7}\) in
Theorem~\ref{thm:main}. Interpolation here applies to equalities.
The strict inequalities on the whole bivector space follow from
the completed squares and Hessian bounds in the body of the paper.

\clearpage
\section{The compact group facts used for descent}\label{sec:automorphisms}

This appendix verifies the two Lie group assertions used in
Section~\ref{sec:covers}. We give the root computations to specify
precisely which automorphisms may occur. General background on
compact groups, weights and roots can be found in \cite{Hall}.
Here the term \emph{root} means a nonzero adjoint weight, with the
common factor \(\mathrm i\) suppressed as in Appendix~\ref{sec:lie}.

\subsection{Conjugation into a fixed abelian subalgebra}
\begin{lemma}\label{lem:torus}
Every element of \(F_4\) is conjugate into the subgroup
\(H=\operatorname{Spin}(9)\) of Section~\ref{sec:spin}. More precisely each is
conjugate into \(\exp(\mathfrak t)\) for the four-plane
\(\mathfrak t\subset\mathfrak{h}_0\) of Appendix~\ref{sec:lie}.
\end{lemma}
\begin{proof}
The following argument works for any compact connected group
\(K\) with a positive invariant inner product on its Lie algebra
\(\mathfrak k\). Suppose \(\mathfrak t\) is an abelian subalgebra
equal to its own centralizer. The maps \(\operatorname{ad}_H\), \(H\in\mathfrak t\),
are commuting skew-adjoint maps, simultaneously diagonalizable
over \(\mathbb C\). The zero weight space is \(\mathfrak t_{\mathbb C}\).
Choose \(H_0\in\mathfrak t\) off the finitely many root hyperplanes,
so that its centralizer is precisely \(\mathfrak t\).
Such elements are called regular here. For \(X\in\mathfrak k\)
maximize \(\langle \operatorname{Ad}_k X,H_0\rangle\) over \(K\). At a maximum the
derivatives in the directions \(\exp(sZ)k\) give
\[
       0=\langle [Z,\operatorname{Ad}_k X],H_0\rangle
          =\langle Z,[\operatorname{Ad}_k X,H_0]\rangle\qquad(Z\in\mathfrak k).
\]
Thus \(\operatorname{Ad}_k X\in\mathfrak t\). Every group element is an
exponential, since it can be joined to the identity by a minimizing
geodesic of the bi-invariant metric on the compact connected group.
The geodesics from the identity are precisely the one-parameter
subgroups by the connection calculation in Section~\ref{sec:cheeger}
and uniqueness of the geodesic equation. Exponentiating the
conjugacy just proved gives the result. Appendix~\ref{sec:lie}
checks connectedness, compactness and the centralizer assertion
for \(F_4\), and here \(\exp(\mathfrak t)\subset H\).
\end{proof}

\subsection{The automorphisms}
\begin{lemma}\label{lem:auto}
For \(K\) equal to \(\mathrm{Sp}(m)\), \(\operatorname{Spin}(7)\), \(\operatorname{Spin}(9)\),
\(G_2\) or \(F_4\), every real Lie algebra automorphism is the
differential of an inner automorphism of \(K\). For
\(K=\mathrm{SU}(m)\) an inner automorphism or its composition
with entrywise complex conjugation suffices.
\end{lemma}
\begin{proof}
All groups here are compact and connected with simple algebra
in the dimensions used. The inner product from the negative
Killing form is positive definite. Indeed with respect to an
invariant inner product the \(\operatorname{ad}_X\) are skew, and
\(-\operatorname{tr}(\operatorname{ad}_X^2)=0\) would force \(\operatorname{ad}_X=0\), hence \(X=0\)
since the algebra is centerless. All automorphisms preserve
this inner product.

Consider a maximal abelian subalgebra \(\mathfrak t\) in the
standard model of each algebra. Its centralizer equals itself,
since any additional commuting vector would enlarge it.
If \(\varphi\) is an automorphism, apply the maximization argument
in Lemma~\ref{lem:torus} to \(\varphi(H_0)\) for regular \(H_0\).
After an inner automorphism its image lies in \(\mathfrak t\).
The centralizer of the image has dimension \(\dim\mathfrak t\)
and contains \(\mathfrak t\), hence equals \(\mathfrak t\).
Since automorphisms carry centralizers to centralizers, we can
assume \(\varphi(\mathfrak t)=\mathfrak t\). The action on its
dual is orthogonal and permutes the roots.

We describe the roots and a choice of simple roots, meaning a
basis in which the coefficients of every root are all nonnegative
or all nonpositive. The former roots are positive.
Each complex root space here has dimension one.
\begin{itemize}[leftmargin=1.5em]
\item For \(\mathfrak{su}(m)\) use diagonal entries
\(\mathrm i h_j\) with \(\sum h_j=0\) and coordinate functionals
\(\varepsilon_j(h)=h_j\). Off-diagonal matrix units of the
complexification have weights \(\varepsilon_i-\varepsilon_j\),
\(i\ne j\). The consecutive differences
\(\varepsilon_i-\varepsilon_{i+1}\) form simple roots, since
all differences telescope.
\item For \(\mathfrak{so}(2m+1)\) the rotation-plane computation
of Appendix~\ref{sec:lie} gives the roots
\(\pm\varepsilon_i\pm\varepsilon_j\) for \(i<j\) and
\(\pm\varepsilon_i\). Indeed these are exactly the nonzero
sums of two different weights from \(0,\pm\varepsilon_j\) in
the exterior square. Simple roots are the consecutive differences
and \(\varepsilon_m\).
\item For \(\mathfrak{sp}(m)\) use diagonal imaginary quaternionic
entries \(\mathrm i h_j\). On an off-diagonal quaternion
\(z+w\mathrm j\) with \(z,w\in\mathbb C\), the commutator with
the diagonal acts on \(z,w\) by
\(\mathrm i(h_i-h_j),\mathrm i(h_i+h_j)\), respectively,
since \(\mathrm j\mathrm i=-\mathrm i\mathrm j\). On a diagonal
purely imaginary entry the \(\mathrm i\)-axis is fixed and the
other two directions rotate with speed \(2h_i\). The roots are
\(\pm\varepsilon_i\pm\varepsilon_j\) for \(i<j\) and
\(\pm2\varepsilon_i\). Simple roots are the consecutive
differences and \(2\varepsilon_m\). In these two lists use
\(\varepsilon_i+\varepsilon_j=(\varepsilon_i-\varepsilon_m)
 +(\varepsilon_j-\varepsilon_m)+2\varepsilon_m\)
to see the nonnegative expansions.
\item For \(\mathfrak f_4\) use Appendix~\ref{sec:lie}.
The four simple roots may be taken as
\[
 \varepsilon_2-\varepsilon_3,\qquad
 \varepsilon_3-\varepsilon_4,\qquad
 \varepsilon_4,\qquad
 (\varepsilon_1-\varepsilon_2-\varepsilon_3-\varepsilon_4)/2 .
\]
The last three coordinate vectors \(\varepsilon_2,\varepsilon_3,
\varepsilon_4\) are nonnegative sums of the first three roots.
Writing \(\alpha_4\) for the last simple root gives
\(\varepsilon_1=\varepsilon_2+\varepsilon_3+\varepsilon_4+2\alpha_4\).
This gives nonnegative expansions of the half-sums with positive
first sign, and of \(\varepsilon_i\pm\varepsilon_j\) for \(i<j\).
The coordinate inner products are the ordinary ones up to scale
by \eqref{eq:Qext}.
\item For \(G_2\) we use the defining root data for this type
\cite{Hall}. The simple roots \(\alpha,\beta\) have squared
lengths in the ratio \(1:3\) and angle \(150^\circ\). The positive
roots are
\(\alpha,\beta,\alpha+\beta,2\alpha+\beta,3\alpha+\beta,
3\alpha+2\beta\), with one complex dimension each.
\end{itemize}

For each root \(\alpha\) let \(\alpha^\sharp\in\mathfrak t\)
be its dual vector. Every reflection in a root hyperplane is
realized by an inner automorphism. To verify this choose an
orthonormal basis \(X,Y\) of the real root plane such that
\([H,X]=\alpha(H)Y\), \([H,Y]=-\alpha(H)X\). It is obtained
from real and imaginary parts of a complex root vector, since the
commuting operators are real skew-adjoint. Jacobi shows that
\([X,Y]\) commutes with \(\mathfrak t\), and invariance gives
\(\langle [X,Y],H\rangle=\langle X,[Y,H]\rangle=\alpha(H)\).
Hence \([X,Y]=\alpha^\sharp\). The map \(\operatorname{ad}_X\) fixes
\(\ker\alpha\subset\mathfrak t\) infinitesimally and rotates
the plane of \(Y,\alpha^\sharp/|\alpha|\) with speed \(|\alpha|\).
Exponentiating for time \(\pi/|\alpha|\) therefore gives the
reflection on \(\mathfrak t\).

The connected components of the complement of all root
hyperplanes are the open chambers. Reflections in the hyperplanes
act transitively on the chambers. Indeed a segment between interior
points, with an arbitrarily small perturbation of its endpoints
if necessary, avoids simultaneous crossings of two distinct walls.
This is possible because there are only finitely many intersections
of codimension at least two. At each crossing the reflection
interchanges the two consecutive chambers, as seen in a small
ball meeting only that wall. The reflection preserves the entire
arrangement because it is already realized by a Lie automorphism.
Composing with such reflections we may assume that our automorphism
preserves the chamber defined by positivity of all simple roots.
That region is a chamber because all other positive roots are
nonnegative combinations. Its walls are exactly the simple-root
walls, by independence of the simple roots. The automorphism
permutes their inward normals preserving lengths and inner products.
Each ray has just one root in the indicated direction, as is seen
in the lists above.

For the orthogonal, symplectic and \(F_4\) lists, the graph joining
simple roots with nonzero mutual inner product is a chain. Its
ends have different lengths, so it has no nonidentity permutation
preserving the lengths. For \(G_2\) the two lengths are different
as well. In the classical lists the coordinate inner products used
here follow from the trace metric on the defining matrices, a
multiple of the invariant metric by simplicity. In type \(A\)
the only possible nonidentity permutation is reversal of the
chain of consecutive differences. Entrywise complex conjugation
negates all diagonal coordinates. Composing it with reversal of
their order therefore realizes this chain reversal. The permutation
matrix can be multiplied by a scalar of modulus one to have
determinant one without changing its conjugation action.
We have reduced to an automorphism fixing \(\mathfrak t\) pointwise.

On each one-dimensional complex root space such an automorphism
is multiplication by a complex number of modulus one, by preservation
of the Hermitian extension of the inner product. The conjugate
space has the conjugate multiplier. Specify real arguments of the
multipliers on the simple roots. There is \(H\in\mathfrak t\)
taking those prescribed values under the simple roots, since
they are a basis of the dual. Composing with
\(\operatorname{Ad}_{\exp(-H)}\) makes all simple and negative simple root
spaces pointwise fixed.

Finally we verify that all root spaces are then fixed. For a
positive nonsimple root \(\beta\), some simple root \(\alpha\)
has \(\langle \alpha,\beta\rangle>0\), by pairing the nonnegative expansion
of \(\beta\) with \(\beta\). Let \(E=(X-\mathrm iY)/\sqrt2\)
in the \(\alpha\)-space, with \(X,Y\) as above. We have
\([E,\bar E]=\mathrm i\alpha^\sharp\), and
\((\operatorname{ad}_E)^*=-\operatorname{ad}_{\bar E}\) in the Hermitian metric, by
skew-adjointness on the real algebra. For \(Z\) of weight \(\beta\),
\[
  |[E,Z]|^2-|[\bar E,Z]|^2
    =\langle [\operatorname{ad}_E,\operatorname{ad}_{\bar E}]Z,Z\rangle
    =-\langle \alpha,\beta\rangle|Z|^2 .
\]
In the middle expression the pairing is Hermitian, and
\(\operatorname{ad}_{\mathrm i\alpha^\sharp}\) acts on \(Z\) by
\(-\beta(\alpha^\sharp)\). Hence \([\bar E,Z]\ne0\) for \(Z\ne0\).
Its weight is \(\beta-\alpha\) by Jacobi. That root is positive
because a nonsimple positive root in these reduced lists has
a positive coefficient at some other simple root. It takes a
smaller value than \(\beta\) at any point of the chosen chamber.
Induct on those values, a finite set. The automorphism fixes
\([\bar E,Z]\) and \(\bar E\), so its multiplier on \(Z\) is
one. Complex conjugation gives the negative root spaces as well.
This proves the assertion after undoing the inner automorphisms
and the possible entrywise conjugation. Conjugation sends inner
automorphisms to inner automorphisms under composition on both
sides by it, so one such outer factor suffices.
\end{proof}

\clearpage
\section{Direct bracket estimates for the remaining homogeneous metrics}
\label{sec:estimates}

This appendix proves the metric assertions about the Berger spaces,
Aloff--Wallach spaces and the two smaller Wallach flags needed
in Section~\ref{sec:covers}. Their homogeneous strong positivity is due
to Bettiol and Mendes \cite{BM,Flag}, with earlier cases discussed
in \cite[Remark~5.3]{BM}. Our purpose is to give calculations for
the particular metrics whose symmetries are used in the descent.
In particular we need no metric classification beyond the list of
transitive actions.

\subsection{An elementary form of the homogeneous submersion argument}
Suppose \(L\subset J\subset K\) are compact groups with an invariant
inner product \(Q\) on \(\mathfrak k\). Use the orthogonal splitting
\[
 \mathfrak k=\mathfrak m\oplus\mathfrak p\oplus\mathfrak l,\qquad
 \mathfrak j=\mathfrak p\oplus\mathfrak l .
\]
The normal metric on \(K/J\) is induced by \(Q|_{\mathfrak m}\).
Assume \([\mathfrak m,\mathfrak m]\subset\mathfrak j\).
Also \([\mathfrak j,\mathfrak m]\subset\mathfrak m\), since the
adjoint action of \(J\) preserves \(\mathfrak j\) and \(Q\).
Let \(B_1,B_2,T\) be the bracket on \(\Lambda^2\mathfrak m\),
\(\Lambda^2\mathfrak p\), and \(\mathfrak m\wedge\mathfrak p\),
respectively. Identify \(\mathfrak m\wedge\mathfrak p\) with
\(\mathfrak m\otimes\mathfrak p\) by \(x\wedge U\mapsto x\otimes U\).

\begin{lemma}\label{lem:fibration}
The metric \(Q|_{\mathfrak m}+\tfrac12 Q|_{\mathfrak p}\) on
\(K/L\) has strongly positive curvature if
\begin{enumerate}[label=\textup{(\alph*)},leftmargin=2em]
 \item the normal metric on \(K/J\) has strongly positive curvature,
 \item \(B_2\) is injective, and
 \item there is a positive definite quadratic form \(A\) on
 \(\mathfrak m\otimes\mathfrak p\) with
 \(A[x\otimes U]=|[x,U]|_Q^2\) for all \(x,U\).
\end{enumerate}
\end{lemma}
\begin{proof}
First the curvature form on \(K/J\) equals the bracket pairing
\(Q(B_1\cdot,B_1\cdot)\). For the submersion \(K\to K/J\),
the left invariant extensions of \(x,y\in\mathfrak m\) are horizontal.
The vertical bracket is \([x,y]\) since the pair is symmetric.
The vertical projection of the bracket is tensorial on horizontal
fields, as proved before \eqref{eq:ON}, so one may use these
extensions even if they do not project to fields on the base.
The group and submersion squares sum to
\((1/4+3/4)|[x,y]|^2\). The bracket pairing satisfies Bianchi by
invariance of \(Q\) and Jacobi, as in Section~\ref{sec:bundle}.
Hence Lemma~\ref{lem:four} proves equality on all bivectors.
Choose a four-form \(\eta\) on \(\mathfrak m\) making this pairing
positive definite and extend it by horizontal projection.

For \(\alpha,\beta,\gamma\) in the respective domains of
\(B_1,B_2,T\), the submersion
\((K,Q)\times(J,Q)\to K/L,\ (k,j)\mapsto kj^{-1}L\)
has the same horizontal lift \((x+U/2,-U/2)\) as in
Section~\ref{sec:bundle}. The proof there uses only the orthogonal
splitting and the group actions. A representative of the new
curvature form is the sum of a nonnegative submersion square and
\[
 P[\alpha+\beta+\gamma]
   =\tfrac14|B_1\alpha+\tfrac14 B_2\beta+\tfrac12 T\gamma|^2
                                     +\tfrac1{64}|B_2\beta|^2 .
\]
Its displayed part \(P\) has kernel
\(\ker B_1\oplus\{0\}\oplus\ker T\). Indeed the last square and
injectivity force \(\beta=0\), and then \(B_1\alpha\in\mathfrak j\)
and \(T\gamma\in\mathfrak m\) are orthogonal.

By polarization let \(D=A-Q(T\cdot,T\cdot)\) be a bilinear form.
It satisfies \(D(x\otimes U,x\otimes U)=0\), so
\(D(x\otimes U,y\otimes U)=D(x\otimes U,x\otimes V)=0\)
by varying one factor at a time. Polarizing these identities
shows that \(D(x\otimes U,y\otimes V)\) changes sign under
\(x\leftrightarrow y\) or \(U\leftrightarrow V\). It therefore
defines a four-form \(\Xi\) of bidegree \((2,2)\) by
\(\Xi(x,U,y,V)=D(x\otimes U,y\otimes V)\), extended by
alternation. On \(\ker P\), the only contribution of \(\Xi\)
is its mixed square, since \(\beta=0\). Hence
\[
          (\eta+\Xi)[\alpha+\gamma]=\eta[\alpha]+A[\gamma]
                         \qquad(\alpha+\gamma\in\ker P).
\]
The first term is positive on nonzero \(\alpha\in\ker B_1\)
by the base estimate. The second is positive on nonzero \(\gamma\)
by hypothesis. Lemma~\ref{lem:kernel} applies to \(P\) and
\(\eta+\Xi\). Restoring the nonnegative square, using transitivity
and patching the pointwise four-forms proves the assertion.
\end{proof}

\subsection{The four matrix fibrations}\label{ssec:matrixchains}
Take \(Q(X,Y)=-\operatorname{Re}\operatorname{tr}(XY)\) in the defining matrices
over \(\mathbb C\) or \(\mathbb H\). The real trace is cyclic, as
follows by expanding the entries and using cyclicity of quaternionic
real parts from Section~\ref{sec:model}. Thus \(Q\) is invariant, and on
skew-Hermitian matrices \(Q(X,X)=\sum_{ij}|X_{ij}|^2\).
The following are the chains with the block inclusions of
Section~\ref{sec:covers}.
\begin{center}
\begin{tabular}{@{}llll@{}}
\toprule
\(K/L\)&\(K\)&\(J\)&\(L\)\\
\midrule
\(W^6\)&\(\mathrm{SU}(3)\)&\(\mathrm U(2)\)&diagonal torus\\
\(W^7_{p,q}\)&\(\mathrm{SU}(3)\)&\(\mathrm U(2)\)&circle of weights \(p,q,-p-q\)\\
\(W^{12}\)&\(\mathrm{Sp}(3)\)&\(\mathrm{Sp}(2)\mathrm{Sp}(1)\)&\(\mathrm{Sp}(1)^3\)\\
\(B^{13}\)&\(\mathrm{SU}(5)\)&\(\mathrm U(4)\)&\(\mathrm{Sp}(2)\cdot S^1\)\\
\bottomrule
\end{tabular}
\end{center}
The two blocks of \(J\) have sizes \(n,1\) with \(n=2\) or
\(4\). The space \(\mathfrak m\) consists of matrices
\[
       X_z=\begin{pmatrix}0&z\\-z^\dagger&0\end{pmatrix},
              \qquad |X_z|_Q^2=2|z|^2 .
\]
The bracket of two such matrices is block diagonal. The quotient
\(K/J\) is the projective space of lines through the last coordinate
under the transitive group, namely \(\mathbb C\mathrm P^2\),
\(\mathbb H\mathrm P^2\) or \(\mathbb C\mathrm P^4\).
Its normal metric is a multiple of the Hopf metric by the isotropy
argument in Section~\ref{sec:covers}. This proves hypothesis (a).
For a block diagonal \(U=\operatorname{diag}(A,d)\), direct multiplication gives
\[
                [U,X_z]=X_{Az-zd}.
\]
We verify (b) and (c) separately.

\emph{The flags \(W^6,W^{12}\).}
Here \(d=0\) and \(\mathfrak p\) consists of the off-diagonal
\(2\times2\) blocks
\(A_w=\left(\begin{smallmatrix}0&w\\-\bar w&0\end{smallmatrix}\right)\)
over the respective field. Then \(|A_w z|^2=|w|^2|z|^2\), giving
the positive form \(2|z|^2|w|^2\) with its ordinary tensor product
extension. For (b) compute
\[
 [A_u,A_v]=\operatorname{diag}(-u\bar v+v\bar u,-\bar u v+\bar v u).
\]
For the complex case \(u=1,v=\mathrm i\) gives the nonzero pair
\((2\mathrm i,-2\mathrm i)\) on a one-dimensional domain.
For quaternions the pairs \(1,\mathrm i\) and
\(\mathrm j,\mathrm k\) give \((2\mathrm i,-2\mathrm i)\) and
\((2\mathrm i,2\mathrm i)\), respectively. Cyclically permuting
\(\mathrm i,\mathrm j,\mathrm k\) gives the other four basis
images, so all six are independent.

\emph{The Aloff--Wallach spaces.}
Write \(p\ge q\ge1\) as in Section~\ref{sec:covers}. A vertical
matrix is \(U=\operatorname{diag}(A,-\operatorname{tr} A)\) with
\[
    A=\begin{pmatrix}\mathrm i(p+2q)u&w\\
                 -\bar w&-\mathrm i(2p+q)u\end{pmatrix},
                   \qquad u\in\mathbb{R},\quad w\in\mathbb C .
\]
In fact for diagonal entries \(\mathrm i a,\mathrm i b\)
orthogonality to the circle generator is
\((2p+q)a+(p+2q)b=0\), giving the parametrization.
The projection \(A\mapsto A-\operatorname{tr}(A)I/2\) is an isomorphism of this
three-dimensional space onto \(\mathfrak{su}(2)\). Its kernel
would require \(w=0\) and \((3p+3q)u=0\). The bracket of two such upper blocks is the bracket of their
traceless parts, since scalar matrices commute. Thus the vertical
bracket, followed by projection to this traceless block, agrees
with the exterior square of that isomorphism followed by the
\(\mathfrak{su}(2)\) bracket. The bracket
on \(\Lambda^2\mathfrak{su}(2)\) is an isomorphism, as is seen
from the quaternion commutators
\([\mathrm i,\mathrm j]=2\mathrm k\) and their cyclic permutations.
Thus \(B_2\) is injective.

For (c) the two entries of \(Az+(\operatorname{tr} A)z\) are
\[
        3\mathrm i q u z_1+wz_2,\qquad
                        -\bar w z_1-3\mathrm i p u z_2 .
\]
The squared norm of this pair has a positive definite extension
to the whole real tensor product. To exhibit it, use the linear
coordinates \(a_i=uz_i,\ b_i=(\operatorname{Re}w)z_i,\
c_i=(\operatorname{Im}w)z_i\), \(i=1,2\), first written on
simple tensors and then extended linearly. They are six independent
complex coordinates on a real space of dimension twelve, by the
basis of the \(u,\operatorname{Re}w,\operatorname{Im}w\) variables.
Equivalently use \(a_i\) and \(v_i^\pm=b_i\pm\mathrm i c_i\),
which equal \(wz_i,\bar w z_i\) for the respective signs on simple
tensors. Put \(r=(p-q)/p\), \(\mu=(1+r^2)/2\), so
\(0\le r<1\) and \(r^2<\mu<1\). The quadratic form
\[
 \begin{aligned}
 D_0={}&9q^2|a_1|^2+9p^2|a_2|^2
      +\mu|v_1^-|^2+(1-\mu)|v_1^+|^2
      +\tfrac12(|v_2^+|^2+|v_2^-|^2)\\
    &\quad+6(q-p)\operatorname{Re}(\mathrm i v_1^-\bar a_2)
 \end{aligned}
\]
has the required values. On simple tensors the two weighted pairs
of squared norms give \(|w|^2(|z_1|^2+|z_2|^2)\), and the two cross terms are
\[
  6q\operatorname{Re}(\mathrm i u z_1\bar w\bar z_2)
      +6p\operatorname{Re}(-\mathrm i u\bar w z_1\bar z_2)
   =6(q-p)\operatorname{Re}(\mathrm i v_1^-\bar a_2).
\]
Indeed in the first squared modulus we take the first summand
times the conjugate of the second, and in the second squared
modulus we do the same after removing its common minus sign.
The terms involving \(a_2,v_1^-\) combine to
\[
       |3p a_2-\mathrm i r v_1^-|^2+(\mu-r^2)|v_1^-|^2 .
\]
This proves positivity, since all remaining coefficients are
positive. The form for (c) is \(2D_0\), with the factor two from
the norm of \(X_z\).

\emph{The Berger space \(B^{13}\).}
Identify \(\mathbb C^4\) with \(\mathbb H^2\) using right
multiplication by \(\mathrm i\) as its complex structure \(I\).
Right multiplication by \(\mathrm j\) is an antiunitary operator
\(J_0\) with square \(-1\). Its conjugation on \(\mathfrak{su}(4)\)
is an orthogonal involution. Its fixed skew-Hermitian maps are
exactly the quaternionic-linear skew-Hermitian maps, the algebra
\(\mathfrak{sp}(2)\). A complex-linear skew-Hermitian map \(A\) in
the other eigenspace has the form \(A=I H\) with \(H=-I A\)
Hermitian and commuting with \(J_0\), since both \(I\) and the
given map anticommute with \(J_0\). The trace condition says
that \(H\) has trace zero, since the complex trace of a quaternionic
Hermitian matrix is twice its real diagonal sum. Conversely all
these maps belong to the negative eigenspace. The remaining central
line of \(\mathfrak u(4)\) belongs to the stabilizer algebra, so
the vertical space consists of \(U=\operatorname{diag}(IH,0)\) with
\[
            H=H(a,w)=\begin{pmatrix}a&w\\\bar w&-a\end{pmatrix},
              \qquad a\in\mathbb{R},\quad w\in\mathbb H .
\]
Indeed the traceless first block is orthogonal to the central
line in the full block metric. Now \(H^2=(a^2+|w|^2)I_2\).
Thus (c) holds by extending \(2(a^2+|w|^2)|z|^2\) as a tensor
product inner product in the given coordinates.

For (b) take the five \(H_i\) from an orthonormal basis of the
\((a,w)\) coordinates. Polarization gives
\(H_iH_j+H_jH_i=2\delta_{ij}I_2\). The ten commutators of their
\(I H_i\) are \(-2H_iH_j\), \(i<j\). These are independent by
the trace argument of Lemma~\ref{lem:traces}. Indeed the product
of distinct ordered pairs reduces up to sign to a monomial of
nonempty even degree two or four, and conjugation by one of its
factors negates it. Its trace is zero, whereas each \(H_i H_j\)
is unitary. This completes all four verifications of
Lemma~\ref{lem:fibration}.

\clearpage
\subsection{The seven-dimensional Berger space}\label{ssec:berger-models}

\noindent\textbf{Identifying the two presentations.}
We justify the passage from the \(\mathrm{Sp}(2)\) row of Table~A
in \cite{WZ} to the orthogonal matrices used below. The classification
specifies a maximal connected three-dimensional subgroup
\(L=\mathrm{Sp}(1)_{\max}\) containing the central kernel
\(\{I,-I\}\). We show that the resulting pair in the effective
action is \(\operatorname{SO}(5)\) with the conjugation action of \(\operatorname{SO}(3)\)
on real symmetric traceless \(3\times3\) matrices.

First let \(\mathrm{Sp}(2)\) act on the five-dimensional real
space of matrices \(H(a,w)\) above by \(H\mapsto UHU^\dagger\).
It preserves Hermitian symmetry and the real trace by cyclicity.
The square of the conjugate is \((a^2+|w|^2)I_2\), so the
action is orthogonal. The group \(\mathrm{Sp}(2)\) is connected.
Indeed a first column runs through the connected unit sphere in
\(\mathbb{H}^2\), and the unit choices for its orthogonal complement form
a connected \(S^3\). Near a given first column one can project a
fixed complementary vector onto the new complement and normalize.
This gives a local trivialization, so a path of first columns lifts
by using successive trivializations on finitely many subintervals.
The remaining two choices at the endpoint can be joined in the
fibre. Hence the determinant of the action is one.

Commutation with \(H(1,0)\) forces a kernel element to be diagonal,
say \(\operatorname{diag}(u,v)\). Commutation with all \(H(0,w)\) then says
\(uw=wv\) for every quaternion \(w\). Setting \(w=1\) gives
\(u=v\), and commuting with \(\mathrm i,\mathrm j\) makes this
unit quaternion real. The kernel is exactly \(\{I,-I\}\).
The differential is injective, since a vector in its kernel
exponentiates to a path in this finite group. The two Lie algebras
have dimension ten. On the quaternionic side there are two purely
imaginary diagonal entries and one free quaternion, giving
\(3+3+4=10\). The image in \(\operatorname{SO}(5)\) is open by the inverse
function theorem and is therefore the whole connected group,
since its other cosets would also be open. This proves the double
covering assertion.

The subgroup \(L\) maps onto a copy of \(\operatorname{SO}(3)\) since
\(\mathrm{Sp}(1)/\{1,-1\}=\operatorname{SO}(3)\). For the last identification,
unit quaternions act by conjugation on the imaginary quaternions.
The kernel consists of the real units, and the same dimension
argument gives surjectivity. The resulting action on \(\mathbb{R}^5\)
is irreducible. Otherwise it preserves a subspace of dimension
\(d=1\) or \(2\) and its orthogonal complement. By connectedness
the image lies in \(\operatorname{SO}(d)\times\operatorname{SO}(5-d)\) of dimension \(6\)
or \(4\). The identity component of the inverse image of that
proper subgroup contains \(L\), with strictly larger dimension.
This contradicts maximality.

For clarity, the equivalence of the two five-dimensional
representations can be verified as follows. In \(\mathfrak{so}(3)\) choose
unit-speed coordinate rotations \(X,Y,Z\) with
\([X,Y]=Z,\ [Y,Z]=X,\ [Z,X]=Y\), and use the same symbols for
their images in an orthogonal representation. On its complexification
use the Hermitian inner product and set
\[
             H_0=-\mathrm i Z,\qquad D=X-\mathrm iY.
\]
Here \(H_0\) is self-adjoint with integral eigenvalues, since
\(\exp(2\pi Z)=I\). Skew-adjointness gives \(D^*=-X-\mathrm iY\).
Substitution of the three commutators gives
\[
 [H_0,D]=D,\qquad [H_0,D^*]=-D^*,\qquad [D,D^*]=2H_0 .
\]
Choose a unit eigenvector \(v_0\) of largest eigenvalue \(l\).
Then \(Dv_0=0\), since \(D\) raises the eigenvalue by one.
Let \(v_j=(D^*)^jv_0\). The commutators give
\[
 H_0v_j=(l-j)v_j,\qquad
 Dv_j=j(2l-j+1)v_{j-1},\qquad
 |v_j|^2=j(2l-j+1)|v_{j-1}|^2\quad(j\ge1).
\]
Indeed \(Dv_j=D^*Dv_{j-1}+2H_0v_{j-1}\), so the coefficient
increases by \(2(l-j+1)\) from the preceding one, starting at zero.
Taking the pairing with \(v_{j-1}\) gives the norm relation.
The first step implies \(l\ge0\). The coefficients stay positive
up to \(j=2l\) and vanish at \(2l+1\). The nonzero vectors belong
to distinct eigenspaces and span an invariant subspace of dimension
\(2l+1\). Its orthogonal complement is invariant under \(X,Y,Z\)
by skew-adjointness, so the same procedure decomposes the full
space into such subspaces. The displayed relations in unit
normalization determine the three matrices on each subspace,
since \(X,Y,Z\) are linear combinations of \(D,D^*,H_0\).

Neither of the representations in question has a nonzero invariant
vector. This follows from irreducibility for the first. For the
second, a real symmetric matrix commuting with every rotation has
each eigenspace invariant, hence is scalar by transitivity on the
unit sphere. Trace zero forces it to vanish. A complex invariant
would give a real one by taking a nonzero real or imaginary part.
Thus neither decomposition has a summand with \(l=0\). Since
five is not the sum of two or more odd integers at least three,
both consist of a single summand with \(l=2\). The normalized bases
give a complex intertwiner of the Lie algebra actions and hence of
the group actions, because rotations generate the group. A nonzero
real or imaginary part of that matrix in real bases is a real
intertwiner \(T\). It is invertible by irreducibility of the source.
The eigenspaces of \(T^*T\) are invariant, so \(T^*T\) is a positive
scalar. Rescale \(T\) and, if necessary, negate it to obtain an
orientation-preserving isometry. This identifies the two subgroups
up to conjugation in \(\operatorname{SO}(5)\).

Finally the double cover induces a diffeomorphism of the quotients.
It is surjective, the kernel is contained in \(L\), and the
differential on each quotient tangent space is an isomorphism.
The invariant trace inner products on these simple Lie algebras
correspond up to a positive multiple by the eigenspace argument
of Section~\ref{sec:covers}. Their normal homogeneous metrics thus
differ only by scale.

\medskip
\noindent\textbf{The bracket calculation.}
We now work with \(B^7=\operatorname{SO}(5)/\operatorname{SO}(3)\) in the orthogonal
presentation of \cite[\S5.4]{BM}, using
\(Q(A,B)=-\operatorname{tr}(AB)/2\) on \(\mathfrak{so}(5)\). Denote the orthogonal complement of this
\(\mathfrak{so}(3)\) by \(\mathfrak m\). We show directly that
\begin{equation}\label{eq:berger7}
               |\operatorname{pr}_{\mathfrak m}[x,y]|^2
                          =\tfrac15|x\wedge y|^2
                       \qquad (x,y\in\mathfrak m).
\end{equation}
The submersion \(\operatorname{SO}(5)\to B^7\) with the normal metric has
curvature numerator \(|[x,y]|^2/4+
3|\operatorname{pr}_{\mathfrak{so}(3)}[x,y]|^2/4\) by the horizontal bracket argument
of Lemma~\ref{lem:fibration}, now retaining both components.
Consequently \eqref{eq:berger7} gives the positive representative
\[
                 \tfrac1{20}|\xi|^2+
                     |\operatorname{pr}_{\mathfrak{so}(3)}[\cdot,\cdot]\,\xi|^2
                        \qquad(\xi\in\Lambda^2\mathfrak m)
\]
by Lemma~\ref{lem:four}. Left translations and patching give strong
positivity. It remains to check the identity.

Equip the five-dimensional real space with inner product
\(\operatorname{tr}(AB)/2\). Use the orthogonal basis
\[
 b_1=\operatorname{diag}(1,-1,0),\quad b_2=\operatorname{diag}(1,1,-2),\quad
 b_3=S_{12},\quad b_4=S_{13},\quad b_5=S_{23},
\]
where \(S_{ij}\) has ones in positions \(ij,ji\) only.
The squared norms \(d_i\) are \(1,3,1,1,1\). Let
\(K_{ij}=\kappa(b_i\wedge b_j)\) using \eqref{eq:kappa}.
It maps \(b_i\) to \(d_i b_j\), \(b_j\) to \(-d_j b_i\), and
annihilates the other basis vectors. Thus its squared \(Q\)-norm
is \(d_i d_j\), and distinct increasing pairs give orthogonal
matrices.

The infinitesimal conjugation by
\(R_{ij}=e_j e_i^{\mathsf T}-e_i e_j^{\mathsf T}\) on the
traceless symmetric matrices is \(A\mapsto R_{ij}A-A R_{ij}\).
For \(12,13,23\), respectively, the three matrices on the five
coordinates are
\[
              2K_{13}+K_{45},\quad
              K_{14}+K_{24}+K_{35},\quad
              -K_{15}+K_{25}+K_{34}.
\]
For example on a diagonal \(\operatorname{diag}(a_1,a_2,a_3)\) the commutator
is \((a_i-a_j)S_{ij}\), while on \(S_{ij}\) it is
\(2(e_j e_j^{\mathsf T}-e_i e_i^{\mathsf T})\).
It sends \(S_{ik}\) to \(S_{jk}\) and \(S_{jk}\) to \(-S_{ik}\)
for the remaining index \(k\). These rules give all three formulas.

An orthogonal basis \(m_i\) of their complement, together with
its squared norms \(n_i\), is
\begin{center}
\begin{tabular}{@{}clrccl r@{}}
\toprule
\(i\)&\(m_i\)&\(n_i\)&\qquad&\(i\)&\(m_i\)&\(n_i\)\\
\midrule
1&\(K_{13}-2K_{45}\)&5&&5&\(-3K_{15}-2K_{25}+3K_{34}\)&30\\
2&\(K_{14}-K_{35}\)&2&&6&\(K_{12}\)&3\\
3&\(3K_{14}-2K_{24}+3K_{35}\)&30&&7&\(K_{23}\)&3\\
4&\(K_{15}+K_{34}\)&2&&&&\\
\bottomrule
\end{tabular}
\end{center}
The norms and orthogonality use just the weights \(d_i d_j\).
For the second isotropy vector, for example, the
coefficient vectors \((1,0,-1),(3,-2,3)\) are both perpendicular
to \((1,1,1)\) with weights \(1,3,1\), and perpendicular to one
another. The same computation with first signs changed gives the
third block. There are seven independent vectors as required.

Set \(u_i=m_i/\sqrt{n_i}\) and write \(u^{ijk}\) for the wedge
of their three dual covectors. The alternating trilinear form
\(\varphi(x,y,z)=\sqrt5\,Q([x,y],z)\) on \(\mathfrak m\) is
\begin{equation}\label{eq:berger-phi}
      \varphi=-u^{124}+u^{135}-u^{167}-u^{236}
                                  -u^{257}-u^{347}-u^{456}.
\end{equation}
Here is a calculation of the coefficients. Invariance gives
alternation. Use \(K_{ji}=-K_{ij}\). Disjoint index pairs
commute, and \([K_{ij},K_{ik}]=d_i K_{jk}\) for distinct indices,
as follows by applying both sides to the three basis vectors.
Thus a triple product \(Q([K_{ij},K_{ik}],K_{jk})\) equals
\(d_i d_j d_k\), and a nonzero triple must consist of the three
edges of one triangle. If \(v_{ij}\) is the linear functional
extracting the \(K_{ij}\) coefficient of an element of \(\mathfrak m\),
the full calculation before normalization is
\[
         Q([\cdot,\cdot],\cdot)|_{\mathfrak m}
               =\sum_{i<j<k}d_i d_j d_k\,
                         v_{ij}\wedge v_{ik}\wedge v_{jk}.
\]
For instance the \(123\) triangle gives \(3m^6\wedge m^1\wedge
m^7=-3m^{167}\), using the coframe dual to the unnormalized
\(m_i\). For clarity all ten inputs to this expansion, in the
same coframe, are
\[
 \begin{array}{llll}
 v_{12}=m^6,&v_{13}=m^1,&v_{14}=m^2+3m^3,&v_{15}=m^4-3m^5,\\
 v_{23}=m^7,&v_{24}=-2m^3,&v_{25}=-2m^5,&v_{34}=m^4+3m^5,\\
 v_{35}=-m^2+3m^3,&v_{45}=-2m^1.&&
 \end{array}
\]
Writing \(m^{abc}=m^a\wedge m^b\wedge m^c\) in this
coframe, the individual contributions are
\begin{center}
\begin{tabular}{@{}cl@{}}
\toprule
\(ijk\)&\(d_i d_j d_k\,v_{ij}\wedge v_{ik}\wedge v_{jk}\)\\
\midrule
123&\(-3m^{167}\)\\
124&\(-6m^{236}\)\\
125&\(-6m^{456}\)\\
134&\(m^{124}+3m^{125}+3m^{134}+9m^{135}\)\\
135&\(m^{124}-3m^{125}-3m^{134}+9m^{135}\)\\
145&\(-2m^{124}+6m^{125}-6m^{134}+18m^{135}\)\\
234&\(-6m^{347}-18m^{357}\)\\
235&\(-6m^{257}+18m^{357}\)\\
245&\(-24m^{135}\)\\
345&\(-2m^{124}-6m^{125}+6m^{134}+18m^{135}\)\\
\bottomrule
\end{tabular}
\end{center}
For example the \(145\) row comes from moving the last factor
\(-2m^1\) past both preceding factors \(m^2+3m^3\) and
\(m^4-3m^5\), giving two sign changes. The coefficients of
\(m^{125},m^{134},m^{357}\) sum to zero. The coefficient of
\(m^{135}\) is \(9+9+18-24+18=30\).
Collecting the seven terms in the order of \eqref{eq:berger-phi}
gives \((-2,30,-3,-6,-6,-6,-6)\). Multiplication of each
coefficient by \(\sqrt{5/(n_i n_j n_k)}\) gives that equation.

Define \(C(u_i\wedge u_j)=\sum_k\varphi(u_i,u_j,u_k)u_k\).
Every unordered pair occurs in precisely one triple of
\eqref{eq:berger-phi}, so its image is a signed unit vector.
Two distinct pairs sharing an index cannot give the same output
index, since that would repeat the pair consisting of the common
and the output indices. For disjoint pairs the only nonzero
values, with \(i<j<k<l\), are given in the table. Write
\(C_{ij}=C(u_i\wedge u_j)\).
\begin{center}
\begin{tabular}{@{}crrr@{}}
\toprule
\(ijkl\)&\(\langle C_{ij},C_{kl}\rangle\)&\(\langle C_{ik},C_{jl}\rangle\)&
                                                    \(\langle C_{il},C_{jk}\rangle\)\\
\midrule
1237&\(-1\)&\(1\)&\(-1\)\\
1256&\(1\)&\(-1\)&\(1\)\\
1346&\(1\)&\(-1\)&\(1\)\\
1457&\(-1\)&\(1\)&\(-1\)\\
2345&\(1\)&\(-1\)&\(1\)\\
2467&\(1\)&\(-1\)&\(1\)\\
3567&\(-1\)&\(1\)&\(-1\)\\
\bottomrule
\end{tabular}
\end{center}
For example \(C_{12}=-u_4\), \(C_{37}=u_4\) give the first
entry. There are three input pairs for each output index, so
\(7\binom32=21\) nonzero unordered off-diagonal pairings. The
table accounts for all of them. Its signs show precisely that
\(C^*C-I\) is a four-form, since the entries with repetitions
vanish and the three pairings of each four-set have signs
\((+,-,+)\) times a common coefficient. It therefore vanishes
on simple squares. As \(C(x\wedge y)=\sqrt5\,\operatorname{pr}_{\mathfrak m}[x,y]\),
this proves \eqref{eq:berger7}.

\subsection{Reproducing the two coefficient checks}
The verification file of Appendix~\ref{sec:coordinates} also tests
the two longer calculations here. In the seven-dimensional case
it reconstructs the three isotropy matrices from commutators of
\(3\times3\) matrices. It tests the full Gram matrix of the ten
generators, then computes all trilinear entries from \(5\times5\)
commutators. For each nonzero entry \(a=Q([m_i,m_j],m_k)\),
it checks \(5a^2=n_i n_j n_k\), so the normalized entry is just
the sign of \(a\). It then verifies all components of the final
four-form, including entries with repeated indices.

For the circle quotient it substitutes simple tensors in the
completed squares for \(D_0\) and compares the result to
\(|Az+(\operatorname{tr} A)z|^2\). Multiplication by \(2p^2\) clears the only
denominators, from \(r\) and \(\mu\). The difference has degree
at most four in each weight and at most two in each of the seven
real variables given by \(u\), the two components of \(w\) and
the four components of \(z\). The program uses five values of
each weight, \(5,\ldots,9\) for \(p\) and \(1,\ldots,5\) for \(q\),
and \(-1,0,1\) for each real variable. The polynomial argument
of Proposition~\ref{prop:grid} applies one coordinate at a time.
Positive definiteness on all mixed tensors is supplied separately
by the positive coefficients of the completed squares.

\clearpage
\phantomsection

\par\addvspace{1.2em}
\noindent\begin{minipage}{\linewidth}
 {\large\bfseries\color{ink}Author information\par}
 \vspace{4pt}
 \small
 \renewcommand{\arraystretch}{1.24}%
 \begin{tabular*}{\linewidth}{@{\extracolsep{\fill}}lll@{}}
  \textbf{Kefeng Liu} & Chongqing University of Technology &
    \href{mailto:kefengliu@cqut.edu.cn}{\nolinkurl{kefengliu@cqut.edu.cn}}\\
  \textbf{Siyi Wang} & Zhejiang University &
    \href{mailto:siyiw@zju.edu.cn}{\nolinkurl{siyiw@zju.edu.cn}}\\
  \textbf{Hao Xu} & Chongqing University of Technology &
    \href{mailto:haoxu@cqut.edu.cn}{\nolinkurl{haoxu@cqut.edu.cn}}
 \end{tabular*}
\end{minipage}\par
\end{document}